\documentclass[11pt,reqno,a4paper]{amsart}

\usepackage[utf8]{inputenc}
\usepackage[T1]{fontenc}
\usepackage{lmodern}
\usepackage{microtype}
\usepackage[margin=2.4cm]{geometry}
\usepackage{enumitem}

\usepackage{amsmath,amssymb,mathtools}
\usepackage{amsthm}
\usepackage{mathdots}
\usepackage{easybmat}
\usepackage{tikz-cd}

\usepackage{tikz}
\usepackage{rotating}
\usepackage{wasysym}
\usepackage{subcaption}
\usepackage{multirow}
\usepackage{float}

\usepackage{xspace}
\usepackage{comment}
\usepackage{tabularx}
\usepackage{xltabular}
\usepackage{cite}
\usepackage{bibentry}

\usepackage{xr-hyper}
\usepackage[
pdftex,
bookmarks=true,
colorlinks=true,
debug=true,
pdfnewwindow=true]{hyperref}
\hypersetup{bookmarksdepth = 3}
\makeatletter
\let\@wraptoccontribs\wraptoccontribs
\makeatother

\theoremstyle{plain}
   
   \newtheorem{theorem}{Theorem}[section]
   \newtheorem{proposition}[theorem]{Proposition}
   
   \newtheorem{lemma}[theorem]{Lemma}
   \newtheorem{corollary}[theorem]{Corollary}

   \newtheorem{definition}[theorem]{Definition}
   \newtheorem{remark}[theorem]{Remark}
\theoremstyle{definition}

   \newtheorem{claim}[theorem]{Claim}

\numberwithin{equation}{section}

\newcommand{\unl}{\underline}

\newcommand{\wt}{\widetilde}

\newcommand{\Dr}{\mathrm{Dr}}
\newcommand{\DrJ}{\mathrm{DJ}}
\newcommand{\RTT}{\mathrm{rtt}}

\DeclareMathOperator{\diag}{diag}

\DeclareMathOperator{\Id}{Id}

\newcommand{\End}{\mathrm{End}}
\newcommand{\us}{\textbf{s}}
\newcommand{\tf}{\tilde{f}}
\newcommand{\te}{\tilde{e}}
\newcommand{\tg}{\tilde{g}}
\newcommand{\tF}{\tilde{F}}
\newcommand{\tE}{\tilde{E}}
\newcommand{\tG}{\tilde{G}}

\newcommand{\tU}{\tilde{U}}
\newcommand{\tV}{\tilde{V}}
\newcommand{\tW}{\tilde{W}}

\newcommand{\UUDr}{U_{q}(\widehat{\mathfrak{sl}}_{\us})}
\newcommand{\UUDJ}{U^{\mathrm{DJ}}_{q}(\widehat{\mathfrak{sl}}_{\us})}
\newcommand{\URTT}{U_{q}^{\mathrm{rtt}}(L\mathfrak{gl}_{\us})}
\newcommand{\UdRTT}{U_{q,q^{-1}}^{\mathrm{rtt}}(L\mathfrak{gl}_{\us})}
\newcommand{\URTTsl}{U_{q}^{\mathrm{rtt}}(L\mathfrak{sl}_{\us})}
\newcommand{\UdRTTsl}{U_{q,q^{-1}}^{\mathrm{rtt}}(L\mathfrak{sl}_{\us})}
\newcommand{\UDr}{U_{q}(L\mathfrak{sl}_{\us})}
\newcommand{\UdDr}{U_{q,q^{-1}}(L\mathfrak{sl}_{\us})}
\newcommand{\UDrgl}{U_{q}(L\mathfrak{gl}_{\us})}
\newcommand{\UdDrgl}{U_{q,q^{-1}}(L\mathfrak{gl}_{\us})}
\newcommand{\UDJ}{U^{\mathrm{DJ}}_{q}(L\mathfrak{sl}_{\us})}
\newcommand{\UdDJ}{U^{\mathrm{DJ}}_{q,q^{-1}}(L\mathfrak{sl}_{\us})}
\newcommand{\rtt}{\mathrm{rtt}}
\newcommand{\DDJ}{\Delta^{\mathrm{DJ}}}
\newcommand{\eDJ}{\varepsilon^{\mathrm{DJ}}}
\newcommand{\SDJ}{S^{\mathrm{DJ}}}
\newcommand{\DRTT}{\Delta^{\rtt}}
\newcommand{\fsl}{\widehat{\mathfrak{sl}}_{\us}}
\newcommand{\ffsl}{\mathfrak{sl}_{\us}}
\newcommand{\fgl}{\widehat{\mathfrak{gl}}_{\us}}
\newcommand{\ffgl}{\mathfrak{gl}_{\us}}
\newcommand{\fg}{\mathfrak{g}}
\newcommand{\bbar}[1]{\bar{\mathbf{#1}}}
\newcommand{\BZ}{\mathbb{Z}}
\newcommand{\BC}{\mathbb{C}}
\newcommand{\wI}{\widehat{I}}
\newcommand{\wA}{\widehat{A}}

\newcommand{\ep}{\epsilon}
\newcommand{\und}{\underline}
\newcommand{\iso}{\,\vphantom{j^{X^2}}\smash{\overset{\sim}{\vphantom{\rule{0pt}{0.20em}}\smash{\longrightarrow}}}\,}
\newcommand{\Ber}{\mathsf{B}_q}
\newcommand{\supp}{\mathrm{supp}}
\newcommand{\emb}{\imath}
\newcommand{\shift}{\iota}
\newcommand{\bmu}{\bar{\mu}}
\newcommand{\bnu}{\bar{\nu}}
\newcommand{\brho}{\bar{\varrho}}

\newcommand{\tmu}{\tilde{\mu}}

\newcommand{\bLambda}{\bar{\Lambda}}
\newcommand{\sg}{\mathsf{g}}
\newcommand{\fU}{\mathfrak{U}}
\newcommand{\bU}{\mathsf{U}}
\newcommand{\fUDrgl}{\fU_{q}(L\mathfrak{gl}_{\us})}

\newcommand{\fUpDrgl}{\fU^>_{q}(L\mathfrak{gl}_{\us})}
\newcommand{\fUmDrgl}{\fU^<_{q}(L\mathfrak{gl}_{\us})}
\newcommand{\fURTT}{\fU_{q}^{\mathrm{rtt}}(L\mathfrak{gl}_{\us})}

\newcommand{\UpRTT}{U_{q}^{\mathrm{rtt},>}(L\mathfrak{gl}_{\us})}
\newcommand{\UmRTT}{U_{q}^{\mathrm{rtt},<}(L\mathfrak{gl}_{\us})}
\newcommand{\UzRTT}{U_{q}^{\mathrm{rtt},0}(L\mathfrak{gl}_{\us})}
\newcommand{\fUpRTT}{\fU_{q}^{\mathrm{rtt},>}(L\mathfrak{gl}_{\us})}
\newcommand{\fUmRTT}{\fU_{q}^{\mathrm{rtt},<}(L\mathfrak{gl}_{\us})}
\newcommand{\fUzRTT}{\fU_{q}^{\mathrm{rtt},0}(L\mathfrak{gl}_{\us})}
\newcommand{\bA}{\mathbb{A}}
\newcommand{\bK}{\mathbb{K}}
\newcommand{\tUpsilon}{\widetilde{\Upsilon}}
\newcommand{\hUpsilon}{\widehat{\Upsilon}}
\newcommand{\hvarpi}{\widehat{\varpi}}
\newcommand{\Ker}{\mathrm{Ker}}

\begin{document}

\title[Shifted quantum affine superalgebras]
{\large{\textbf{RTT approach to shifted quantum affine algebras in super type A}}}

\author{Kwing Lam Leung}
\address{K.L.L.: Purdue University,  Department of Physics and Astronomy, West Lafayette, IN 47907, USA}
\email{leung60@purdue.edu}

\author{Alexander Tsymbaliuk}
\address{A.T.: Purdue University, Department of Mathematics, West Lafayette, IN 47907, USA}
\email{sashikts@gmail.com}

\dedicatory{To Boris Feigin on his 73rd birthday}
\thanks{A.T.\ is indebted to Boris Feigin for twenty years of sharing the beauty of mathematics and inspiring discussions.}

\begin{abstract}
We establish the RTT realization of antidominantly shifted quantum affine superalgebras of type $A$, 
conjectured in~\cite{FPT2022} for non-super type. We also construct the shifted version of the Drinfeld--Jimbo 
coproducts on these algebras, generalizing the construction  of~\cite{FT2019}.
\end{abstract}

\maketitle

   %%%%%%%%%%%%%%%%%%%%%%%%%%%%%%%%%%%%%%%%%%%%%%%%%%%%%%%%%%%%%%%%%%%%%%%%%%%%%%%%%%%%%%%%%%%%%
   %%%%%%%%%%%%%%%%%%%%%%%%%%%%%%%%%%%% Introduction %%%%%%%%%%%%%%%%%%%%%%%%%%%%%%%%%%%%%%%%%%%
   %%%%%%%%%%%%%%%%%%%%%%%%%%%%%%%%%%%%%%%%%%%%%%%%%%%%%%%%%%%%%%%%%%%%%%%%%%%%%%%%%%%%%%%%%%%%%

\smallskip

\section{Introduction}
\label{sec:intro}

   %%%%%%%%%%%%%%%%%%%%%%%%%%%%%%%%%%%%%%%%%%%%%%%%%%%%%%%%%%%%%%%%%%%%%%%%%%%%%%%%%%%%%%%%%%%%%
   %%%%%%%%%%%%%%%%%%%%%%%%%%%%%%%%%%%%%%%%%%%%%%%%%%%%%%%%%%%%%%%%%%%%%%%%%%%%%%%%%%%%%%%%%%%%%

\subsection{Summary}\label{ssec:summary} 
\

The original definition of quantum groups (both of finite $U^{\DrJ}_q(\fg)$ and affine $U^{\DrJ}_q(\widehat{\fg})$ type) for 
any simple Lie algebra $\fg$ is due to Drinfeld and Jimbo (hence the superscript $\DrJ$), where these algebras are realized 
as Hopf algebras with a finite set of generators. The representation theory of $U^{\DrJ}_q(\widehat{\fg})$ is best developed 
using their alternative Drinfeld realization proposed in~\cite{D1988} (proved~in~\cite{B1994}):
\begin{equation}\label{eq:DJ-to-Dr intro}
  U^{\DrJ}_q(\widehat{\fg}) \simeq U_q(\widehat{\fg}), 
\end{equation}
though the Hopf algebra structure is not known for the generators of $U_q(\widehat{\fg})$.

Closely related algebras $U^{\RTT}_q(\fg)$ and $U^{\RTT}_q(\widehat{\fg})$ were introduced by mathematical physicists 
in the study of quantum inverse scattering method, see~\cite{FRT1989} and~\cite{RS}, where the algebra generators 
are encoded by two $n\times n$ matrices satisfying so-called RTT-relations. 
In the context of the quantum loop algebras (i.e.\ quantum affine groups with trivial central charge), these are 
\begin{equation*}%\label{eq:rtt intro}
  R_{12}(z,w)T^{\epsilon}_1(z)T^{\epsilon'}_2(w) = T^{\epsilon'}_2(w)T^{\epsilon}_1(z)R_{12}(z,w) 
  \qquad \forall\, \epsilon,\epsilon'\in \{\pm\}
\end{equation*}
with $R(z,w)\in \End(\BC^n\otimes \BC^n)(z,w)$ satisfying the quantum Yang--Baxter equation
\begin{equation*}%\label{eq:YB intro}
   R_{12}(u,v)R_{13}(u,w)R_{23}(v,w) = R_{23}(v,w)R_{13}(u,w)R_{12}(u,v).
\end{equation*}
The Hopf algebra structure is extremely simple in this RTT realization: 
\begin{equation}\label{eq:Hopf-intro}
  \Delta(T^\pm(z)) = T^\pm(z)\otimes T^\pm(z), \qquad \varepsilon(T^\pm(z))=\Id, \qquad S(T^\pm(z))=T^\pm(z)^{-1}
\end{equation}
making it well-suited for the representation theory and study of corresponding integrable systems. 
Using the Gauss decomposition of $T^\pm(z)$, an explicit isomorphism 
\begin{equation}\label{eq:Dr-to-RTT intro}
  \Upsilon\colon U_q(L\mathfrak{gl}_n) \iso U^{\RTT}_q(L\mathfrak{gl}_n)
\end{equation}
was constructed in~\cite{DF1993} (to get the $\mathfrak{sl}_n$-version one has to impose extra relations 
$\mathrm{qdet}\, T^\pm(z)=1$), further generalized to other classical types in~\cite{HM,JLM1,JLM2}.

\medskip
In the present paper, we are mostly interested in the shifted versions $U_{\mu^+,\mu^-}(L\fg)$ of above algebras. 
These were introduced by Finkelberg and the second-named author~\cite{FT2019} in the relation to the $K$-theoretic 
Coulomb branches of quiver gauge theories. Their rational counterparts, the shifted Yangians $Y_\mu(\fg)$, first appeared 
a decade earlier in~\cite{BK2006}, where certain quotients of $Y_\mu(\mathfrak{gl}_n)$ were identified with type $A$ finite 
$W$-algebras, natural quantizations of type $A$ Slodowy slices. 
This construction was further generalized to any semisimple $\fg$ in~\cite{KWWY2014}, where it was shown that their GKLO-type 
quotients quantize slices in the affine Grassmannians. However, we note that the shift $\mu$ was assumed to be \emph{dominant} 
in both~\cite{BK2006,KWWY2014}. The theory of $Y_\mu(\fg)$ with arbitrary shifts was carried out 
in~\cite[Appendix B]{BFN2019} in the relation to Coulomb branches of quiver gauge theories~\cite{BFN2018,BFN2019}.

In contrast, it was realized more recently by Frassek, Pestun and the second-named author~\cite{FPT2022, FT2022} 
(see also~\cite{CGY2024} for the Chern--Simons theory interpretation, while the first instance of corresponding shifted 
Lax matrices in the context of the Baxter $Q$-operators goes back to~\cite{BFLMS2011}) that the opposite case of 
\emph{antidominantly} shifted Yangians and quantum loop algebras is actually more fundamental. Specifically, it was shown 
that for antidominant $\mu$ and classical $\fg=\mathfrak{sl}_n, \mathfrak{so}_{2n+1}, \mathfrak{sp}_{2n}, \mathfrak{so}_{2n}$, 
the shifted Yangian $Y_\mu(\fg)$ also admits the RTT type realization
\begin{equation}\label{eq:Dr-to-RTT-yangian intro}
  Y_\mu(\fg) \iso Y^{\RTT}_\mu(\fg)
\end{equation}
However, while the surjectivity of this map can be established as in the non-shifted case, its injectivity deeply relied on 
certain (unpublished) faithfulness result of Weekes: ``$x\in Y_\mu(\fg)$ is zero if its image under all GKLO-type maps is zero''. 
Furthermore, let us recall that simultaneously with establishing~\eqref{eq:Dr-to-RTT-yangian intro}, \cite{FPT2022, FT2022} also
constructed rational Lax matrices $T_D(z)$, unifying numerous results scattered in physics literature, cf.~\cite{FP}. 
The generalization of~\eqref{eq:Dr-to-RTT-yangian intro} to the trigonometric case
\begin{equation}\label{eq:Dr-to-RTT-quantum intro}
  U_{\mu^+,\mu^-}(L\fg) \iso U^{\RTT}_{\mu^+,\mu^-}(L\fg) \quad \mathrm{for\ antidominant} \ \ \mu^\pm
\end{equation}
was established only modulo a conjectured trigonometric version of above Weekes's~result.

\medskip
The importance of the antidominant setup is already clear in the semi-classical level. To this end, we recall that 
the Yangian $Y(\fg)$ can be thought of as a quantization of the Poisson-Lie group $G_1[[z^{-1}]]$ whose Poisson
structure is constructed in the standard way from the Lie bialgebra defined by the Manin triple 
$(\fg((z^{-1})), \fg[z], z^{-1}\fg[[z^{-1}]])$ and the residue pairing $\oint_{\infty} \langle \cdot,\cdot  \rangle dz$. 
Here, $G$ is a complex reductive group and $\langle \cdot,\cdot \rangle$ is the Killing form on its Lie algebra~$\fg$. 
Let $C$ be a complex projective line $\mathbb{P}^{1}$ with a marked point $z = \infty$, and let $dz$ be a section of the canonical 
line bundle $\mathcal{K}_{C}$ whose only singularity is a second order pole at $z = \infty$. Then an (infinite-dimensional) 
Poisson-Lie group $G_1(C)$ of $G$-valued rational functions on $C$ with fixed value $1$ at $\infty$ can be naturally embedded 
$G_1(C) \hookrightarrow G_1[[z^{-1}]]$ through the formal series expansion at $z=\infty$. According to~\cite{ep}, 
the symplectic leaves $\mathfrak{M}_{D}$ in the Poisson-Lie group $G_1(C)$ are classified by $\Lambda^{+}$-valued divisors 
$D = \sum_{x \in \mathbb{P}^{1}} \lambda_x [x]$ trivial at infinity, i.e.\ with $\lambda_{\infty} = 0$. For such $D$, 
the symplectic leaf $\mathfrak{M}_{D} \subset G_1(C)$ consists of those elements in $G_1(C)$ that are regular away from $\supp(D)$, 
the support of $D$, while having a singularity of the form $G[[z_x]] z_x^{-\lambda_x} G[[z_x]]$ in a neighborhood of each 
$x \in \supp(D)$, where $z_x$ is a local coordinate near $x$ vanishing at $x$ and $\lambda_x \in \Lambda^{+}$ is the 
coefficient of $D$ at $x$. These symplectic leaves can be identified with~(I):
\begin{enumerate}[leftmargin=1cm]

\item
a moduli space of $G$-multiplicative Higgs fields trivially framed at $z=\infty$~\cite{ep};

\item
a moduli space of $G_{c}$-monopoles on $C \times S^1$ regular at infinity and
with Dirac singularities whose projection on $C$ is encoded by the $\Lambda^{+}$-valued
divisor $D$, where $G_c$ is the compact group associated to the complex reductive group $G$~\cite{ck};

\item
a Coulomb branch of $\mathcal{N}=2$ (ultraviolet fixed point) UV conformal quiver gauge theory
on $\mathbb{R}^3 \times S^1$ if $G$ is of ADE type and the ADE quiver is the Dynkin diagram
of $\fg$~\cite{ck};

\item
a phase space of an algebraic integrable system known in the quantum field theory literature
as the Seiberg--Witten integrable system of $\mathcal{N}=2$ ADE UV conformal quiver gauge theory~\cite{np};

\item
a classical limit of the GKLO-modules of $Y(\fg)$ constructed by Gerasimov, Kharchev, Lebedev and Oblezin 
\cite{GKLO}.

\end{enumerate}

It is natural to explore what happens with the constructions listed above when the restriction $\mu = 0$ is lifted. 
The natural generalizations for not necessarily vanishing $\mu$ are~(II):
\begin{enumerate}[leftmargin=1cm]

\item
a moduli space of $G$-multiplicative Higgs fields with the
\emph{framed singularity $z^{\mu}$ at $z=\infty$ of the coweight $\mu$};

\item
a moduli space of $G_{c}$-monopoles on $C \times S^1$ with
\emph{a charge $\mu$ at infinity} and with Dirac singularities
whose projection on $C$ is encoded by the $\Lambda^{+}$-valued divisor $D$;

\item
a Coulomb branch of $\mathcal{N}=2$ UV  quiver gauge theory on $\mathbb{R}^3 \times S^1$
if $G$ is of ADE type and the ADE quiver is the Dynkin diagram of $\fg$~\cite{np} with the
\emph{UV $\beta$-function $-\mu$};

\item
a phase space of the Seiberg--Witten algebraic integrable system of $\mathcal{N}=2$
supersymmetric ADE quiver gauge theory with the \emph{UV $\beta$-function $-\mu$};

\item
a classical limit of the analogues of the GKLO-modules for a
\emph{shifted Yangian} $Y_{-\mu}(\fg)$~\cite{KWWY2014,BFN2019}.

\end{enumerate}
From the perspective of Coulomb branches of the $\mathcal{N}=2$ supersymmetric ADE quiver gauge theories I (3) and II (3) 
there is a natural procedure to obtain the asymptotically free ADE quiver gauge theory with the non-zero UV $\beta$-function 
$-\mu$ with $\mu \in \Lambda^{+}$ from a UV conformal ADE quiver gauge theory with the vanishing UV $\beta$-function $\mu = 0$. 
Therefore one can expect to recover the Coulomb branches and integrable systems associated to $\mathcal{N}=2$ supersymmetric
asymptotically free ADE quiver gauge theories by taking a limit of a suitable UV conformal theory where some of the masses $x$ 
(corresponding to the points of the divisor in our geometrical presentation) are sent to infinity, see~\cite{np,wit}.  
This was made explicit algebraically in~\cite{FPT2022,FT2022} by realizing the corresponding Lax matrices $T_D(z)$ as 
normalized limits of $T_{D'}(z)$ with divisors $D'$ trivial at $\infty$. 
Replacing $dz$ with a section $dz/z$ of the canonical bundle $\mathcal{K}_{C}$ that has order one poles at $0$ and $\infty$, 
one can similarly study the Poisson-Lie loop group attached to this Lie bialgebra structure on $L\fg$ with the trigonometric 
$r$-matrix. The quantization of this Poisson-Lie group precisely recovers the above $U_q(L\fg)$, while 
the corresponding symplectic leaves are parametrized by divisors trivial at $0$ and $\infty$.

\medskip
Such RTT-type realizations of antidominantly shifted Yangians and quantum loop algebras have a number of important applications, 
often clarifying rather ad-hoc tedious algebraic constructions. First, they provide natural integral forms on the shifted quantum 
loop algebras and associated $K$-theoretic Coulomb branches, see~\cite{FT2019b}. Second, they give rise to natural integrable 
Bethe-type systems on quantized Coulomb branches as proposed in~\cite{FPT2022} (proved in~\cite{KR}). Thirdly, and most importantly 
for the present note, they endow them with the so-called coproduct homomorphisms
\begin{equation}\label{eq:Yangian-copr-intro}
  \Delta_{\mu_1,\mu_2}\colon   Y_{\mu_1+\mu_2}(\fg) \to Y_{\mu_1}(\fg) \otimes Y_{\mu_2}(\fg),
\end{equation}
\begin{equation}\label{eq:quantum-copr-intro}
  \Delta_{\mu^\pm_1,\mu^\pm_2}\colon  U_{\mu^+_1+\mu^+_2,\mu^-_1+\mu^-_2}(L\fg) \to
  U_{\mu^+_1,\mu^-_1}(L\fg) \otimes U_{\mu^+_2,\mu^-_2}(L\fg).
\end{equation}
Indeed, for the antidominant shifts, the formulas are given by direct analogue of~\eqref{eq:Hopf-intro}, while the general 
case then can be easily reduced through the so-called shift homomorphism embeddings 
\begin{equation*}
  Y_\mu(\fg)\hookrightarrow Y_{\mu+\nu}(\fg), \quad 
  U_{\mu^+,\mu^-}(L\fg) \hookrightarrow U_{\mu^+ + \nu^+,\mu^- + \nu^-}(L\fg) \quad \mathrm{for} \ \ \nu,\nu^+,\nu^- \ll 0.
\end{equation*}
In the Yangian case,~\eqref{eq:Yangian-copr-intro} coincides with the general construction of~\cite{FKPRW2018}. 
On the other hand, the only previously known example of~\eqref{eq:quantum-copr-intro} was for $\fg=\mathfrak{sl}_n$, 
where these maps were constructed in~\cite{FT2019} through a somewhat similar idea (specifically, the authors 
used~\eqref{eq:Dr-to-RTT intro} and then proposed the ad-hoc formulas through analogy with~\cite{FT2019}, while the proof 
relied on tedious verification of the defining relations). 
The coproduct homomorphisms~\eqref{eq:quantum-copr-intro} endow the category 
$\mathcal{O}^{\mathrm{sh}}=\bigoplus_\mu \mathcal{O}^{\mathrm{sh}}_\mu$ for shifted quantum loop algebras 
(whose study was initiated in~\cite{H2023}) with a monoidal structure.

\medskip
The theory of quantum affine supergroups is still far from a full development, mostly due to the absence of their Drinfeld 
realization. Another new technical phenomenon of Lie superalgebras is that they admit several non-isomorphic Dynkin diagrams, 
which is reflected by different generator-and-relation presentation of associated quantum supergroups. 
Nevertheless, the super-type $A$ has been recently fully understood, with analogues of~\eqref{eq:DJ-to-Dr intro} 
and~\eqref{eq:Dr-to-RTT intro} established in~\cite{HST2026}. Moreover a shuffle algebra combinatorial model for the 
Drinfeld presentation was provided in~\cite{Tsy2020, Tsy2021} (cf.~\cite{NT2026}) which allowed to construct 
Poincar\'{e}--Birkhoff--Witt--Drinfeld (PBWD) bases of its integral form.

\medskip
In this paper, we study shifted algebras $U_{\mu^+,\mu^-}(L\fg)$ associated with $\fg$ of super type $A$. 
Specifically, we construct~\eqref{eq:quantum-copr-intro} as well as establish the RTT presentation of 
antidominantly shifted $U_{\mu^+,\mu^-}(L\fg)$. In contrast to~\cite[Appendix G]{FT2019}, we eliminate  
major technical computations that relied on the explicit finite generator-and-relations presentation in the 
antidominant case by rather naturally deriving the shifted coproduct homomorphisms through the isomorphism of the 
Drinfeld and RTT shifted algebras~\eqref{eq:Dr-to-RTT-quantum intro}. While we never rely on the explicit formulas 
for the shifted coproduct of some generators, we still derive analogues of~\cite[Theorems 10.14, 10.22]{FT2019} 
entirely through the Gaussian matrix multiplication. We also note that in contrast to~\cite{FPT2022}, the present proof 
of~\eqref{eq:Dr-to-RTT-quantum intro} utilizes the coproduct homomorphisms on shifted RTT quantum affine superalgebras,  
combined with the $q=1$ specialization of the integral forms and their PBWD bases from~\cite{FT2019b, Tsy2020, Tsy2021}.

\medskip
While we were preparing the present paper, the work~\cite{HLL2026} appeared that independently treats the case of the 
standard parity sequence for $m\ne n$. While the key results of~\emph{loc.\ cit.} are quite similar to ours, their 
arguments are rather different and more closely aligned with those from~\cite{FT2019}.

   %%%%%%%%%%%%%%%%%%%%%%%%%%%%%%%%%%%%%%%%%%%%%%%%%%%%%%%%%%%%%%%%%%%%%%%%%%%%%%%%%%%%%%%%%%%%%
   %%%%%%%%%%%%%%%%%%%%%%%%%%%%%%%%%%%%%%%%%%%%%%%%%%%%%%%%%%%%%%%%%%%%%%%%%%%%%%%%%%%%%%%%%%%%%

\subsection{Outline}
\label{ssec:outline}
\

The structure of the present paper is the following:
\begin{itemize}[leftmargin=*]

\item[$\bullet$]
In Section~\ref{sec:nonshifted algebras}, we recall three realizations of quantum affine superalgebras in type $A$ 
and the explicit relation among them. We emphasize that the isomorphism between the Drinfeld--Jimbo and RTT realizations 
is a Hopf superalgebra isomorphism, which allows us to derive formulas for the coproduct of some Drinfeld generators, 
see Proposition~\ref{cor:explicit coproduct}. We conclude this section with the discussion of ``double Cartan'' versions, 
following~\cite{MT2026}, serving as a precursor to Section~\ref{sec:shifted algebras}.

\item[$\bullet$]
In Section~\ref{sec:shifted algebras}, we introduce the shifted versions of these algebras in both Drinfeld and RTT 
realizations. Using the key isomorphism~\eqref{eq:Dr-to-RTT-quantum intro}, 
see Theorem~\ref{thm:super-FPT}, we obtain a natural (coassociative) family of coproduct homomorphisms for antidominant shifts, 
see Proposition~\ref{prop:antidominant shift}. The latter is generalized to arbitrary shifts in 
Theorem~\ref{thm: general coproduct maps} by utilizing shift homomorphisms of Lemma~\ref{lem:shift homo}.

\item[$\bullet$]
In Section~\ref{sec:super-FPT isomorphism}, we present the proof of Theorem~\ref{thm:super-FPT}. 

\item[$\bullet$]
In Appendix~\ref{app:coproduct-explicit}, we derive explicit formulas for the RTT coproduct of some Gaussian generators,
simplifying key calculations of~\cite[Appendix G]{FT2019} by working directly with the generating matrices.  

\end{itemize}

   %%%%%%%%%%%%%%%%%%%%%%%%%%%%%%%%%%%%%%%%%%%%%%%%%%%%%%%%%%%%%%%%%%%%%%%%%%%%%%%%%%%%%%%%%%%%%
   %%%%%%%%%%%%%%%%%%%%%%%%%%%%%%%%%%%%%%%%%%%%%%%%%%%%%%%%%%%%%%%%%%%%%%%%%%%%%%%%%%%%%%%%%%%%%

\subsection{Acknowledgement}\label{ssec:acknowl}
\

A.T.\ is grateful to Boris Feigin who suggested RTT realization of shifted quantum loop algebras and corresponding 
integrable systems many years ago; to Michael Finkelberg for introduction to the present subject through collaboration 
on~\cite{FT2019,FT2019b}; to Andrei Negu\c{t} for years of inspiring discussions on quantum affine algebras; 
to Kyungtak Hong and Vinit Sinha who helped to match conventions of~\cite{HST2026} with the present setup; 
to Jianrong Li for a correspondence regarding~\cite{HLL2026}.  
A.T.\ gratefully acknowledges the support by NSF Grant DMS-2302661 and Simons Fellowship MPS-SFM-00020373.
K.L.L.\ gratefully acknowledges the support by the DOE grant DE-SC0025547, and the Templeton Foundation grant 
63670 on “Emergence of time from chaos in operator algebras”.

   %%%%%%%%%%%%%%%%%%%%%%%%%%%%%%%%%%%%%%%%%%%%%%%%%%%%%%%%%%%
   %%%%%%%%%%%%%%%%%%%%%%%% Section 2 %%%%%%%%%%%%%%%%%%%%%%%%
   %%%%%%%%%%%%%%%%%%%%%%%%%%%%%%%%%%%%%%%%%%%%%%%%%%%%%%%%%%%

\section{Quantum affine superalgebras}\label{sec:nonshifted algebras}

In this section, we recall the quantum algebras associated with loop Lie superalgebras of $\ffsl,\ffgl$.

   %%%%%%%%%%%%%%%%%%%%%%%%%%%%%%%%%%%%%%%%%%%%%%%%%%%%%%%%%%%
   %%%%%%%%%%%%%%%%%%%%%%%%%%%%%%%%%%%%%%%%%%%%%%%%%%%%%%%%%%%

\subsection{Notations}\label{ssec:notations}
\

The parity of a homogeneous element $x$ in any superspace is denoted by $|x|\in\mathbb Z_2=\{\bbar{0},\bbar{1}\}$. 
For superalgebras $A$ and $B$, their tensor product $A \otimes B$ will always mean a superalgebra with multiplication given 
by $(a \otimes b)(a' \otimes b') = (-1)^{|b||a'|} (aa') \otimes (bb')$ for any $\BZ_{2}$-homogeneous elements $a, a' \in A$  
and $b, b' \in B$, whereas we set $(-1)^{\bbar{0}} = 1$ and $(-1)^{\bbar{1}} = -1$. We shall also use the standard 
$\BZ_2$-graded conventions for superalgebras and Lie superalgebras.

For any $m,n\in\mathbb{Z}_{>0}$, we set $N=m+n$ and consider index sets 
\begin{equation*}
  I:=\{1,\dots,N-1\}, \qquad \wI:=\BZ/N\BZ = I\cup \{0\}.
\end{equation*}
It will be often handy to identify $\wI$ with $\{1,\dots,N\}$, whereas we match $0\in \wI$ with $N$ while 
naturally identifying all other elements. We also choose a \emph{parity sequence}
\begin{equation*}%\label{eq:parity}
  \us=(s_{1},\dots,s_{N}) \in\{\pm 1\}^N  \quad \mathrm{with} \quad \#\{k\colon s_{k}=1\}=m.
\end{equation*}
This can be extended to a sequence $(s_k)_{k\in \BZ}$ cyclically via $s_{k+N}=s_k$ for all $k\in \BZ$, so that $s_0=s_N$.

Given a parity sequence $\us$, consider the (degenerate) matrix $\wA^{\us}=(A^{\us}_{ij})_{i,j\in \wI}$ given by
\begin{equation*}
  A^{\us}_{ij} = (s_{i}+s_{i+1})\delta_{i,j}-s_{i}\delta_{i,j+1}-s_{i+1}\delta_{i+1,j} \qquad \forall\, i,j\in \wI.
\end{equation*}
This is a Cartan matrix of the affine Lie superalgebra $\fsl$, with polarization indexed by $\us$. Likewise, the submatrix 
$A^{\us}=(A^{\us}_{ij})_{i,j\in I}$ is a Cartan matrix of the finite Lie superalgebra $\ffsl$, with polarization indexed 
by $\us$. Thus, we think of $I$ and $\wI$ as indexing sets for simple roots in $\ffsl$ and $\fsl$, respectively. 
For the \emph{standard parity sequence} 
  $\us=(\underbrace{1, \dots, 1}_{m \ \mathrm{times}}, \underbrace{-1, \dots, -1}_{n\ \mathrm{times}})$, 
it is common to rather use $\mathfrak{sl}_{m|n}, \widehat{\mathfrak{sl}}_{m|n}$.

Let $q$ be an indeterminate and set $\bK=\BC(q)$. For $k\in \BZ$, we set $[k]_{q}=\frac{q^{k}-q^{-k}}{q-q^{-1}}\in \bK$. 
For any superalgebra $A$, we shall use the standard notion of $q$-supercommutators, defined via 
\begin{equation*}%\label{eq:q-commutator}
  [x,y]_{\lambda}=xy-(-1)^{|x||y|} \lambda\cdot  yx 
\end{equation*}  
for any $\BZ_2$-homogeneous elements $x,y\in A$ and $\lambda\in \bK^\times$. We also set $[x,y]=[x,y]_1$.

For every $k\in \BZ$, set $q_k:=q^{s_k}$, $|k|:=\frac{1-s_k}{2}\in \BZ_2$. Let $V=\bigoplus_{j=1}^N \bK v_{j}$ be the 
$\bK$ vector superspace with $|v_{j}|=|j|$. The elementary matrices $\{E_{ij}\}_{i,j=1}^N$ form a basis of $\End(V)$. 
For $1\leq i,j,k\leq N$,~set
\begin{equation}\label{eq:sign-notations}    
\begin{split}
  p_{ij} &:= |E_{ij}| = |i| + |j| \in \mathbb{Z}_2, \\
  \epsilon_{ij} &:= (-1)^{(|i|+|j|)|j|} = (-1)^{|i||j| + |j|} \in \{\pm 1\}, \\
  \epsilon_{ijk} &:= (-1)^{(|i|+|k|)(|j|+|k|)} = (-1)^{|i||j|+|i||k|+|j||k|+|k|} \in \{\pm 1\}.
\end{split}
\end{equation}
For any collection $\{M_{ij}\}_{i,j=1}^N \subset A$ with $|M_{ij}|=p_{ij}$, we define the matrix $M \in A\otimes \End(V)$ via 
\begin{equation*}
  M = \sum_{1\leq i,j\leq N} \epsilon_{ij} M_{ij} \otimes E_{ij}.
\end{equation*}
With this extra sign $\epsilon_{ij}$, the matrix multiplication is done in the usual way 
(as $\epsilon_{ij}\epsilon_{ik}\epsilon_{kj}=\epsilon_{ijk}$): 
\begin{equation}\label{eq:supermatrix product}
  MM' = \sum_{1\leq i,j,k\leq N} \epsilon_{ijk} (\epsilon_{ik}M_{ik}) (\epsilon_{kj}M'_{kj}) \otimes E_{ij} 
  \quad \mathrm{so\ that} \quad  (MM')_{ij} = \sum_{1\leq k\leq N} M_{ik}M'_{kj}.
\end{equation}

Endowing $\End(V)$ with the supercommutator, we obtain the general linear Lie superalgebra~$\ffgl$. 
Consider the lattice $\Lambda=\bigoplus_{j=1}^N \BZ \epsilon_j$ associated with this $\ffgl$-module $V$ 
and endow it with the bilinear form $(\cdot,\cdot)$ satisfying $(\epsilon_i,\epsilon_j)=s_i \delta_{ij}$. 
Then $\{\alpha_i=\epsilon_i-\epsilon_{i+1}\}_{i\in I}$ are the simple positive roots of $\ffsl$ and 
$(\alpha_i,\alpha_j)=A^\us_{ij}$. Let $\Lambda^\vee=\bigoplus_{j=1}^N \BZ\epsilon^\vee_j$ be the dual lattice 
with $\epsilon^\vee_i(\epsilon_j)=\delta_{ij}$. We also define $\hat{\Lambda}=\Lambda\oplus \BZ\delta$, extend 
$(\cdot,\cdot)$ to $\hat{\Lambda}$ via $(\delta,\delta)=(\delta,\epsilon_j)=(\epsilon_j,\delta)=0$, and set
$\alpha_0=\delta+\epsilon_N-\epsilon_1$. Then $\{\alpha_i\}_{i\in \wI}$ are the simple positive roots of $\fsl$, 
and their parity is $|\alpha_i|=\frac{1-s_is_{i+1}}{2}\in \BZ_2$.

In this paper, we shall be working with various quantum algebras associated with the loop Lie superalgebras 
$L\ffsl=\fsl/(c)\simeq \ffsl\otimes_{\BC} \BC[t,t^{-1}]$ (here $c\in \fsl$ is the canonical central element) 
and $L\ffgl=\ffgl\otimes_{\BC} \BC[t,t^{-1}]$. We note that all the constructions of the present paper can 
actually be extended to $\fsl$ and $\fgl$ in a routine way, but we do not wish to complicate the present exposition.

   %%%%%%%%%%%%%%%%%%%%%%%%%%%%%%%%%%%%%%%%%%%%%%%%%%%%%%%%%%%
   %%%%%%%%%%%%%%%%%%%%%%%%%%%%%%%%%%%%%%%%%%%%%%%%%%%%%%%%%%%

\subsection{Drinfeld--Jimbo realization}\label{ssec:DJ nonshifted}
\

The quantum affine supergroup $\UUDJ$ and its central quotient $\UDJ$, where superscript ``DJ'' stands for the 
Drinfeld--Jimbo realization, were studied by Yamane in~\cite{Yam1999}.

\begin{definition}\label{def:DJ-quantum-superalgebra}
For any $m,n$, $\us$ as above with $m+n>2$, the quantum loop superalgebra (in the Drinfeld--Jimbo realization) 
$\UDJ$ is a $\bK$ superalgebra generated by $\{e_i, f_i, k_{i}^{\pm 1}\}_{i\in \wI}$, with the parities 
$|e_i|=|f_i|=|\alpha_{i}|$ and $|k_i|=\bbar{0}$, and subject to the following defining relations:
\begin{equation}\label{eq:DJ-rel0}
  k_0k_1\dots k_{N-1}=1,
\end{equation}
\begin{equation}\label{eq:DJ-rel1}
  [k_{i},k_{j}]=0, \qquad  k_{i}^{\pm1}k_{i}^{\mp1}=1, 
\end{equation}
\begin{equation}\label{eq:DJ-rel2} 
  k_{i} e_{j} k_{i}^{-1} = q^{A^\us_{ij}} e_{j},\qquad 
  k_{i} f_{j} k_{i}^{-1} = q^{-A^\us_{ij}} f_{j}, 
\end{equation}
\begin{equation}\label{eq:DJ-rel3}
  [e_{i},f_{j}] = \delta_{ij}\frac{k_i-k^{-1}_i}{q-q^{-1}}, 
\end{equation}
\begin{equation}\label{eq:DJ-rel4}  
  [e_{i},e_{j}]=0=[f_{i},f_{j}] \qquad \text{if}\ \ A^\us_{ij}=0, 
\end{equation}
\begin{equation}\label{eq:DJ-rel5}  
  [e_{i},[e_{i},e_{i\pm 1}]_{q}]_{q^{-1}}=0, \quad  [f_{i},[f_{i},f_{i\pm 1}]_{q}]_{q^{-1}}=0
    \quad \text{if}\ \  |\alpha_i|=\bbar{0},  
\end{equation}
\begin{equation}\label{eq:DJ-rel6}    
  [e_{i},[e_{i+1},[e_{i},e_{i-1}]_{q}]_{q^{-1}}]=0, \quad  [f_{i},[f_{i+1},[f_{i},f_{i-1}]_{q}]_{q^{-1}}]=0
    \qquad \text{if}\ \ |\alpha_i|=\bbar{1},\,  mn\ne 2, 
\end{equation}
\begin{multline}\label{eq:DJ-rel7}   
  [e_{i-1},[e_{i+1},[e_{i-1},[e_{i+1},e_{i}]_{q}]_{1}]_{1}]_{q^{-1}}
  =[e_{i+1},[e_{i-1},[e_{i+1},[e_{i-1},e_{i}]_{q}]_{1}]_{1}]_{q^{-1}} \\
      \qquad \text{if}\ \ A^\us_{ii}\ne 0,\,  mn=2, 
\end{multline}
\begin{multline}\label{eq:DJ-rel8}       
  [f_{i-1},[f_{i+1},[f_{i-1},[f_{i+1},f_{i}]_{q}]_{1}]_{1}]_{q^{-1}}
  =[f_{i+1},[f_{i-1},[f_{i+1},[f_{i-1},f_{i}]_{q}]_{1}]_{1}]_{q^{-1}} \\ 
      \qquad \text{if}\ \ A^\us_{ii}\ne 0,\,  mn=2.
\end{multline}
\end{definition}

We note that $\UUDJ$ is defined exactly by the same relations, excluding~\eqref{eq:DJ-rel0}. Crucially, 
$\UDJ$ is a Hopf superalgebra with the coproduct $\DDJ$, counit $\eDJ$, antipode $\SDJ$ defined via:
\begin{equation}\label{eq:Hopf-DJ}
\begin{split}
  \DDJ\colon & \quad e_i\mapsto 1\otimes e_i + e_i\otimes k_i,\quad  
    f_i \mapsto f_i\otimes 1 + k_i^{-1} \otimes f_i, \quad k_i\mapsto k_i\otimes k_i,\\
  \eDJ\colon & \quad e_i\mapsto 0, \quad f_i\mapsto 0,\quad k_i\mapsto 1, \\
  \SDJ\colon & \quad e_i\mapsto -e_ik_i^{-1}, \quad f_i\mapsto -k_if_i,\quad k_i\mapsto k_i^{-1}.
\end{split}
\end{equation}

\begin{remark}\label{rem:DJ-Borel}
(a) Consider Borel subalgebras $U^{\DrJ,\geq}_q(L\ffsl)$, $U^{\DrJ,\leq}_q(L\ffsl)$ of $\UDJ$ generated by 
$\{e_i,k^{\pm 1}_i\}_{i\in \wI}$, $\{f_i,k^{\pm 1}_i\}_{i\in \wI}$, respectively. According to~\eqref{eq:Hopf-DJ} 
they are actually Hopf subalgebras. 

\noindent
(b) There is a natural Hopf pairing 
  $(\cdot,\cdot)^{\DrJ}\colon U^{\DrJ,\geq}_q(L\ffsl)\otimes U^{\DrJ,\leq}_q(L\ffsl) \to \bK$
which is non-degenerate unless $m=n$. Thus, the case $m=n$ is special as $\UDJ$ is no longer quasitriangular. 
We note that~\cite[Theorem~8.4.3]{Yam1999} provides a complete set of generators in the respective radicals of $(\cdot,\cdot)^{\DrJ}$.
\end{remark}

   %%%%%%%%%%%%%%%%%%%%%%%%%%%%%%%%%%%%%%%%%%%%%%%%%%%%%%%%%%%
   %%%%%%%%%%%%%%%%%%%%%%%%%%%%%%%%%%%%%%%%%%%%%%%%%%%%%%%%%%%

\subsection{Drinfeld realization}\label{ssec:Dr nonshifted}
\

In this paper, we are primarily interested in the new Drinfeld realization instead.

\begin{definition}\label{def:Dr-quantum-superalgebra}
For any $m,n$, $\us$ as above, the quantum loop superalgebra (in the Drinfeld realization) $\UDr$ is the $\bK$ 
superalgebra generated by $\{ e_{i,r}, f_{i,r}, h_{i,d}, k_{i}^{\pm 1}\}_{i\in I}^{r\in \BZ, d\ne 0}$, with the 
parities $|e_{i,r}|=|f_{i,r}|=|\alpha_{i}|$ and $|h_{i,d}|=|k_{i}|=\bbar{0}$, and subject to the following defining relations:
\begin{equation}\label{eq:loop-rel1} 
  [k_{i},k_{j}]=[k_{i},h_{j,d}]=[h_{i,d},h_{j,d'}]=0, \qquad  k_{i}^{\pm1}k_{i}^{\mp1}=k_{i}^{\mp 1}k_{i}^{\pm 1}=1, 
\end{equation}
\begin{equation}\label{eq:loop-rel2.1}
  k_{i}e_{j,r}k_{i}^{-1} = q^{A^\us_{ij}} e_{j,r}, \qquad  k_{i}f_{j,r}k_{i}^{-1} = q^{-A^\us_{ij}} f_{j,r},
\end{equation}
\begin{equation}\label{eq:loop-rel2.2}  
  [h_{i,d},e_{j,r}] = \frac{[dA^\us_{ij}]_{q}}{d} e_{j,r+d},  \qquad [h_{i,d},f_{j,r}] = -\frac{[dA^\us_{ij}]_{q}}{d} f_{j,r+d},
\end{equation}
\begin{equation}\label{eq:loop-rel3}  
  [e_{i,r},f_{j,t}] = \delta_{ij} \frac{\phi_{i,r+t}^{+}-\phi_{i,r+t}^{-}}{q-q^{-1}},  
\end{equation}
\begin{equation}\label{eq:loop-rel4.1}  
  [e_{i,r},e_{j,t}]=0, \quad [f_{i,r},f_{j,t}]=0 \qquad \text{if}\ \ A^\us_{ij}=0, 
\end{equation}
\begin{equation}\label{eq:loop-rel4.2}
  e_{i,r+1} e_{j,t} - q^{A^\us_{ij}} e_{i,r} e_{j,t+1}
  = (-1)^{|\alpha_i|\cdot |\alpha_j|} \big (q^{A^\us_{ij}} e_{j,t} e_{i,r+1} - e_{j,t+1} e_{i,r} \big),
\end{equation}
\begin{equation}\label{eq:loop-rel4.3}
  f_{i,r+1} f_{j,t} - q^{-A^\us_{ij}} f_{i,r} f_{j,t+1}
  = (-1)^{|\alpha_i|\cdot |\alpha_j|} \big (q^{- A^\us_{ij}} f_{j,t} f_{i,r+1} - f_{j,t+1} f_{i,r} \big), 
\end{equation}
\begin{equation}\label{eq:loop-rel5.1}
  \mathrm{Sym}_{r_1,r_2}\, [e_{i,r_{1}}, [e_{i,r_{2}}, e_{i\pm 1,t}]_{q}]_{q^{-1}}=0 
    \qquad \text{if}\ \  |\alpha_i|=\bbar{0}, 
\end{equation}
\begin{equation}\label{eq:loop-rel5.2}
  \mathrm{Sym}_{r_1,r_2}\, [f_{i,r_{1}}, [f_{i,r_{2}}, f_{i\pm 1,t}]_{q}]_{q^{-1}}=0 
    \qquad \text{if}\ \  |\alpha_i|=\bbar{0}, 
\end{equation}
\begin{equation}\label{eq:loop-rel6.1}
  \mathrm{Sym}_{r_1,r_2}\, [e_{i,r_{1}}, [e_{i+1,p}, [e_{i,r_{2}}, e_{i-1,t}]_{q}]_{q^{-1}}]=0 
    \qquad \text{if}\ \ |\alpha_i|=\bbar{1},
\end{equation}
\begin{equation}\label{eq:loop-rel6.2}
  \mathrm{Sym}_{r_1,r_2}\, [f_{i,r_{1}}, [f_{i+1,p}, [f_{i,r_{2}}, f_{i-1,t}]_{q}]_{q^{-1}}]=0 
    \qquad \text{if}\ \ |\alpha_i|=\bbar{1}. 
\end{equation}
Here, the loop Cartan generators $\{\phi^\pm_{i,\pm d}\}_{d\geq 0}$ are defined via
\begin{equation}\label{eq:h-nonshifted}
  \phi_{i}^{\pm}(z)=\sum_{d\geq 0} \phi_{i,\pm d}^{\pm}z^{\mp d}
  =k_{i}^{\pm1}\exp\Big(\pm (q-q^{-1}) \sum_{d\geq 1} h_{i,\pm d}z^{\mp d}\Big)
\end{equation}
and we also define the generating currents $e_i(z)=\sum_{r\in \BZ} e_{i,r} z^{-r}, f_i(z)=\sum_{r\in \BZ} f_{i,r} z^{-r}$.
\end{definition}

We note that $\UDr$ is a central quotient of the quantum affine superalgebra $\UUDr$ from~\cite{Yam1999}, where it was 
related to $\UUDJ$ via a superalgebra epimorphism $\Phi\colon\UUDr \twoheadrightarrow \UUDJ$ for $N>2$. This was shown 
to be an isomorphism in~\cite{HST2026} (also stated in~\cite{LYZ2024} when $|\alpha_i| |\alpha_{i+1}|=\bbar{0}$ 
for all $i\in \wI$). After taking central reduction, we thus obtain a superalgebra isomorphism 
\begin{equation}\label{eq:DR=DJ}
  \Phi_q\colon \UDJ \iso \UDr.
\end{equation}
Explicitly, the above identification is given by the following formulas:
\begin{equation}\label{eq:DJ-to-Dr map}
\begin{split}
 \Phi_q\colon\quad  
  & e_i\mapsto e_{i,0}, \quad f_i\mapsto f_{i,0},\quad  k^{\pm 1}_i\mapsto k^{\pm 1}_{i}  \qquad \forall\, i\in I,\\
  & k_0\mapsto (k_1\dots k_{N-1})^{-1},\\
  & e_0 \mapsto (k_1\dots k_{N-1})^{-1}\cdot  [\dots [f_{1,1}, f_{2,0}]_{q^{s_2}}, \dots, f_{N-1,0}]_{q^{s_{N-1}}},\\
  & f_0 \mapsto (-1)^{|2|+\dots+|N-1|} [e_{N-1,0},\dots, [e_{2,0}, e_{1,-1}]_{q^{-s_2}}\dots ]_{q^{-s_{N-1}}} \cdot k_1\dots k_{N-1}.
\end{split}
\end{equation}

\begin{remark}
The $m=n=1$ case is excluded above as $\UDJ,\UDr$ are not isomorphic.    
\end{remark}

We shall also need the $\mathfrak{gl}_{\us}$-version of the above construction.

\begin{definition}\label{def:Dr-quantum-gl}
For any $m,n$, $\us$ as above, the quantum loop superalgebra $\UDrgl$ is the $\bK$ superalgebra generated by 
$\{E_{i,r},F_{i,r}, K^\pm_{j,\pm d}\}_{1\leq i<N , 1\leq j\leq N}^{r\in \BZ, d\geq 0}$, with the parities 
$|E_{i,r}|=|F_{i,r}|=|\alpha_{i}|$ and $|K^\pm_{j,\pm d}|=\bbar{0}$, and subject to the following defining relations:
\begin{equation}\label{eq:loop-rel1.1-gl} 
  K^+_{j,0}K^-_{j,0} = K^-_{j,0}K^+_{j,0} = 1,
\end{equation}
\begin{equation}\label{eq:loop-rel1.2-gl}   
  [K_{i}^{\pm}(z),K_{j}^{\pm}(w)] = [K_{i}^{\pm}(z),K_{j}^{\mp}(w)] = 0, 
\end{equation}
\begin{equation}\label{eq:loop-rel2.1-gl}   
 K_{j}^{\pm}(z) E_{i}(w)= E_{i}(w)K_{j}^{\pm}(z)\cdot \frac{z-w}{q^{(\epsilon_j,\alpha_i)}z-q^{-(\epsilon_j,\alpha_i)}w}, 
\end{equation}
\begin{equation}\label{eq:loop-rel2.2-gl}  
 K_{j}^{\pm}(z) F_{i}(w)= F_{i}(w)K_{j}^{\pm}(z)\cdot \frac{q^{(\epsilon_j,\alpha_i)}z-q^{-(\epsilon_j,\alpha_i)}w}{z-w}, 
\end{equation}
\begin{equation}\label{eq:loop-rel3-gl}  
  [E_{i}(z), E_{j}(w)]=0, \quad [F_{i}(z), F_{j}(w)]=0 \qquad \text{if} \ \ A^{\us}_{ij}=0, 
\end{equation}
\begin{equation}\label{eq:loop-rel4-gl}    
  (q^{(\epsilon_{j+1},\alpha_i)}z-q^{-(\epsilon_{j+1},\alpha_i)}w) E_{i}(z) E_{j}(w) 
  = (-1)^{|\alpha_i|\cdot |\alpha_{j}|} (q^{(\epsilon_{j},\alpha_i)}z-q^{-(\epsilon_{j},\alpha_i)}w) E_{j}(w) E_{i}(z), 
\end{equation}
\begin{equation}\label{eq:loop-rel5-gl}    
  (-1)^{|\alpha_i|\cdot |\alpha_{j}|} (q^{(\epsilon_{j},\alpha_i)}z-q^{-(\epsilon_{j},\alpha_i)}w) F_{i}(z) F_{j}(w) 
  = (q^{(\epsilon_{j+1},\alpha_i)}z-q^{-(\epsilon_{j+1},\alpha_i)}w) F_{j}(w) F_{i}(z), 
\end{equation}
\begin{equation}\label{eq:loop-rel6-gl}  
  [E_{i}(z), F_{j}(w)]=\delta_{ij}\delta\!\left(\frac{z}{w}\right) 
  \frac{K_{i+1}^{+}(z)K_{i}^{+}(z)^{-1}-K_{i+1}^{-}(z)K_{i}^{-}(z)^{-1}}{q-q^{-1}}, 
\end{equation}
\begin{equation}\label{eq:loop-rel7.1-gl}    
  \mathrm{Sym}_{z_{1},z_{2}}\, [E_{i}(z_{1}), [E_{i}(z_{2}), E_{i\pm 1}(w)]_{q}]_{q^{-1}}=0 
    \qquad\text{if}\ \ |\alpha_i| = \bbar{0}, 
\end{equation}
\begin{equation}\label{eq:loop-rel7.2-gl}    
  \mathrm{Sym}_{z_{1},z_{2}}\, [F_{i}(z_{1}), [F_{i}(z_{2}), F_{i\pm 1}(w)]_{q}]_{q^{-1}}=0 
    \qquad\text{if}\ \ |\alpha_i| = \bbar{0}, 
\end{equation}
\begin{equation}\label{eq:loop-rel8.1-gl}    
  \mathrm{Sym}_{z_{1},z_{2}}\, [E_{i}(z_{1}), [E_{i+1}(y), [E_{i}(z_{2}), E_{i-1}(w)]_{q}]_{q^{-1}}]=0 
     \qquad\text{if}\ \ |\alpha_i| = \bbar{1},
\end{equation}
\begin{equation}\label{eq:loop-rel8.2-gl}    
  \mathrm{Sym}_{z_{1},z_{2}}\, [F_{i}(z_{1}), [F_{i+1}(y), [F_{i}(z_{2}), F_{i-1}(w)]_{q}]_{q^{-1}}]=0 
     \qquad\text{if}\ \ |\alpha_i| = \bbar{1},
\end{equation}
where the generating currents are defined via
$$
  E_i(z)=\sum_{r\in \BZ} E_{i,r}z^{-r},\qquad F_i(z)=\sum_{r\in \BZ} F_{i,r}z^{-r}, 
  \qquad K^\pm_j(z)=\sum_{d\geq 0} K^\pm_{j,\pm d} z^{\mp d}.
$$
\end{definition}

To relate the above two algebras, we consider the sequence $\{\tau_i\}_{i\in I}$ defined via 
\begin{equation*}%\label{eq:tau-sequence}
  \tau_i=q^{-(s_1+\dots+s_i)}  
\end{equation*}
so that $\tau_{i}/\tau_{i-1}=q^{-s_i}=q^{-1}_i$ for all $1<i<N$.

\begin{lemma}\label{lem:sl vs gl}
The assignment  
\begin{equation}\label{eq:sl vs gl assignment}
  e_i(z)\mapsto E_i(\tau_i z), \qquad f_i(z)\mapsto F_i(\tau_i z), \qquad
  \phi^\pm_i(z)\mapsto K^\pm_{i+1}(\tau_i z) (K^\pm_i(\tau_i z))^{-1}  \qquad \forall\, i\in I
\end{equation}
gives rise to a superalgebra embedding $\emb_q \colon \UDr \hookrightarrow \UDrgl$.
\end{lemma}

\begin{proof}
It is straightforward to check that the assignment~\eqref{eq:sl vs gl assignment} preserves the defining relations of $\UDr$, 
thus giving rise to a superalgebra homomorphism $\emb_q\colon \UDr \to \UDrgl$. The injectivity of $\emb_q$ follows from 
the triangular decomposition of both algebras, cf.~Proposition~\ref{prop:triangular-sl}.
\end{proof}

Consider the sequence $\{\lambda_j\}_{j=1}^N$ defined via 
\begin{equation*}%\label{eq:lambda-sequence}
  \lambda_j=q^{2s_1+\dots+2s_{j-1}+s_j}
\end{equation*}
so that $\lambda_{i+1} / \lambda_i = 1$ if $|\alpha_i|=\bbar{1}$, $\lambda_{i+1} / \lambda_i = q_i^2 = q_{i+1}^2$ 
if $|\alpha_i|=\bbar{0}$ for $i\in I$. We also define the series 
\begin{equation}\label{eq:C-series}
  C^\pm(z)=\sum_{d\geq 0} C^\pm_{\pm d} z^{\mp d}:= 
  (K^\pm_1(\lambda_1 z))^{s_1} (K^\pm_2(\lambda_2 z))^{s_2} \dots (K^\pm_N(\lambda_N z))^{s_N} \in \UDrgl[[z^{\mp 1}]].
\end{equation}
The coefficients $C^\pm_{\pm d}$ are central elements in $\UDrgl$. In the non-super case, this recovers the construction 
of~\cite[(3.21)]{FPT2022}. In fact, for $m\ne n$ we have the following analogue of~\cite[Lemma 3.22]{FPT2022} 
(whereas one needs to formally adjoin appropriate roots of finite Cartan elements):

\begin{lemma}\label{lem:gl-vs-sl decomposition}
For $m\ne n$, we have 
\begin{equation*}
  \UDrgl \simeq \UDr\otimes (\bK[\{C^\pm_{\pm d}\}_{d\geq 0}]/(C^+_0 C^-_0-1)).
\end{equation*}
In particular, the algebra $\UDr$ can also be realized as the quotient 
\begin{equation*}
  \UDr\simeq \UDrgl/(C^\pm(z) - \mathsf{f}^\pm(z))
\end{equation*}
for arbitrary series $\mathsf{f}^\pm(z)\in \bK[[z^{\mp 1}]]^\times$ with pairwise inverse constant terms. 
\end{lemma}

\begin{remark}
For $m=n$, we note that all $\{C^\pm_{\pm d}\}_{d\geq 0}$ are in the image of $\emb_q$ from Lemma~\ref{lem:sl vs gl}.    
\end{remark}

   %%%%%%%%%%%%%%%%%%%%%%%%%%%%%%%%%%%%%%%%%%%%%%%%%%%%%%%%%%%
   %%%%%%%%%%%%%%%%%%%%%%%%%%%%%%%%%%%%%%%%%%%%%%%%%%%%%%%%%%%

\subsection{RTT realization}\label{ssec:RTT nonshifted}
\ 

We shall now recall yet another quantum loop superalgebras that historically appeared first. 
Following~\cite{PS1981}, we consider the \emph{Perk--Schultz $R$-matrix} $R(z,w)\in \End(V\otimes V)[z,w]$ given by 
\begin{align*}%\label{eq:Perk-Schultz-R}    
  R(z,w) = \sum_{i,j,k,l} R_{ij,kl} E_{ij} \otimes E_{kl}
  &= \sum_i (zq_i-wq_i^{-1}) E_{ii}\otimes E_{ii} + \sum_{i\neq j} (z-w) E_{ii}\otimes E_{jj} \notag\\
  &\quad + w\sum_{j<i}(q_j-q_j^{-1})E_{ij}\otimes E_{ji} + z\sum_{j>i}(q_j-q_j^{-1})E_{ij}\otimes E_{ji},   
\end{align*}
which satisfies the famous quantum Yang--Baxter relation:
\begin{equation*}
  R_{12}(u,v) R_{13}(u,w) R_{23}(v,w) = R_{23}(v,w) R_{13}(u,w) R_{12}(u,v). 
\end{equation*}
With this choice of $R$-matrix, we can now apply the standard construction of~\cite{RS} (cf.~\cite{Zh2014}):

\begin{definition}\label{def:RLL-quantum-superalgebra}
The quantum loop superalgebra (in the RTT realization) $\URTT$ is a $\bK$ superalgebra generated 
by $\{t_{ij}^{(r)}, s_{ij}^{(-r)}\}_{1\leq i,j\leq N}^{r\geq 0}$, with the parities $|t_{ij}^{(r)}|=|s_{ij}^{(-r)}|=p_{ij}$, 
and subject to the following defining relations:
\begin{equation}\label{eq:zero-modes}
  t_{ii}^{(0)}s_{ii}^{(0)}=s_{ii}^{(0)}t_{ii}^{(0)}=1\quad \forall\, 1\leq i\leq N,\qquad 
  t_{ij}^{(0)}=s_{ji}^{(0)}=0\quad \forall\, 1\leq j<i\leq N,
\end{equation}
as well as the so-called \emph{RTT-relations}
\begin{equation*}
\begin{split}
  (TT)\colon\quad & R_{23}(z,w)T_{12}(z)T_{13}(w)=T_{13}(w)T_{12}(z)R_{23}(z,w), \\
  (SS)\colon\quad & R_{23}(z,w)S_{12}(z)S_{13}(w)=S_{13}(w)S_{12}(z)R_{23}(z,w),\\
  (TS)\colon\quad & R_{23}(z,w)T_{12}(z)S_{13}(w)=S_{13}(w)T_{12}(z)R_{23}(z,w),\\
  (ST)\colon\quad & R_{23}(z,w)S_{12}(z)T_{13}(w)=T_{13}(w)S_{12}(z)R_{23}(z,w),
\end{split}
\end{equation*}
taking place in $\URTT\otimes \End(V)\otimes \End(V)[[z,z^{-1},w,w^{-1}]]$, 
where $T(z), S(z)$ are given by
\begin{equation}\label{eq:L-matrices}
\begin{split}
  & T(z)=\sum_{1\leq i,j\leq N} \epsilon_{ij} t_{ij}(z)\otimes E_{ij} \in \URTT \otimes \End(V)[[z^{-1}]],
    \quad t_{ij}(z)=\sum_{r\geq 0} t_{ij}^{(r)}z^{-r} ,\\
  & S(z)=\sum_{1\leq i,j\leq N} \epsilon_{ij} s_{ij}(z)\otimes E_{ij} \in \URTT \otimes \End(V)[[z]],
    \quad s_{ij}(z)=\sum_{r \geq 0} s_{ij}^{(-r)}z^{r}.
\end{split}
\end{equation}
\end{definition}

Above we have used the standard ``leg notations''. Explicitly, given superalgebras $A_1,\ldots,A_k$, 
a pair $1\leq i < j\leq k$ and an element $M=\sum_{p} a_{p}\otimes b_{p}\in A_i\otimes A_j$, we set 
\begin{equation*}
  M_{ij}:=\sum_{p} 1^{\otimes (i-1)} \otimes a_{p}\otimes 1^{\otimes (j-i-1)} \otimes b_{p}\otimes 1^{\otimes (k-j)} 
    \in A_1\otimes \dots \otimes A_k.
\end{equation*}
Note that the matrices $T(z)$ and $S(z)$ admit Gauss decompositions due to~\eqref{eq:zero-modes}:
\begin{equation}\label{eq:Gauss decomposition}
  T(z) = \tilde{F}^+(z) \tilde{G}^+(z) \tilde{E}^+(z), \qquad S(z) = \tilde{F}^-(z) \tilde{G}^-(z) \tilde{E}^-(z),
\end{equation}
with 
\begin{equation*}%\label{eq:Gauss factors}
  \tilde{F}^{\pm}(z) = \sum_{i\geq j} \epsilon_{ij}\tilde{f}^{\pm}_{ij}(z) \otimes E_{ij}, \quad 
  \tE^{\pm}(z) = \sum_{i\leq j} \epsilon_{ij}\tilde{e}^{\pm}_{ij}(z) \otimes E_{ij}, \quad 
  \tilde{G}^{\pm}(z) = \sum_{1\leq i\leq N} \tilde{g}^{\pm}_{i}(z) \otimes E_{ii},
\end{equation*}
where $\tilde{e}_{ii}^{\pm}(z) = \tilde{f}_{ii}^{\pm}(z) = 1$. We set $\tilde{e}_{ji}^{\pm}(z)=\tilde{f}^{\pm}_{ij}(z)=0$ 
for $j>i$. We consider Gauss generators as $z^\#$-coefficients in matrix coefficients of 
$\tilde{F}^{\pm}(z), \tilde{G}^{\pm}(z), \tE^{\pm}(z)$ expanded as series in $z^{\mp1}$ ($j<i$):
\begin{align*}
  & \tilde{e}_{ji}^{+}(z) = \sum_{r\geq 0} \tilde{e}_{ji}^{(r)}z^{-r}, \quad 
    \tilde{e}_{ji}^{-}(z) = \sum_{r>0} \tilde{e}_{ji}^{(-r)}z^{r}, \\ 
  & \tilde{f}_{ij}^{+}(z) = \sum_{r>0} \tilde{f}_{ij}^{(r)}z^{-r}, \quad  
    \tilde{f}_{ij}^{-}(z) = \sum_{r\geq 0} \tilde{f}_{ij}^{(-r)}z^{r}, \quad
    \tilde{g}_{i}^{\pm}(z) = \tilde{g}_{i}^{\pm} + \sum_{r>0} \tilde{g}_{i}^{(\pm r)}z^{\mp r}.
\end{align*}
The Gauss decomposition then yields, cf.~\eqref{eq:supermatrix product}:
\begin{equation*}%\label{eq:Gauss factorization}
    t_{ij}(z) = \sum_{1\leq k\leq N} \tilde{f}^{+}_{ik}(z) \tilde{g}^{+}_{k}(z) \tilde{e}^{+}_{kj}(z), \qquad 
    s_{ij}(z) = \sum_{1\leq k\leq N} \tilde{f}^{-}_{ik}(z) \tilde{g}^{-}_{k}(z) \tilde{e}^{-}_{kj}(z).
\end{equation*}
We also note that 
  $t_{ii}^{(0)} s_{ii}^{(0)} = s_{ii}^{(0)} t_{ii}^{(0)} = \tilde{g}^{+}_{i} \tilde{g}^{-}_{i} 
   = \tilde{g}^{-}_{i}\tilde{g}^{+}_{i} = 1$.

In fact, $\URTT$ is actually a Hopf superalgebra, with the coproduct $\DRTT$, counit $\varepsilon^{\RTT}$, and 
antipode $S^{\RTT}$ defined via:  
\begin{equation}\label{eq:RTT coproduct}
\begin{split}
  \DRTT & \colon \quad T(z) \mapsto T(z) \otimes T(z), \qquad S(z) \mapsto  S(z) \otimes S(z),\\
  \varepsilon^{\RTT} & \colon \quad T(z) \mapsto \Id, \qquad S(z) \mapsto  \Id,\\
  S^{\RTT} & \colon \quad T(z) \mapsto T(z)^{-1}, \qquad S(z) \mapsto  S(z)^{-1}.
\end{split}
\end{equation}
Invoking $\epsilon_{ik}\epsilon_{kj}\epsilon_{ijk} = \epsilon_{ij}$, this implies the following explicit formulas 
for the coproduct:
\begin{equation}\label{eq:RTT coproduct explicit}
  \DRTT(t_{ij}(z)) = \sum_{1\leq k\leq N} t_{ik}(z)\otimes t_{kj}(z), \qquad 
  \DRTT(s_{ij}(z)) = \sum_{1\leq k\leq N} s_{ik}(z)\otimes s_{kj}(z).
\end{equation}

Any pair $\sg=(\sg^+,\sg^-)$ of series 
\begin{equation}\label{eq:g-data}
  \sg^\pm=\sg^\pm(z)=\sum_{r\geq 0} \sg^\pm_{\pm r} z^{\mp r}\in \bK[[z^{\mp 1}]]^\times \quad 
  \mathrm{with} \quad \sg^+_0\sg^-_0=1
\end{equation}
gives rise to superalgebra automorphism 
\begin{equation}\label{eq:mu-automorphism}
   \mu_{\sg}\colon  \URTT \iso \URTT \quad \mathrm{given\ by} \quad 
   T(z)\mapsto \sg^+(z)T(z),\ \  S(z)\mapsto \sg^-(z)S(z).
\end{equation}
Similarly to~\cite{MNO1996}, we define $\URTTsl$ to consist of elements stable under these automorphisms:
\begin{equation}\label{eq:RTT sl-vs-gl}
  \URTTsl = \big\{x\in \URTT \,\big|\, \mu_{\sg}(x)=x  
   \ \mathrm{for\ all} \ \sg \ \mathrm{of\ \eqref{eq:g-data}} \big\}.  
\end{equation}
In analogy with~\cite{Tsy2020}, we note that $\URTTsl$ can also be realized as a central reduction of $\URTT$ 
for $m\ne n$, see Lemma~\ref{lem:gl-vs-sl decomposition RTT}.

   %%%%%%%%%%%%%%%%%%%%%%%%%%%%%%%%%%%%%%%%%%%%%%%%%%%%%%%%%%%
   %%%%%%%%%%%%%%%%%%%%%%%%%%%%%%%%%%%%%%%%%%%%%%%%%%%%%%%%%%%

\subsection{Interplay between Drinfeld and RTT realizations}\label{ssec:Dr vs RTT nonshfted}
\ 

We consider the following currents with coefficients in $\URTT$:
\begin{equation*}
  \tE_i(z) := \te_{i,i+1}^{+}(z)-\te_{i,i+1}^{-}(z), \qquad  
  \tF_i(z) := \tf_{i+1,i}^{+}(z)-\tf_{i+1,i}^{-}(z).
\end{equation*}

The following result is a super analogue of~\eqref{eq:Dr-to-RTT intro}, cf.~\cite{HST2026}:

\begin{theorem}\label{thm:RTT vs Drinfeld gl}
The assignment (for all $1\leq i<N$, $1\leq j\leq N$)
\begin{equation}\label{eq:Dr-to-RTT assignment}
  E_{i}(z)\mapsto \frac{\tE_i(z)}{q-q^{-1}}, \quad F_{i}(z)\mapsto (-1)^{|i|}\frac{\tF_i(z)}{q-q^{-1}}, 
  \quad K^\pm_j(z)\mapsto \tg^\pm_j(z) 
\end{equation}
gives rise to the superalgebra isomorphism $\Upsilon_q \colon \UDrgl \iso \URTT$. 
\end{theorem}

Combining this theorem with Lemma~\ref{lem:sl vs gl}, we obtain the following:

\begin{corollary}\label{cor:Drinfeld sl vs RTT gl}
The assignment 
\begin{equation*}
  e_{i}(z)\mapsto \frac{\tE_i(\tau_i z)}{q-q^{-1}}, \quad f_{i}(z)\mapsto (-1)^{|i|}\frac{\tF_i(\tau_i z)}{q-q^{-1}}, \quad
  \phi^\pm_i(z)\mapsto \tg^\pm_{i+1}(\tau_i z) (\tg^\pm_{i}(\tau_i z))^{-1} \quad \forall\, i\in I     
\end{equation*}
gives rise to the superalgebra embedding $\UDr \hookrightarrow \URTT$. Moreover, we have 
\begin{equation*}
  k^{\pm1}_i \mapsto \tg^\pm_{i+1} (\tg^{\pm}_i)^{-1}, \qquad 
  h_{i,\pm 1} \mapsto \frac{\pm \tau_i^{\mp 1}}{q-q^{-1}} 
    \left(\tg^{(\pm1)}_{i+1} (\tg^{\pm}_{i+1})^{-1} - \tg^{(\pm1)}_{i} (\tg^{\pm}_{i})^{-1} \right) \qquad \forall\, i\in I.
\end{equation*}
\end{corollary}

We note that coefficients of $\{\tE_i(z), \tF_i(z), \tg^\pm_{i+1}(z) (\tg^\pm_{i}(z))^{-1}\}_{i\in I}$ are clearly stable 
under all $\mu_{\sg}$ of~\eqref{eq:mu-automorphism}. Similarly to~\cite{MNO1996,Tsy2020}, they actually generate 
the subspace of all such invariants:

\begin{corollary}\label{cor:Drinfeld sl vs RTT sl}
We have $\Upsilon_q\circ \emb_q\colon \UDr \iso \URTTsl$.
\end{corollary}

As an immediate corollary of Theorem~\ref{thm:RTT vs Drinfeld gl}, we see that coefficients of 
\begin{equation*}%\label{eq:Berezinian}
  \Ber^\pm(z)=\sum_{d\geq 0} \mathsf{B}^\pm_{\pm d} z^{\mp d}:=\Upsilon_q(C^\pm(z))= 
  (\tg^\pm_1(\lambda_1 z))^{s_1} \dots (\tg^\pm_N(\lambda_N z))^{s_N} \in \URTT[[z^{\mp 1}]]
\end{equation*}
are central elements in $\URTT$, called the \emph{quantum Berezinians}\footnote{This terminology is actually compatible 
with the classical definition that uses only matrices $T(z),S(z)$ and their inverses instead of their Gauss decomposition. 
The proof is similar to~\cite{G2005} establishing the superYangian~counterpart.}.  
Moreover, Lemma~\ref{lem:gl-vs-sl decomposition} implies:

\begin{lemma}\label{lem:gl-vs-sl decomposition RTT}
For $m\ne n$, we have 
\begin{equation*}
  \URTT \simeq \URTTsl \otimes (\bK[\{\mathsf{B}^\pm_{\pm d}\}_{d\geq 0}]/(\mathsf{B}^+_0\mathsf{B}^-_0-1)).
\end{equation*}
In particular, the algebra $\URTTsl$ can also be realized as the quotient 
\begin{equation*}
  \URTTsl\simeq \URTT/(\Ber^\pm(z) - \mathsf{f}^\pm(z))
\end{equation*}
for arbitrary series $\mathsf{f}^\pm(z)\in \bK[[z^{\mp 1}]]^\times$ with pairwise inverse constant terms. 
\end{lemma}

   %%%%%%%%%%%%%%%%%%%%%%%%%%%%%%%%%%%%%%%%%%%%%%%%%%%%%%%%%%%
   %%%%%%%%%%%%%%%%%%%%%%%%%%%%%%%%%%%%%%%%%%%%%%%%%%%%%%%%%%%

\subsection{Interplay between Drinfeld--Jimbo and RTT realizations}
\

The composition of isomorphisms $\Phi_q$ from~\eqref{eq:DR=DJ} and $\Upsilon_q\circ \emb_q$ from 
Corollary~\ref{cor:Drinfeld sl vs RTT sl} gives rise to the superalgebra isomorphism 
\begin{equation}\label{eq:DJ-vs-RTT}
  \Psi_q=\Upsilon_q\circ \emb_q\circ \Phi_q\colon \quad \UDJ \iso \URTTsl. 
\end{equation}
We shall first evaluate $\Psi_q$ on the generators:

\begin{corollary}\label{cor:Psi-explicit}
The isomorphism $\Psi_q$ of~\eqref{eq:DJ-vs-RTT} maps generators as follows:
\begin{equation}\label{eq:DJ-to-RTT formulas}
\begin{split}
  & e_i \mapsto \frac{\te^{(0)}_{i,i+1}}{q-q^{-1}}, \qquad 
    f_i \mapsto (-1)^{|i|+1}\frac{\tf^{(0)}_{i+1,i}}{q-q^{-1}}, \qquad 
    k_i^{\pm 1} \mapsto \big(\tg^{+}_{i+1} (\tg^{+}_{i})^{-1}\big)^{\pm 1} \qquad \forall\, i \in I, \\
  & e_0 \mapsto c_e\cdot \tg^+_1(\tg^+_N)^{-1}\tf^{(1)}_{N1}, \qquad 
    f_0 \mapsto c_f\cdot \te^{(-1)}_{1N}\tg^-_1(\tg^-_N)^{-1}, \qquad 
    k^{\pm 1}_0 \mapsto \big(\tg^+_1(\tg^+_N)^{-1}\big)^{\pm 1},
\end{split}
\end{equation}
with constants $c_e = \frac{(-1)^{|1|}\tau_1^{-1}}{q-q^{-1}}\prod_{i=2}^{N-1}\epsilon_{i-1,i+1,i}$ and   
$c_f = \frac{-\tau_1}{q-q^{-1}} \prod_{i=2}^{N-1} \epsilon_{i-1,i+1,i}$.
\end{corollary}

\begin{proof}
By~\eqref{eq:Dr-to-RTT assignment}, we note that $\Upsilon_q\circ \emb_q$ maps $k_i \mapsto \tg^{+}_{i+1} (\tg^{+}_{i})^{-1}$ and
\begin{equation*}
   e_{i,0} \mapsto \frac{\te^{(0)}_{i,i+1}}{q-q^{-1}}, \quad 
   f_{i,0} \mapsto (-1)^{|i|+1}\frac{\tf^{(0)}_{i+1,i}}{q-q^{-1}}, \quad 
   e_{i,-1} \mapsto -\frac{\tau_i\te^{(-1)}_{i,i+1}}{q-q^{-1}}, \quad 
   f_{i,1} \mapsto (-1)^{|i|}\frac{\tau_i^{-1} \tf^{(1)}_{i+1,i}}{q-q^{-1}} 
\end{equation*}
for all $i\in I$, implying the stated formulas for the images of all generators, besides for $e_0,f_0$. 
Let us now evaluate $\Psi_q(e_0)$ using Lemma \ref{lem:iterative ef} and Corollary~\ref{cor:ef-nested}:
\begin{equation*}
\begin{split}
   e_0 \mapsto & \tg^+_1(\tg^+_N)^{-1} \cdot 
     \left[ \left[\dots \left[\frac{(-1)^{|1|}\tau_1^{-1} \tf^{(1)}_{21}}{q-q^{-1}}, 
           -\frac{(-1)^{|2|}\tf^{(0)}_{32}}{q-q^{-1}} \right]_{q^{s_2}}, 
           \dots\right]_{q^{s_{N-2}}}, -\frac{(-1)^{|N-1|}\tf^{(0)}_{N,N-1}}{q-q^{-1}} \right]_{q^{s_{N-1}}} \\
   &= \tg^+_1(\tg^+_N)^{-1} \cdot \frac{(-1)^{|1|}\tau_1^{-1}}{q-q^{-1}}
      \prod_{i=2}^{N-1} \epsilon_{i-1,i+1,i} \cdot \tf^{(1)}_{N1}
    =c_e\cdot \tg^+_1(\tg^+_N)^{-1}\tf^{(1)}_{N1}.
\end{split}
\end{equation*}
Similarly, we have
\begin{equation*}
\begin{split}
   f_0 \mapsto & (-1)^{|2|+\dots+|N-1|} 
     \left[\frac{\te^{(0)}_{N-1,N}}{q-q^{-1}},\left[\dots, \left[\frac{\te^{(0)}_{23}}{q-q^{-1}}, 
           -\frac{\tau_1\te^{(-1)}_{12}}{q-q^{-1}}\right]_{q^{-s_2}}\dots \right]_{q^{-s_{N-2}}}\right]_{q^{-s_{N-1}}} \cdot 
     \tg^-_1 (\tg^-_N)^{-1} \\
   &= \frac{-\tau_1}{q-q^{-1}} \prod_{i=2}^{N-1} \epsilon_{i-1,i+1,i} \cdot \te^{(-1)}_{1N} \tg^-_1 (\tg^-_N)^{-1} 
    = c_f\cdot \te^{(-1)}_{1N}\tg^-_1(\tg^-_N)^{-1},
\end{split}
\end{equation*}
where we replaced $\tg^+_N (\tg^+_1)^{-1}$ with $\tg^-_1 (\tg^-_N)^{-1}$ in order to keep only Gaussian generators of $S(z)$.
\end{proof}

\begin{remark}\label{rem:sign-check}
We note that one can directly check that the assignment~\eqref{eq:DJ-to-RTT formulas} indeed gives rise to a superalgebra  
homomorphism $\UDJ \to \URTT$. In particular, the defining relations~\eqref{eq:DJ-rel1} and~\eqref{eq:DJ-rel2} are preserved 
due to Lemma~\ref{lem:cartan-ef}. Likewise,~\eqref{eq:DJ-rel3} is preserved due to Lemma~\ref{lem:ef commutativity}. 
Specifically, according to Lemma~\ref{lem:ef commutativity}(3), for $i\in I$ we have 
\begin{equation*}
\begin{split}
  [e_i,f_i] \mapsto \left[\frac{\te^{(0)}_{i,i+1}}{q-q^{-1}},\frac{-(-1)^{|i|}\tf^{(0)}_{i+1,i}}{q-q^{-1}}\right] 
  &= -(-1)^{|i|}\frac{q_i-q_i^{-1}}{(q-q^{-1})^{2}}(\tg^-_{i+1}(\tg^-_i)^{-1} - \tg^+_{i+1}(\tg^+_i)^{-1}) \\
  &= \frac{\tg^+_{i+1}(\tg^+_i)^{-1} - \tg^-_{i+1}(\tg^-_i)^{-1}}{q-q^{-1}},
\end{split}
\end{equation*}
which coincides with the image of $\frac{k_i - k_i^{-1}}{q-q^{-1}}$. 
Likewise, according to Lemma~\ref{lem:ef commutativity}(4) we have:
\begin{equation*}
  [e_0,f_0] \mapsto c_e c_f[\tf^{(1)}_{N1}, \te^{(-1)}_{1N}] 
  = -c_e c_f (q_1-q_1^{-1}) \left( \tg^+_1(\tg^+_N)^{-1} - \tg^{-}_1(\tg^-_N)^{-1} \right),
\end{equation*}
which coincides with the image of $\frac{k_0 - k_0^{-1}}{q-q^{-1}}$ as $-c_e c_f (q_1-q_1^{-1})=\frac{1}{q-q^{-1}}$. 
Finally, the compatibility of~\eqref{eq:DJ-to-RTT formulas} with the remaining relations is directly checked on the 
RTT side (while the verification of~\eqref{eq:DJ-rel4}--\eqref{eq:DJ-rel6} is elementary, we note that 
verification of~\eqref{eq:DJ-rel7}--\eqref{eq:DJ-rel8} for $mn=2$ is more tedious). 
\end{remark}

We shall now show that $\Psi_q$ is actually a Hopf superalgebra isomorphism, 
see~\eqref{eq:Hopf-DJ} and~\eqref{eq:RTT coproduct}.

\begin{lemma}\label{lem:Hopf matching}
$\Psi_q$ of~\eqref{eq:DJ-vs-RTT} is a Hopf superalgebra isomorphism.
\end{lemma}

\begin{proof}
According to Corollary~\ref{cor:Psi-explicit}, the map $\Psi_q$ clearly intertwines the counits. It thus suffices to verify 
that it intertwines coproducts: $(\Psi_q\otimes \Psi_q)\circ \DDJ(x) = \Delta^{\RTT}(\Psi_q(x))$. For $i\in I$, we have: 
\begin{equation*}
  \DDJ(e_i) = 1\otimes e_i + e_i \otimes k_i 
  \mapsto 1\otimes \frac{\te^{(0)}_{i,i+1}}{q-q^{-1}} + \frac{\te^{(0)}_{i,i+1}}{q-q^{-1}} \otimes  \tg_{i+1}^+ (\tg_i^+)^{-1} 
  = \DRTT\left(\frac{\te^{(0)}_{i,i+1}}{q-q^{-1}}\right),
\end{equation*}
\begin{equation*}
\begin{split}
  \DDJ(f_i) =& f_i \otimes 1 + k_i^{-1} \otimes f_i \\
  &\mapsto (-1)^{|i|+1}\frac{\tf^{(0)}_{i+1,i}}{q-q^{-1}} \otimes 1 
    + (-1)^{|i|+1} \tg_{i+1}^- (\tg_i^-)^{-1} \otimes \frac{\tf^{(0)}_{i+1,i}}{q-q^{-1}} 
  = \DRTT\left((-1)^{|i|+1}\frac{\tf^{(0)}_{i+1,i}}{q-q^{-1}}\right),
\end{split}
\end{equation*}
\begin{equation*}
  \DDJ(k_i) = k_i \otimes k_i \mapsto \tg^{+}_{i+1} (\tg^+_{i})^{-1} \otimes \tg^{+}_{i+1} (\tg^+_{i})^{-1} = 
  \DRTT(\tg^{+}_{i+1} (\tg^+_{i})^{-1}),
\end{equation*}
with all the last equalities due to Lemma \ref{lem:zero-coproducts-rtt}. 
Likewise, we also have 
\begin{equation*}
\begin{split}
  \DDJ(e_0) &= 1\otimes e_0 + e_0 \otimes k_0 \\
    & \mapsto 1\otimes c_e \tg^+_1(\tg^+_N)^{-1}\tf^{(1)}_{N1} 
      + c_e \tg^+_1(\tg^+_N)^{-1}\tf^{(1)}_{N1} \otimes \tg^+_1(\tg^+_N)^{-1} 
      = \DRTT(c_e \tg^+_1(\tg^+_N)^{-1} \tf^{(1)}_{N1}), \\
  \DDJ(f_0) &= f_0 \otimes 1 + k_0^{-1} \otimes f_0 \\
    & \mapsto c_f \te^{(-1)}_{1N}\tg^-_1(\tg^-_N)^{-1} \otimes 1 
      + c_f \tg^-_1(\tg^-_N)^{-1} \otimes \te^{(-1)}_{1N}\tg^-_1(\tg^-_N)^{-1} 
      = \DRTT(c_f \te^{(-1)}_{1N}\tg^-_1(\tg^-_N)^{-1}), \\
  \DDJ(k_0) &= k_0 \otimes k_0 \mapsto \tg^+_1(\tg^+_N)^{-1} \otimes \tg^+_1(\tg^+_N)^{-1} = \DRTT(\tg^+_1(\tg^+_N)^{-1}),
\end{split}
\end{equation*}
where we used $\DRTT(\tf^{(1)}_{N1})=\tf^{(1)}_{N1}\otimes 1 + \tg^+_N(\tg^+_1)^{-1}\otimes \tf^{(1)}_{N1}$,  
$\DRTT(\te^{(-1)}_{1N})=1\otimes \te^{(-1)}_{1N} + \te^{(-1)}_{1N}\otimes (\tg^-_1)^{-1} \tg^-_N$ from 
Proposition~\ref{prop:one-mode-coproduct} (for $i=N,j=1$ sums in~(\ref{eq:coproduct e-1},~\ref{eq:coproduct f1}) 
contain only one term $k=1, l=N$).
\end{proof}

Consider the ``Drinfeld--Jimbo'' coproduct 
\begin{equation}\label{eq:Delta-nonshifted}
  \Delta\colon \UDr\to \UDr\otimes \UDr 
\end{equation}  
induced from $\DDJ$ through the isomorphism $\Phi_q$. 
According to Lemma~\ref{lem:Hopf matching}, $\Delta$ can also be thought of as a pull-back of the coproduct $\DRTT$ on 
$\URTT$ under the embedding $\Upsilon_q \circ \emb_q$. In general, no explicit formulas for the coproduct $\Delta(x)$ 
were previously known, except for $x\in\{e_{i,0}, f_{i,0},k_i\}_{i\in I}$. We shall now derive a super version 
of~\cite[Theorem~10.14]{FT2019}:

\begin{proposition}\label{cor:explicit coproduct}
For any $i\in I$, we have
\begin{equation}\label{eq:h1-image}
\begin{split}
  \Delta(h_{i,1}) =\, & h_{i,1} \otimes 1 + 1\otimes h_{i,1} \\
  &+ (q-q^{-1})^2 \sum_{k\leq i+1\leq l} \epsilon_{i+1,l,k} q_{i+1}^{\delta_{i+1,l}-\delta_{i+1,k}} 
     (\tau_i^{-1}\tau_k) \bar{E}^{(0)}_{i+1,l}\bar{B}^+_{k,i+1} \otimes \bar{F}^{(1)}_{lk} \\
  &- (q-q^{-1})^2\sum_{k\leq i\leq l }\epsilon_{ilk}q_{i}^{\delta_{i,l}-\delta_{i,k}} (\tau_i^{-1}\tau_k) 
     \bar{E}^{(0)}_{il}\bar{B}^+_{ki} \otimes \bar{F}^{(1)}_{lk} ,
\end{split}
\end{equation}
\begin{equation}\label{eq:h-1-image}
\begin{split}
  \Delta(h_{i,-1}) =\, & h_{i,-1} \otimes 1 + 1\otimes h_{i,-1} \\
  & + (q-q^{-1})^{2}\sum_{k\leq i+1\leq l}\epsilon_{i+1,l,k}(-1)^{p_{k,i+1}}q_{i+1}^{-\delta_{i+1,l}+\delta_{i+1,k}} 
    (\tau_i\tau_k^{-1}) \bar{E}^{(-1)}_{kl} \otimes \bar{B}^-_{i+1,k}\bar{F}^{(0)}_{l,i+1} \\
  & - (q-q^{-1})^{2}\sum_{k\leq i\leq l }\epsilon_{ilk}(-1)^{p_{k,i}}q_{i}^{-\delta_{i,l}+\delta_{i,k}} 
    (\tau_i\tau_k^{-1}) \bar{E}^{(-1)}_{kl} \otimes \bar{B}^-_{ik}\bar{F}^{(0)}_{li},
\end{split}
\end{equation}
\begin{equation}\label{eq:e-1-image}
  \Delta(e_{i,-1}) = 1 \otimes e_{i,-1} + (q-q^{-1})^2\sum_{k\leq i < l} 
  \epsilon_{ilk} (-1)^{p_{k,i+1}} q_i^{-1+\delta_{ik}} (\tau_i \tau_k^{-1})
  \bar{E}^{(-1)}_{kl} \otimes  \bar{B}^{-}_{ik} \bar{F}^{(0)}_{l,i+1}\phi^-_{i,0},
\end{equation}
\begin{equation}\label{eq:f1-image}
  \Delta(f_{i,1}) = f_{i,1} \otimes 1 + (q-q^{-1})^2 \sum_{k\leq i < l} \epsilon_{ilk} (-1)^{p_{k,i}} 
  q_{i+1}^{-1+\delta_{i+1,l}} (\tau_i^{-1} \tau_k)
  \bar{E}^{(0)}_{i+1,l} \bar{B}^+_{ki} \phi^+_{i,0} \otimes \bar{F}^{(1)}_{lk},
\end{equation}
where 
  $\{ \bar{E}^{(0)}_{ba}, \bar{E}^{(-1)}_{ba}, \bar{F}^{(0)}_{ab}, \bar{F}^{(1)}_{ab}, \bar{B}^{+}_{ba}, \bar{B}^{-}_{ab} \}
    _{1\leq b< a \leq N}$ 
are defined via nested $q$-supercommutators: 
\begin{equation*}
  \bar{E}^{(0)}_{ba} :=
  \prod_{b<c<a} \big(\epsilon_{b,c+1,c} (-1)^{s_c}\big) \cdot 
     [e_{a-1,0}\, \dots, [e_{b+1,0}, e_{b,0}]_{q^{-s_{b+1}}} \dots]_{q^{-s_{a-1}}}, 
\end{equation*}
\begin{equation*}
  \bar{E}^{(-1)}_{ba} 
  := \prod_{b<c<a} \big(\epsilon_{b,c+1,c} (-1)^{s_c}\big)  \cdot 
     [e_{a-1,0}\, \dots, [e_{b+1,0}, e_{b,-1}]_{q^{-s_{b+1}}} \dots]_{q^{-s_{a-1}}}, 
\end{equation*}
\begin{equation*}
  \bar{F}^{(0)}_{ab} 
  := \prod_{b<c<a} \epsilon_{b,c+1,c} \cdot 
     [\dots [f_{b,0}, f_{b+1,0}]_{q^{s_{b+1}}}, \dots, f_{a-1,0}]_{q^{s_{a-1}}}, 
\end{equation*}
\begin{equation*}
  \bar{F}^{(1)}_{ab} 
  := \prod_{b<c<a} \epsilon_{b,c+1,c} \cdot 
     [\dots [f_{b,1}, f_{b+1,0}]_{q^{s_{b+1}}}, \dots, f_{a-1,0}]_{q^{s_{a-1}}},
\end{equation*}
\begin{equation*}
  \bar{B}^{+}_{ba} 
  := -\prod_{b<c<a} \big(\epsilon_{b,c+1,c} (-1)^{s_c}\big) \cdot 
     [e_{a-1,0}\, \dots, [e_{b+1,0}, e_{b,0}]_{q^{s_{b+1}}} \dots]_{q^{s_{a-1}}}, 
\end{equation*}
\begin{equation*}
  \bar{B}^{-}_{ab} 
  := -\prod_{b<c<a} \epsilon_{b,c+1,c} \cdot 
     [\dots [f_{b,0}, f_{b+1,0}]_{q^{-s_{b+1}}}, \dots, f_{a-1,0}]_{q^{-s_{a-1}}},
\end{equation*}
while for $1\leq a \leq N$ we also set 
\[
  \bar{E}^{(0)}_{aa} = \bar{B}^{+}_{aa} = (q-q^{-1})^{-1}, \quad 
  \bar{F}^{(0)}_{aa} = \bar{B}^{-}_{aa} = (-1)^{|a|+1}(q-q^{-1})^{-1}, \quad
  \bar{E}^{(-1)}_{aa} = \bar{F}^{(1)}_{aa} = 0.
\]
\end{proposition}

\begin{proof}
By Corollary~\ref{cor:Drinfeld sl vs RTT gl}, we have 
\[
  \Upsilon_q \circ \emb_q\colon \quad
  \phi^\pm_{i,0}\mapsto \tg^\pm_{i+1} (\tg^\pm_i)^{-1}, \quad 
  h_{i,\pm 1} \mapsto \frac{\pm \tau_i^{\mp 1}}{q-q^{-1}} 
   \left(\tg^{(\pm1)}_{i+1} (\tg^{\pm}_{i+1})^{-1} - \tg^{(\pm1)}_{i} (\tg^{\pm}_{i})^{-1} \right).
\]
According to Proposition~\ref{prop:one-mode-coproduct} and Lemma~\ref{lem:zero-coproducts-rtt}
(combined with Lemma~\ref{lem:cartan-ef} and Corollary~\ref{cor:B-nested}), we have
\begin{equation*}
  \DRTT \big(\tg^{(1)}_{i} (\tg^{+}_{i})^{-1} \big) 
  = \tg^{(1)}_{i} (\tg^{+}_{i})^{-1}  \otimes 1 + 1 \otimes \tg^{(1)}_{i} (\tg^{+}_{i})^{-1} 
  + \sum_{k\leq i\leq l} \epsilon_{ilk}q_{i}^{\delta_{i,l}-\delta_{i,k}}\te^{(0)}_{il}B^+_{ki} \otimes \tf^{(1)}_{lk},
\end{equation*}
\begin{equation*}
  \DRTT \big(\tg^{(-1)}_{i} (\tg^{-}_{i})^{-1} \big) 
  = \tg^{(-1)}_{i} (\tg^{-}_{i})^{-1} \otimes 1 + 1 \otimes \tg^{(-1)}_{i} (\tg^{-}_{i})^{-1} 
  + \sum_{k\leq i\leq l} \epsilon_{ilk}q_{i}^{-\delta_{i,l}+\delta_{i,k}} \te^{(-1)}_{kl} \otimes B^-_{ik}\tf^{(0)}_{li},
\end{equation*}
\begin{equation*}
  \DRTT(\te_{i,i+1}^{(-1)}) = 1 \otimes \te^{(-1)}_{i,i+1} + \sum_{k\leq i < l} \epsilon_{ilk} q_i^{-1+\delta_{ik}} \, 
  \te^{(-1)}_{kl} \otimes  B^{-}_{ik} \tf^{(0)}_{l,i+1}\tg^{-}_{i+1}(\tg^{-}_i)^{-1},
\end{equation*}
\begin{equation*}
  \DRTT(\tf_{i+1,i}^{(1)}) = \tf_{i+1,i}^{(1)} \otimes 1 + \sum_{k\leq i < l} \epsilon_{ilk} 
  q_{i+1}^{-1+\delta_{i+1,l}} \, 
  \te^{(0)}_{i+1,l} B^+_{ki} \tg^+_{i+1} (\tg^+_i)^{-1}\otimes \tf^{(1)}_{lk}.
\end{equation*}
Combining these with the nested $q$-supercommutator formulas of Corollaries~\ref{cor:ef-nested},~\ref{cor:B-nested} and using 
\begin{equation*}%\label{eq:nested Dr-vs-RTT}
\begin{split}
  & \bar{E}^{(0)}_{ba} = \emb_q^{-1} \circ \Upsilon_q^{-1}\left( \frac{\te^{(0)}_{ba}}{q-q^{-1}} \right), \qquad 
    \bar{E}^{(-1)}_{ba} = \emb_q^{-1} \circ \Upsilon_q^{-1}\left(\frac{-\tau_b\te^{(-1)}_{ba}}{q-q^{-1}} \right), \\
  & \bar{F}^{(0)}_{ab} = \emb_q^{-1} \circ \Upsilon_q^{-1}\left( \frac{(-1)^{|b|+1}\tf^{(0)}_{ab}}{q-q^{-1}} \right), \qquad 
    \bar{F}^{(1)}_{ab} = \emb_q^{-1} \circ \Upsilon_q^{-1}\left( \frac{(-1)^{|b|}\tau_b^{-1}\tf^{(1)}_{ab}}{q-q^{-1}} \right), \\
  & \bar{B}^{+}_{ba} = \emb_q^{-1} \circ \Upsilon_q^{-1}\left( \frac{B^+_{ba}}{q-q^{-1}} \right), \qquad 
    \bar{B}^{-}_{ab} = \emb_q^{-1} \circ \Upsilon_q^{-1}\left( \frac{(-1)^{|b|+1}B^-_{ab}}{q-q^{-1}} \right), 
\end{split}
\end{equation*}
completes the proof of~\eqref{eq:h1-image}--\eqref{eq:f1-image}.
\end{proof}

   %%%%%%%%%%%%%%%%%%%%%%%%%%%%%%%%%%%%%%%%%%%%%%%%%%%%%%%%%%%
   %%%%%%%%%%%%%%%%%%%%%%%%%%%%%%%%%%%%%%%%%%%%%%%%%%%%%%%%%%%

\subsection{Double Cartan versions}\label{ssec:double-Cartan}
\

In this subsection, we generalize all the previous constructions to the so-called ``double Cartan'' versions, which 
will correspond to the zero-shifted superalgebras from the next section. Our exposition follows that of~\cite{MT2026}, 
where the interested reader can find some proofs omitted below.

\begin{definition}\label{def:DJ-doubleCartan}
For any $m,n$, $\us$ as above with $m+n>2$, the ``double Cartan'' quantum loop superalgebra  
$\UdDJ$ is a $\bK$ superalgebra generated by $\{e_i, f_i, k_{i}^{\pm 1}, (k'_{i})^{\pm 1}\}_{i\in \wI}$, 
with the parities $|e_i|=|f_i|=|\alpha_{i}|$ and $|k_i|=|k'_i|=\bbar{0}$, and subject to the following defining relations 
\begin{equation}\label{eq:DJ-rel0-double}
  k_0k_1\dots k_{N-1}=1, \qquad k'_0k'_1\dots k'_{N-1}=1,
\end{equation}
\begin{equation}\label{eq:DJ-rel1-double}
  [k_{i},k_{j}]=[k_{i},k'_{j}]=[k'_{i},k'_{j}]=0, \quad  
  k_{i}^{\pm1}k_{i}^{\mp1}=(k'_{i})^{\pm1}(k'_{i})^{\mp1}=1, 
\end{equation}
\begin{equation}\label{eq:DJ-rel2-double} 
  k_{i} e_{j} k_{i}^{-1} = q^{A^\us_{ij}} e_{j}, \quad
  k'_{i} e_{j} (k'_{i})^{-1} = q^{-A^\us_{ij}} e_{j}, \quad 
  k_{i} f_{j} k_{i}^{-1} = q^{-A^\us_{ij}} f_{j}, \quad
  k'_{i} f_{j} (k'_{i})^{-1} = q^{A^\us_{ij}} f_{j},
\end{equation}
\begin{equation}\label{eq:DJ-rel3-double}
  [e_{i},f_{j}] = \delta_{ij}\frac{k_i-k'_i}{q-q^{-1}}, 
\end{equation}
together with~\eqref{eq:DJ-rel4}--\eqref{eq:DJ-rel8}.
\end{definition}

This definition clearly recovers $\UDJ$ as a quotient: $\UDJ \simeq \UdDJ/(k_ik'_i-1)_{i\in \wI}$. However, it is more 
important to recover $\UdDJ$ through $\UDJ$ via~\cite[Proposition~5.4]{MT2026}:

\begin{lemma}\label{lem:DJ-double-embed}
Let $L_{\alpha_1},\ldots,L_{\alpha_{N-1}}$ be algebraically independent invertible transcendental even elements, and 
set $L_{\alpha_0}=L^{-1}_{\alpha_1} \dots L^{-1}_{\alpha_{N-1}}$. Then the assignment 
\begin{equation*}%\label{eq:eta-DJ}
  \eta^{\DrJ}\colon \quad e_i\mapsto e_i\otimes L_{\alpha_i}, \quad f_i\mapsto f_i\otimes L_{\alpha_i}, \quad 
  k_i\mapsto k_i\otimes L^2_{\alpha_i}, \quad k'_i\mapsto k^{-1}_i\otimes L^2_{\alpha_i} \quad \forall\, i\in \wI
\end{equation*}
gives rise to a superalgebra embedding 
\[
  \eta^{\DrJ}\colon \UdDJ \hookrightarrow \UDJ\otimes \bK[L^{\pm 1}_{\alpha_1}, \dots, L^{\pm 1}_{\alpha_{N-1}}].
\]
\end{lemma}

\begin{definition}\label{def:Dr-doubleCartan}
For any $m,n$, $\us$ as above, the ``double Cartan'' quantum loop superalgebra $\UdDr$ is the $\bK$ 
superalgebra generated by $\{e_{i,r}, f_{i,r}, h_{i,d}, k_{i}^{\pm 1}, (k'_i)^{\pm 1}\}_{i\in I}^{r\in \BZ, d\ne 0}$, 
with the parities $|e_{i,r}|=|f_{i,r}|=|\alpha_{i}|$ and $|h_{i,d}|=|k_{i}|=|k'_{i}|=\bbar{0}$, and subject to the 
following defining relations:
\begin{equation}\label{eq:loop-rel1-double} 
\begin{split}
   [k_{i},k_{j}]=[k_{i},k'_{j}]=& [k'_{i},k'_{j}]=[k_{i},h_{j,d}]=[k'_{i},h_{j,d}]=[h_{i,d},h_{j,d'}]=0, \\
  & k_{i}^{\pm1}k_{i}^{\mp1}=(k'_{i})^{\pm1}(k'_{i})^{\mp 1}=1, 
\end{split}
\end{equation}
\begin{equation}\label{eq:loop-rel2.1-double}
\begin{split}
  & k_{i}e_{j,r}k_{i}^{-1} = q^{A^\us_{ij}} e_{j,r}, \qquad  
    k'_{i}e_{j,r}(k'_{i})^{-1} = q^{-A^\us_{ij}} e_{j,r}, \\
  & k_{i}f_{j,r}k_{i}^{-1} = q^{-A^\us_{ij}} f_{j,r}, \qquad
    k'_{i}f_{j,r}(k'_{i})^{-1} = q^{A^\us_{ij}} f_{j,r},
\end{split}
\end{equation}
together with \eqref{eq:loop-rel2.2}--\eqref{eq:loop-rel6.2}, whereas Cartan generators $\{\phi^\pm_{i,\pm d}\}_{d\geq 0}$ 
are now defined via
\begin{equation*}%\label{eq:h-nonshifted-double}
\begin{split}
  & \phi_{i}^{+}(z)=\sum_{d\geq 0} \phi_{i,d}^{+} z^{-d} = k_{i} \exp\Big((q-q^{-1}) \sum_{d\geq 1} h_{i,d}z^{-d}\Big), \\
  & \phi_{i}^{-}(z)=\sum_{d\geq 0} \phi_{i,-d}^{-} z^{d} = k'_{i} \exp\Big(-(q-q^{-1}) \sum_{d\geq 1} h_{i,-d}z^{d}\Big).
\end{split}
\end{equation*}
\end{definition}

This definition clearly recovers $\UDr$ as a quotient: $\UDr \simeq \UdDr/(k_ik'_i-1)_{i\in I}$. However, it is more 
important to recover $\UdDr$ through $\UDr$ via~\cite[Proposition~7.9]{MT2026}:

\begin{lemma}\label{lem:Dr-double-embed}
Let $L_{\alpha_1},\ldots,L_{\alpha_{N-1}}$ be algebraically independent invertible transcendental even elements, and 
set $L_{\alpha_0}=L^{-1}_{\alpha_1} \dots L^{-1}_{\alpha_{N-1}}$. Then the assignment 
\begin{equation*}%\label{eq:eta-Dr}
  \eta^{\Dr}\colon \ \ 
  e_{i,r}\mapsto e_{i,r}\otimes L_{\alpha_i}, \ \ f_{i,r}\mapsto f_{i,r}\otimes L_{\alpha_i}, \ \ 
  k_i\mapsto k_i\otimes L^2_{\alpha_i}, \ \ k'_i\mapsto k^{-1}_i\otimes L^2_{\alpha_i}, \ \ 
  h_{i,d} \mapsto h_{i,d}\otimes 1 
\end{equation*}
gives rise to a superalgebra embedding 
\[
  \eta^{\Dr}\colon \UdDr \hookrightarrow \UDr\otimes \bK[L^{\pm 1}_{\alpha_1}, \dots, L^{\pm 1}_{\alpha_{N-1}}].
\]
\end{lemma}

According to~\cite[Theorem 7.11]{MT2026}, the isomorphism~\eqref{eq:DR=DJ} can be upgraded to the isomorphism 
\begin{equation}\label{eq:DR=DJ-double}
  \Phi_{q,q^{-1}} \colon \UdDJ \iso \UdDr
\end{equation}
fitting into the commutative diagram
\begin{equation*}%\label{eq:double-Dr-DJ}
\begin{tikzcd}
			{\UdDJ} && {\UdDr} \\ \\
			{\UDJ\otimes \bK[L^{\pm 1}_{\alpha_1}, \dots, L^{\pm 1}_{\alpha_{N-1}}]} && 
              \UDr\otimes \bK[L^{\pm 1}_{\alpha_1}, \dots, L^{\pm 1}_{\alpha_{N-1}}]
			\arrow["{\Phi_{q,q^{-1}}}", from=1-1, to=1-3]
			\arrow["{\eta^{\Dr}}", from=1-3, to=3-3]
			\arrow["{\eta^{\DrJ}}", from=1-1, to=3-1]
			\arrow["{\Phi_q\otimes \Id}", from=3-1, to=3-3]
\end{tikzcd}
\end{equation*}
Explicitly, \eqref{eq:DR=DJ-double} is given by the following assignment 
\begin{equation}\label{eq:DJ-to-Dr map double}
\begin{split}
 \Phi_{q,q^{-1}}\colon\quad  
  & e_i\mapsto e_{i,0}, \quad f_i\mapsto f_{i,0},\quad  
    k^{\pm 1}_i\mapsto k^{\pm 1}_{i}, \quad (k'_i)^{\pm 1}\mapsto (k'_i)^{\pm 1}  \quad \forall\, i\in I,\\
  & k_0\mapsto (k_1\dots k_{N-1})^{-1}, \qquad 
    k'_0\mapsto (k'_1 \dots k'_{N-1})^{-1}, \\
  & e_0 \mapsto (k_1\dots k_{N-1})^{-1}\cdot  [\dots [f_{1,1}, f_{2,0}]_{q^{s_2}}, \dots, f_{N-1,0}]_{q^{s_{N-1}}},\\
  & f_0 \mapsto (-1)^{|2|+\dots+|N-1|} [e_{N-1,0},\dots, [e_{2,0}, e_{1,-1}]_{q^{-s_2}}\dots ]_{q^{-s_{N-1}}} 
    \cdot (k'_1\dots k'_{N-1})^{-1}.
\end{split}
\end{equation}

\begin{definition}\label{def:Dr-quantum-gl-double}
For any $m,n$, $\us$ as above, the ``double Cartan'' quantum loop superalgebra $\UdDrgl$ is the $\bK$ superalgebra generated 
by $\{E_{i,r},F_{i,r}, K^\pm_{j,\pm d}, (K^\pm_{j,0})^{-1}\}_{1\leq i<N , 1\leq j\leq N}^{r\in \BZ, d\geq 0}$, with the parities 
$|E_{i,r}|=|F_{i,r}|=|\alpha_{i}|$ and $|K^\pm_{j,\pm d}|=\bbar{0}$, and subject to the following defining relations:
\begin{equation}\label{eq:loop-rel1.1-gl-double} 
  (K^+_{j,0})^{\pm 1} (K^+_{j,0})^{\mp 1} = (K^-_{j,0})^{\pm 1} (K^-_{j,0})^{\mp 1} = 1
\end{equation}
together with \eqref{eq:loop-rel1.2-gl}--\eqref{eq:loop-rel8.2-gl}.
\end{definition}

This definition clearly recovers $\UDrgl$ as a quotient: $\UDrgl \simeq \UdDrgl/(K^+_{j,0}K^-_{j,0}-1)_{j=1}^N$. 
However, it is more important to recover $\UdDrgl$ through $\UDrgl$ via~\cite[Proposition~A.18]{MT2026}:

\begin{lemma}
Let $L_{\epsilon_1},\ldots,L_{\epsilon_{N}}$ be algebraically independent invertible transcendental even elements. 
We set $L_{k_1\epsilon_1+\dots+ k_N\epsilon_N}:=L^{k_1}_{\epsilon_1} \dots L^{k_N}_{\epsilon_N}$ for any $k_1,\dots,k_N\in \BZ$. 
Then the assignment 
\begin{equation*}%\label{eq:eta-Dr-gl}
  \eta^{\Dr}_{\mathfrak{gl}}\colon \ \
  E_{i,r}\mapsto E_{i,r}\otimes L_{\epsilon_i-\epsilon_{i+1}}, \ \ 
  F_{i,r}\mapsto F_{i,r}\otimes L_{\epsilon_i-\epsilon_{i+1}}, \ \ 
  K^+_{j,d}\mapsto K^+_{j,d}\otimes L_{-2\epsilon_j}, \ \ 
  K^-_{j,-d}\mapsto K^-_{j,-d}\otimes L_{-2\epsilon_j} 
\end{equation*}
gives rise to a superalgebra embedding 
\[
  \eta^{\Dr}_{\mathfrak{gl}}\colon \UdDrgl \hookrightarrow 
    \UDrgl\otimes \bK[L^{\pm 1}_{\epsilon_1}, \dots, L^{\pm 1}_{\epsilon_{N}}].
\]
\end{lemma}

We note that the embedding of Lemma~\ref{lem:sl vs gl} can naturally be upgraded to the embedding 
\[
  \emb_{q,q^{-1}} \colon \UdDr \hookrightarrow \UdDrgl
\]
given by the same formulas~\eqref{eq:sl vs gl assignment} and fitting into the commutative diagram
\begin{equation*}%\label{eq:double-Dr-sl-gl}
\begin{tikzcd}
			{\UdDr} && {\UdDrgl} \\ \\
			{\UDr\otimes \bK[L^{\pm 1}_{\alpha_1}, \dots, L^{\pm 1}_{\alpha_{N-1}}]} && 
              \UDrgl\otimes \bK[L^{\pm 1}_{\epsilon_1}, \dots, L^{\pm 1}_{\epsilon_{N}}]
			\arrow["{\emb_{q,q^{-1}}}", from=1-1, to=1-3]
			\arrow["{\eta^{\Dr}_{\mathfrak{gl}}}", from=1-3, to=3-3]
			\arrow["{\eta^{\Dr}}", from=1-1, to=3-1]
			\arrow["{\emb_q\otimes \Id}", from=3-1, to=3-3]
\end{tikzcd}
\end{equation*}
As vertical maps are embeddings, it suffices to verify 
$\eta^{\Dr}_{\mathfrak{gl}}\circ \emb_{q,q^{-1}} = (\emb_q\otimes \Id) \circ \eta^{\Dr}$ on the generators  
(note that $\Id$ denotes the natural embedding 
  $\bK[L^{\pm 1}_{\alpha_1}, \dots, L^{\pm 1}_{\alpha_{N-1}}] \hookrightarrow 
   \bK[L^{\pm 1}_{\epsilon_1}, \dots, L^{\pm 1}_{\epsilon_{N}}],\ L_{\alpha_i}\mapsto L_{\alpha_i}$).

\begin{definition}\label{def:RLL-double}
The ``double Cartan'' quantum loop superalgebra $\UdRTT$ is a $\bK$ superalgebra generated by 
$\{t_{ij}^{(r)}, s_{ij}^{(-r)}, (t^{(0)}_{ii})^{-1}, (s^{(0)}_{ii})^{-1} \}_{1\leq i,j\leq N}^{r\geq 0}$, 
with the parities $|t_{ij}^{(r)}|=|s_{ij}^{(-r)}|=p_{ij}$, and subject to the following defining relations:
\begin{equation}\label{eq:zero-modes-double}
\begin{split}
  & t^{(0)}_{ii} (t^{(0)}_{ii})^{-1} = (t^{(0)}_{ii})^{-1} t^{(0)}_{ii} = 
    s^{(0)}_{ii} (s^{(0)}_{ii})^{-1} = (s^{(0)}_{ii})^{-1} s^{(0)}_{ii} = 1 \qquad \forall\, 1\leq i\leq N, \\
  & t_{ij}^{(0)}=s_{ji}^{(0)}=0\quad \forall\,  1\leq j<i\leq N,
\end{split}  
\end{equation}
together with the RTT-relations $(TT), (SS), (TS), (ST)$.
\end{definition}

This definition recovers $\URTT$ as a quotient: $\URTT \simeq \UdRTT/(t^{(0)}_{ii}s^{(0)}_{ii}-1)_{i=1}^{N}$. 
However, it is more important to recover $\UdRTT$ through $\URTT$ via~\cite[Proposition~8.20]{MT2026}:

\begin{lemma}\label{lem:RTT-double-embed}
Let $L_{\epsilon_1},\ldots,L_{\epsilon_{N}}$ be algebraically independent invertible transcendental even elements, and  
set $L_{k_1\epsilon_1+\dots+ k_N\epsilon_N}:=L^{k_1}_{\epsilon_1} \dots L^{k_N}_{\epsilon_N}$ for $k_1,\dots,k_N\in \BZ$. 
Then the assignment 
\begin{equation*}%\label{eq:eta-RTT}
  \eta^{\RTT}\colon \quad
  t^{(r)}_{ij} \mapsto t^{(r)}_{ij}\otimes L_{-\epsilon_i-\epsilon_{j}}, \quad 
  s^{(-r)}_{ij} \mapsto s^{(-r)}_{ij}\otimes L_{-\epsilon_i-\epsilon_{j}}
\end{equation*}
gives rise to a superalgebra embedding 
\[
  \eta^{\RTT} \colon \UdRTT \hookrightarrow \URTT \otimes \bK[L^{\pm 1}_{\epsilon_1}, \dots, L^{\pm 1}_{\epsilon_{N}}].
\]
\end{lemma}

According to~\cite[Theorem A.20]{MT2026}, the isomorphism $\Upsilon_q$ of Theorem~\ref{thm:RTT vs Drinfeld gl} 
can be upgraded to the isomorphism 
\begin{equation}\label{eq:Dr=RTT-double}
  \Upsilon_{q,q^{-1}} \colon \UdDrgl \iso \UdRTT
\end{equation}
given by the same formulas \eqref{eq:Dr-to-RTT assignment} and fitting into the commutative diagram
\begin{equation*}%\label{eq:double-Dr-RTT}
\begin{tikzcd}
			{\UdDrgl} && {\UdRTT} \\ \\
			{\UDrgl \otimes \bK[L^{\pm 1}_{\epsilon_1}, \dots, L^{\pm 1}_{\epsilon_{N}}]} && 
              \URTT\otimes \bK[L^{\pm 1}_{\epsilon_1}, \dots, L^{\pm 1}_{\epsilon_{N}}]
			\arrow["{\Upsilon_{q,q^{-1}}}", from=1-1, to=1-3]
			\arrow["{\eta^{\RTT}}", from=1-3, to=3-3]
			\arrow["{\eta^{\Dr}_{\mathfrak{gl}}}", from=1-1, to=3-1]
			\arrow["{\Upsilon_q \otimes \Id}", from=3-1, to=3-3]
\end{tikzcd}
\end{equation*}

Any pair $\sg=(\sg^+,\sg^-)$ of series
\begin{equation}\label{eq:g-data-extended} 
  \sg^\pm=\sg^\pm(z)=\sum_{r\geq 0} \sg^\pm_{\pm r} z^{\mp r}\in \bK[[z^{\mp 1}]]^\times \quad 
  \mathrm{with} \quad \sg^+_0\sg^-_0 \ne 0
\end{equation}
gives rise to an automorphism $\mu_\sg\colon \UdRTT\iso \UdRTT$ as in~\eqref{eq:mu-automorphism}. We then define 
\[ 
  \UdRTTsl = \big\{x\in \UdRTT \,\big|\, 
    \mu_{\sg}(x)=x \ \mathrm{for\ all} \ \sg \ \mathrm{of\ \eqref{eq:g-data-extended}} \big\}.
\]
As in Corollary~\ref{cor:Drinfeld sl vs RTT sl}, we get a superalgebra isomorphism
$\Upsilon_{q,q^{-1}}\circ \emb_{q,q^{-1}}\colon \UdDr \iso \UdRTTsl$. For $m\ne n$, $\UdRTTsl$ can 
be realized as a central reduction of $\UdRTT$ akin to Lemma~\ref{lem:gl-vs-sl decomposition RTT}.

We conclude with the ``double Cartan'' version of~\eqref{eq:DJ-vs-RTT}. Namely, the composed isomorphism 
\begin{equation}\label{eq:DJ-vs-RTT double}
  \Psi_{q,q^{-1}}=\Upsilon_{q,q^{-1}}\circ \emb_{q,q^{-1}}\circ \Phi_{q,q^{-1}}\colon \quad \UdDJ \iso \UdRTTsl. 
\end{equation}

\begin{lemma}
The isomorphism $\Psi_{q,q^{-1}}$ is given on generators by~\eqref{eq:DJ-to-RTT formulas} as well as 
\[
  (k'_i)^{\pm 1} \mapsto \big(\tg^{-}_{i+1} (\tg^{-}_{i})^{-1}\big)^{\pm 1} \quad \forall\, i \in I, \qquad 
  (k'_0)^{\pm 1} \mapsto \big(\tg^-_1(\tg^-_N)^{-1}\big)^{\pm 1}.
\]
\end{lemma}

\begin{proof}
While one can prove this result exactly as Corollary~\ref{cor:Psi-explicit}, we note that it can be rather 
easily derived from the latter using the following commutative diagram:
\begin{equation*}%\label{eq:double-DJ-RTT}
\begin{tikzcd}
			{\UdDJ} && {\UdRTTsl} \\ \\
			{\UDJ \otimes \bK[L^{\pm 1}_{\alpha_1}, \dots, L^{\pm 1}_{\alpha_{N-1}}]} && 
              \URTTsl\otimes \bK[L^{\pm 1}_{\epsilon_1}, \dots, L^{\pm 1}_{\epsilon_{N}}]
			\arrow["{\Psi_{q,q^{-1}}}", from=1-1, to=1-3]
			\arrow["{\eta^{\RTT}}", from=1-3, to=3-3]
			\arrow["{\eta^{\DrJ}}", from=1-1, to=3-1]
			\arrow["{\Psi_q \otimes \Id}", from=3-1, to=3-3]
\end{tikzcd}
\end{equation*}
Here, $\Id$ in the bottom map denotes the natural embedding 
  $\bK[L^{\pm 1}_{\alpha_1}, \dots, L^{\pm 1}_{\alpha_{N-1}}] \hookrightarrow 
   \bK[L^{\pm 1}_{\epsilon_1}, \dots, L^{\pm 1}_{\epsilon_{N}}]$
given by $L_{\alpha_i}\mapsto L_{\alpha_i}=L_{\epsilon_i-\epsilon_{i+1}}=L_{\epsilon_i}L_{\epsilon_{i+1}}^{-1}$ 
for $i\in I$. 
\end{proof}

Note that~\eqref{eq:RTT coproduct} defines a Hopf superalgebra structure on $\UdRTT$. Likewise, $\UdDJ$ is also a 
Hopf superalgebra with the coproduct $\DDJ$, counit $\eDJ$, antipode $\SDJ$ defined akin to~\eqref{eq:Hopf-DJ}:
\begin{equation}\label{eq:Hopf-DJ-double}
\begin{split}
  \DDJ\colon 
    & \quad e_i\mapsto 1\otimes e_i + e_i\otimes k_i,\quad  
      f_i \mapsto f_i\otimes 1 + k'_i \otimes f_i, \quad k_i\mapsto k_i\otimes k_i,\quad k'_i\mapsto k'_i\otimes k'_i, \\
  \eDJ\colon & \quad e_i\mapsto 0, \quad f_i\mapsto 0,\quad k_i\mapsto 1, \quad k'_i\mapsto 1, \\
  \SDJ\colon 
    & \quad e_i\mapsto -e_ik_i^{-1}, \quad f_i\mapsto -(k'_i)^{-1}f_i,\quad k_i\mapsto k_i^{-1}, \quad k'_i\mapsto (k'_i)^{-1}.
\end{split}
\end{equation}
The following result is proved completely analogously to Lemma~\ref{lem:Hopf matching}:

\begin{lemma}\label{lem:Hopf matching double}
$\Psi_{q,q^{-1}}$ of~\eqref{eq:DJ-vs-RTT double} is a Hopf superalgebra isomorphism.
\end{lemma}

\begin{proof}
Let us verify that $(\Psi_{q,q^{-1}}\otimes \Psi_{q,q^{-1}})\circ \DDJ(x) = \Delta^{\RTT}(\Psi_{q,q^{-1}}(x))$ for $x=f_i$. 
We have 
\begin{equation*}
  \DDJ(f_i) = f_i \otimes 1 + k'_i \otimes f_i \mapsto 
    -\frac{(-1)^{|i|}\tf^{(0)}_{i+1,i}}{q-q^{-1}} \otimes 1 
    - \tg_{i+1}^- (\tg_i^-)^{-1} \otimes \frac{(-1)^{|i|}\tf^{(0)}_{i+1,i}}{q-q^{-1}} 
  = \DRTT\left(-\frac{(-1)^{|i|}\tf^{(0)}_{i+1,i}}{q-q^{-1}}\right)
\end{equation*}
for any $i\in I$, while 
\begin{equation*}
\begin{split}
  \DDJ(f_0) &= f_0 \otimes 1 + k'_0 \otimes f_0 \\
  & \mapsto c_f \te^{(-1)}_{1N}\tg^-_1(\tg^-_N)^{-1} \otimes 1 
    + c_f \tg^-_1(\tg^-_N)^{-1} \otimes \te^{(-1)}_{1N}\tg^-_1(\tg^-_N)^{-1} 
  = \DRTT(c_f \te^{(-1)}_{1N}\tg^-_1(\tg^-_N)^{-1}).
\end{split}
\end{equation*}
The rest of the proof is exactly the same as in Lemma \ref{lem:Hopf matching}.
\end{proof}

   %%%%%%%%%%%%%%%%%%%%%%%%%%%%%%%%%%%%%%%%%%%%%%%%%%%%%%%%%%%
   %%%%%%%%%%%%%%%%%%%%%%%% Section 3 %%%%%%%%%%%%%%%%%%%%%%%%
   %%%%%%%%%%%%%%%%%%%%%%%%%%%%%%%%%%%%%%%%%%%%%%%%%%%%%%%%%%%

\section{Shifted quantum affine superalgebras}\label{sec:shifted algebras}

In this section, we define the shifted version of algebras $\UDr,\UDrgl$ in analogy with~\cite{FT2019} and~\cite{NT2026}. 
For antidominant shifts we also define the shifted version of algebras $\URTT,\URTTsl$.

   %%%%%%%%%%%%%%%%%%%%%%%%%%%%%%%%%%%%%%%%%%%%%%%%%%%%%%%%%%%
   %%%%%%%%%%%%%%%%%%%%%%%%%%%%%%%%%%%%%%%%%%%%%%%%%%%%%%%%%%%

\subsection{Shifted quantum loop superalgebras}
\

For any $\mu^\pm\in \Lambda^\vee$, we define $\und{d}^\pm=\{d^\pm_{j}\}_{j=1}^{N}\in \BZ^N$ and 
$\und{b}^\pm=\{b^\pm_{i}\}_{i=1}^{N-1}\in \BZ^{N-1}$ via 
\[
  d^\pm_j:=\mu^\pm(\epsilon_j), \qquad b^\pm_i:= \mu^\pm(\alpha_i)=d^\pm_{i} - d^\pm_{i+1}.
\]
Let $\bLambda^\vee=\Lambda^\vee/(\epsilon^\vee_1 + \dots + \epsilon^\vee_n)$. Then $\und{b}^\pm$ depend 
only on the images $\bmu^\pm$ of $\mu^\pm$ under the projection $\Lambda^\vee \to \bLambda^\vee$. 
We call $\mu^\pm$, $\bmu^\pm$, $\und{d}^\pm$, $\und{b}^\pm$ \emph{anti-dominant} 
(denoted by $\mu^\pm\leq 0$, $\bmu^\pm\leq 0$, $\und{d}^\pm\leq 0$, $\und{b}^\pm \leq 0$) 
if $b^\pm_i\leq 0$ for all $i\in I$. Likewise, we call $\mu^\pm$, $\bmu^\pm$, $\und{d}^\pm$, $\und{b}^\pm$ 
\emph{dominant} (denoted by $\mu^\pm \geq 0$, $\bmu^\pm \geq 0$, $\und{d}^\pm \geq 0$, $\und{b}^\pm \geq 0$) 
if $b^\pm_i\geq 0$ for all $i\in I$.

\begin{definition}\label{def:sl-shifted}
For any $m,n$, $\us$, $\bmu^\pm$ as above, the shifted quantum loop superalgebra 
$U_{\bmu^+,\bmu^-}(L\ffsl)$ is the $\bK$ superalgebra generated by 
  $\{e_{i,r}, f_{i,r}, (k^+_i)^{\pm 1}, (k^-_i)^{\pm 1}, h_{i,d} \}_{i\in I}^{r\in \BZ, d\ne 0}$, 
with the parities $|e_{i,r}|=|f_{i,r}|=|\alpha_{i}|$ and $|\phi^\pm_{i,d}|=\bbar{0}$, and the defining relations 
of $\UdDr$ (with $k'_i$ now denoted by $k^-_i$) except~for 
\begin{equation}\label{eq:shifted-ef-rel}    
  [e_{i,r},f_{j,t}]=\delta_{ij}\frac{\phi^+_{i,r+t+b^+_i}-\phi^-_{i,r+t-b^-_i}}{q-q^{-1}}, 
\end{equation}
whereas we define 
\begin{equation}\label{eq:phi-shifted}
\begin{split}
  & \phi_{i}^{+}(z) = \sum_{d\geq 0} \phi_{i,d}^{+} z^{-d+b^+_i} 
    = z^{b^+_i} k^+_{i} \exp\Big((q-q^{-1}) \sum_{d\geq 1} h_{i,d}z^{-d}\Big), \\
  & \phi_{i}^{-}(z) = \sum_{d\geq 0} \phi_{i,-d}^{-} z^{d-b^-_i} 
    = z^{-b^-_i} k^-_{i} \exp\Big(-(q-q^{-1}) \sum_{d\geq 1} h_{i,-d}z^{d}\Big),
\end{split}
\end{equation}
and we set $\phi^+_{i,d}=\phi^-_{i,-d}=0$ for $d<0$.
\end{definition}

\begin{remark}
Our conventions follow~\cite[Remark~2.7]{NT2026} instead of~\cite{FT2019} (where the shift appeared in the indices 
of $\phi^\pm_{i,\bullet}$) to make explicit formulas less shift-dependent, see e.g.\ 
Proposition~\ref{lem:explicit coproduct shifted}. 
\end{remark}

We note that the defining relation~\eqref{eq:phi-shifted} can be equivalently written as 
\begin{equation*}%\label{eq:shifted-rel3}    
  [e_{i}(z),f_j(w)]=\delta_{ij}\delta\left(\frac{z}{w}\right) \frac{\phi_{i}^{+}(z)-\phi_{i}^{-}(z)}{q-q^{-1}}. 
\end{equation*}
Similarly to~\cite{FT2019}, we make the following simple observations:

\begin{remark}\label{rem:shift-simple}
(a) For any $\bmu^\pm\in \bLambda^\vee$, the superalgebra $U_{\bmu^+,\bmu^-}(L\ffsl)$ depends only on 
$\bmu=\bmu^{+} + \bmu^{-}$, up to isomorphism. Explicitly, the map 
  $f_i(z)\mapsto f_i(z), e_i(z)\mapsto z^{b^+_i} e_i(z), \phi^\pm_i(z)\mapsto z^{b^+_i}\phi^\pm_i(z)$
gives rise to a superalgebra isomorphism $U_{\bmu^+,\bmu^-}(L\ffsl) \iso U_{0,\bmu}(L\ffsl)$. 

\noindent
(b) The elements $\{\phi^+_{i,0}\phi^-_{i,0}\}_{i\in I}$ and their inverses are central in $U_{\bmu^+,\bmu^-}(L\ffsl)$.

\noindent
(c) For $\bmu^+=\bmu^-=0$, the algebra $U_{0,0}(L\ffsl)$ is clearly isomorphic to $\UdDr$ of 
Definition~\ref{def:Dr-doubleCartan}.
\end{remark}

Let $U^>_{\bmu^+,\bmu^-}(L\ffsl)$, $U^<_{\bmu^+,\bmu^-}(L\ffsl)$, $U^0_{\bmu^+,\bmu^-}(L\ffsl)$ 
be the subalgebras generated by $\{e_{i,r}\}_{i\in I}^{r\in \BZ}$, $\{f_{i,r}\}_{i\in I}^{r\in \BZ}$, 
$\{(\phi^\pm_{i,\pm d}, (\phi^{\pm}_{i,0})^{-1}\}_{i\in I}^{d\geq 0}$, respectively. 
We use analogous notations for the subalgebras of $\UDr$ and $\UdDr$. 
The following result follows immediately from the general framework of~\cite{NT2026}:

\begin{proposition}\label{prop:triangular-sl}
(a) The multiplication map induces an isomorphism of $\bK$-vector superspaces
$$
  U^<_{\bmu^+,\bmu^-}(L\ffsl) \otimes U^0_{\bmu^+,\bmu^-}(L\ffsl) \otimes U^>_{\bmu^+,\bmu^-}(L\ffsl) \iso 
  U_{\bmu^+,\bmu^-}(L\ffsl)
$$

\noindent
(b) The algebra $U^>_{\bmu^+,\bmu^-}(L\ffsl)$ is isomorphic to the $\bK$ superalgebra generated by 
$\{e_{i,r}\}_{i\in I}^{r\in \BZ}$ subject to the defining 
relations~(\ref{eq:loop-rel4.1},~\ref{eq:loop-rel4.2},~\ref{eq:loop-rel5.1},~\ref{eq:loop-rel6.1}). 
The algebra $U^<_{\bmu^+,\bmu^-}(L\ffsl)$ is isomorphic to the $\bK$ superalgebra generated by 
$\{f_{i,r}\}_{i\in I}^{r\in \BZ}$ subject to the defining 
relations~(\ref{eq:loop-rel4.1},~\ref{eq:loop-rel4.3},~\ref{eq:loop-rel5.2},~\ref{eq:loop-rel6.2}).  
Finally, $U^0_{\bmu^+,\bmu^-}(L\ffsl)$ is isomorphic to the polynomial algebra in 
$\{(\phi_{i,0}^{\pm})^{-1}, \phi^{\pm}_{i,d}\}_{i\in I}^{d\geq 0}$.
\end{proposition}

In particular, we have $\bK$ superalgebra isomorphisms: 
\[
  U^>_{\bmu^+,\bmu^-}(L\ffsl)\simeq U^>_q(L\ffsl),\quad 
  U^<_{\bmu^+,\bmu^-}(L\ffsl)\simeq U^<_q(L\ffsl),\quad 
  U^0_{\bmu^+,\bmu^-}(L\ffsl)\simeq U^0_{q,q^{-1}}(L\ffsl).
\]
We also introduce the shifted version of $\UDrgl$:

\begin{definition}\label{def:gl-shifted}
For any $m,n$, $\us$, $\mu^\pm$ as above, the shifted quantum loop superalgebra 
$U_{\mu^+,\mu^-}(L\ffgl)$ is the $\bK$ superalgebra generated by 
  $\{E_{i,r}, F_{i,r}, K^{\pm}_{j,\pm d}, (K^\pm_{j,0})^{-1}\}_{1\leq i<N, 1\leq j\leq N}^{r\in \BZ, d\geq 0}$, 
with the parities and defining relations exactly as for $\UdDrgl$, whereas 
\begin{equation}\label{eq:K-shifted}
  K_j^{+}(z)=z^{-d^+_j}\sum_{d\geq 0} K^+_{j,d} z^{-d},\qquad  K_j^{-}(z)=z^{d^-_j}\sum_{d\geq 0} K^-_{j,-d} z^{d}.
\end{equation}
\end{definition}

We note that the natural analogues of Remark~\ref{rem:shift-simple} and Proposition~\ref{prop:triangular-sl} 
hold for $U_{\mu^+,\mu^-}(L\ffgl)$. Moreover, we have a natural shifted version of Lemmas~\ref{lem:sl vs gl} 
and~\ref{lem:gl-vs-sl decomposition}, analogous to~\cite[Lemma~3.22]{FPT2022}:

\begin{lemma}\label{lem:sl vs gl shifted}
(a) For any $\mu^\pm\in \Lambda^\vee$, the assignment~\eqref{eq:sl vs gl assignment} gives rise to a superalgebra embedding 
\[ 
  \emb_{\mu^+,\mu^-}\colon U_{\bmu^+,\bmu^-}(L\ffsl) \hookrightarrow U_{\mu^+,\mu^-}(L\ffgl).
\]

\noindent
(b) For any $\mu^\pm\in \Lambda^\vee$, the coefficients of $C^\pm(z)$ defined by~\eqref{eq:C-series} are central in 
$U_{\mu^+,\mu^-}(L\ffgl)$. For $m\ne n$, we can realize $U_{\bar{\mu}^+,\bar{\mu}^-}(L\ffsl)$ as a quotient 
\[
  U_{\bmu^+,\bmu^-}(L\ffsl) \simeq U_{\mu^+,\mu^-}(L\ffgl)/(C^\pm(z)-\mathsf{f}^\pm(z))
\]
for any series $\mathsf{f}^\pm(z)$ with invertible leading coefficients.
\end{lemma}

   %%%%%%%%%%%%%%%%%%%%%%%%%%%%%%%%%%%%%%%%%%%%%%%%%%%%%%%%%%%
   %%%%%%%%%%%%%%%%%%%%%%%%%%%%%%%%%%%%%%%%%%%%%%%%%%%%%%%%%%%

\subsection{Shift homomorphisms and Drinfeld coproduct maps}\label{ssec:shift properties}
\

The following construction is a close analogue of~\cite[Lemma 10.24]{FT2019}:

\begin{lemma}\label{lem:shift homo}
For any $\bmu^\pm\in \bLambda^\vee$ and antidominant $\bnu^\pm_1,\bnu^\pm_2\leq 0$, the assignment 
\begin{equation}\label{eq:shift}
\begin{split}
  & e_i(z)\mapsto e_i(z)(1-z^{-1})^{-(\bnu^+_1 + \bnu^-_1)(\alpha_i)}z^{-\bnu^+_1(\alpha_i)},\\
  & f_i(z)\mapsto f_i(z)(1-z^{-1})^{-(\bnu^+_2 + \bnu^-_2)(\alpha_i)}z^{-\bnu^+_2(\alpha_i)}, \\
  & \phi^\pm_i(z)\mapsto \phi^\pm_i(z)(1-z^{-1})^{-(\bnu^+_1 + \bnu^-_1 + \bnu^+_2 + \bnu^-_2)(\alpha_i)}
    z^{-(\bnu^+_1 + \bnu^+_2)(\alpha_i)}
\end{split}
\end{equation}
gives rise to a superalgebra homomorphism 
\begin{equation}\label{eq:shift homom}
  \shift_{\bmu^\pm,\bnu^\pm_1,\bnu^\pm_2}\colon 
  U_{\bmu^+,\bmu^-}(L\ffsl) \to   U_{\bmu^+ + \bnu^+_1 + \bnu^+_2, \bmu^- + \bnu^-_1 + \bnu^-_2}(L\ffsl).
\end{equation}
Moreover, these homomorphisms satisfy natural compatibility 
\begin{equation}\label{eq:shift composition}
  \shift_{\bmu^\pm,\bnu^\pm_1 + \brho^\pm_1,\bnu^\pm_2 + \brho^\pm_2} = 
  \shift_{\bmu^\pm+\bnu^\pm_1+\bnu^\pm_2, \brho^\pm_1, \brho^\pm_2} \circ \shift_{\bmu^\pm,\bnu^\pm_1,\bnu^\pm_2}
\end{equation}
for any $\bmu^\pm\in \bLambda^\vee$ and antidominant $\bnu^\pm_1,\bnu^\pm_2,\brho^\pm_1,\brho^\pm_2\leq 0$. 
\end{lemma}

The shuffle realization of~\cite{Tsy2020} implies the following super-analogue of~\cite[Theorem I.1]{FT2019}:

\begin{proposition}\label{prop:shift injectivity}
All shift homomorphisms $\shift_{\bmu^\pm,\bnu^\pm_1,\bnu^\pm_2}$ are injective.
\end{proposition}

Similarly to~\cite[Lemma 10.3]{FT2019}, we also note the following simple result:

\begin{lemma}
For any $\bmu^\pm_1, \bmu^\pm_2\in \bLambda^\vee$, the assignment 
$$
  e_i(z)\mapsto e_i(z)\otimes \phi^+_i(z) + 1 \otimes e_i(z), \quad  
  f_i(z)\mapsto f_i(z)\otimes 1 + \phi^-_i(z) \otimes f_i(z), \quad 
  \phi^\pm_i(z) \mapsto \phi^\pm_i(z)\otimes \phi^\pm_i(z)
$$
gives rise to a superalgebra homomorphism 
$$
  \wt{\Delta}_{\bmu^\pm_1,\bmu^\pm_2} \colon 
  U_{\bmu^{+}_1 + \bmu^{+}_2,\bmu^{-}_1 + \bmu^{-}_2}(L\ffsl)\to 
  U_{\bmu^{+}_1,\bmu^{-}_1}(L\ffsl) \widehat{\otimes} U_{\bmu^{+}_2,\bmu^{-}_2}(L\ffsl).
$$
\end{lemma}

While this construction is the shifted version of the Drinfeld formal coproduct on $\UDr$, we shall see in 
Section~\ref{ssec:shifted-coproducts} that there is also a shifted version of the Drinfeld--Jimbo coproduct $\Delta^{\DrJ}$
(despite the absence of Drinfeld--Jimbo type realization for shifted superalgebras $U_{\bmu^{+},\bmu^{-}}(L\ffsl)$).

   %%%%%%%%%%%%%%%%%%%%%%%%%%%%%%%%%%%%%%%%%%%%%%%%%%%%%%%%%%%
   %%%%%%%%%%%%%%%%%%%%%%%%%%%%%%%%%%%%%%%%%%%%%%%%%%%%%%%%%%%

\subsection{Antidominantly shifted RTT superalgebras}\label{ssec:shifted-RTT}
\

By analogy with~\cite{FPT2022}, we shall now introduce the (antidominantly) shifted version of $\URTT$.

\begin{definition}
For any $\mu^\pm\leq 0$, the shifted RTT superalgebra $U_{\mu^+,\mu^-}^{\RTT}(L\ffgl)$ is a $\bK$ superalgebra 
generated by $\{t_{ij}^{(r)}, s_{ij}^{(-r)}\}_{1\leq i,j\leq N}^{r\in \BZ}$ and elements $\{(\tg^\pm_{i})^{-1}\}_{i=1}^N$, 
with the parities $|t_{ij}^{(r)}|=|s_{ij}^{(-r)}|=p_{ij}$ and $|(\tg^\pm_{i})^{-1}|=\bbar{0}$, subject to the same RTT-relations 
$(TT), (SS), (TS), (ST)$ as well as the condition that matrices $T(z),S(z)$ admit Gauss decompositions with the matrix 
coefficients being of the form 
\begin{equation}\label{eq:shifted-mode-condition}
\begin{split}
  & \te^+_{ji}(z)=\sum_{r\geq 0} \te^{(r)}_{ji} z^{-r}, \qquad 
    \te^-_{ji}(z)=\sum_{r<0} \te^{(r)}_{ji} z^{-r},\\
  & \tf^+_{ij}(z)=\sum_{r>0} \tf^{(r)}_{ij} z^{-r}, \qquad 
    \tf^-_{ij}(z)=\sum_{r\leq 0} \tf^{(r)}_{ij} z^{-r},\\  
  & \tg^+_{i}(z)= \tg^{+}_{i} z^{-d^+_i} + \sum_{r>0} \tg^{(r)}_{i} z^{-r-d^+_i}, \qquad 
    \tg^-_{i}(z)= \tg^{-}_{i} z^{d^-_i} + \sum_{r>0} \tg^{(-r)}_{i} z^{r+d^-_i},  
\end{split}
\end{equation}
together with the relation 
\begin{equation}\label{eq:g-inverse}
  (\tg^\pm_{i,0})^{-1}\tg^\pm_{i,0} = \tg^\pm_{i,0} (\tg^\pm_{i,0})^{-1} = 1.
\end{equation}
\end{definition}

For any $\mu^\pm_1,\mu^\pm_2\leq 0$, we note that the formula~\eqref{eq:RTT coproduct} defines a superalgebra homomorphism 
\begin{equation}\label{eq:rtt-coproduct-shift}
  \DRTT_{\mu^\pm_1,\mu^\pm_2}\colon U_{\mu^+_1+\mu^+_2,\mu^-_1+\mu^-_2}^{\RTT}(L\ffgl) \to 
  U_{\mu^+_1,\mu^-_1}^{\RTT}(L\ffgl) \otimes U_{\mu^+_2,\mu^-_2}^{\RTT}(L\ffgl),
\end{equation}
see details in Appendix~\ref{ssec:shifted-coproduct}. Moreover, these maps are clearly coassociative in the sense: 
$$
  (\Id\otimes \DRTT_{\mu^\pm_2,\mu^\pm_3}) \circ \DRTT_{\mu^\pm_1,\mu^\pm_2+\mu^\pm_3} = 
  (\DRTT_{\mu^\pm_1,\mu^\pm_2} \otimes \Id) \circ \DRTT_{\mu^\pm_1+\mu^\pm_2,\mu^\pm_3}
  \qquad \forall\, \mu^\pm_1,\mu^\pm_2,\mu^\pm_3\leq 0.
$$

The following is a shifted version of Theorem~\ref{thm:RTT vs Drinfeld gl} and~\eqref{eq:Dr=RTT-double}, 
cf.~\cite[Theorem 3.49]{FPT2022}:

\begin{proposition}\label{prop:RTT vs Drinfeld gl shifted}
For any $\mu^\pm\leq 0$, the assignment 
\begin{equation*}
  E_{i}(z)\mapsto \frac{\te^+_{i,i+1}(z)-\te^-_{i,i+1}(z)}{q-q^{-1}}, \quad 
  F_{i}(z)\mapsto (-1)^{|i|}\frac{\tf^+_{i+1,i}(z)-\tf^-_{i+1,i}(z)}{q-q^{-1}}, 
  \quad K^\pm_j(z)\mapsto \tg^\pm_j(z) 
\end{equation*}
for any $1\leq i<N, 1\leq j\leq N$ gives rise to a superalgebra epimorphism 
\begin{equation}\label{eq:Dr=RTT-shifted}
  \Upsilon_{\mu^+,\mu^-}\colon  U_{\mu^+,\mu^-}(L\ffgl) \twoheadrightarrow U_{\mu^+,\mu^-}^{\RTT}(L\ffgl).
\end{equation}
\end{proposition}

\begin{proof}
The classical argument of~\cite{DF1993}, see~\cite[Appendix B]{HST2026} for the super setup, is based solely on comparing matrix 
coefficients in the defining relations. As the defining relations of both shifted algebras $U_{\mu^+,\mu^-}(L\ffgl)$ and 
$U_{\mu^+,\mu^-}^{\RTT}(L\ffgl)$ are the same as of $\UdDrgl$ and $\UdRTT$, the result follows.
\end{proof}

\begin{theorem}\label{thm:super-FPT}
$\Upsilon_{\mu^+,\mu^-}$ of Proposition~\ref{prop:RTT vs Drinfeld gl shifted} is a superalgebra isomorphism for 
any $\mu^\pm\leq 0$.
\end{theorem}

We postpone the proof of this result to Section~\ref{sec:super-FPT isomorphism}, while devoting the next two subsections   
to its main application: the construction of the shifted coproduct homomorphisms $\Delta_{\bmu^\pm_1,\bmu^\pm_2}$ 
as in~\eqref{eq:quantum-copr-intro}.

Similarly to~\eqref{eq:mu-automorphism}, we have the same-named family of automorphisms 
\begin{equation*}
   \mu_{\sg}\colon  U_{\mu^+,\mu^-}^{\RTT}(L\ffgl) \iso U_{\mu^+,\mu^-}^{\RTT}(L\ffgl),
   \qquad  T(z)\mapsto \sg^+(z)T(z),\ \  S(z)\mapsto \sg^-(z)S(z)
\end{equation*}
for any pair $\sg=(\sg^+,\sg^-)$ of~\eqref{eq:g-data-extended}. In analogy with~\eqref{eq:RTT sl-vs-gl}, we define 
\begin{equation}\label{eq:RTT sl-vs-gl shifted}
  U_{\mu^+,\mu^-}^{\RTT}(L\ffsl) = \big\{x\in U_{\mu^+,\mu^-}^{\RTT}(L\ffgl) \,\big|\, 
     \mu_{\sg}(x)=x  \ \mathrm{for\ all} \ \sg \ \mathrm{of\ \eqref{eq:g-data-extended}} \big\}.  
\end{equation}
Analogously to Corollary~\ref{cor:Drinfeld sl vs RTT sl}, we then obtain a superalgebra isomorphism  
\begin{equation}\label{eq:shifted-sl-DF}
   \Upsilon_{\mu^+,\mu^-} \circ \emb_{\mu^+,\mu^-}\colon 
   U_{\bmu^+,\bmu^-}(L\ffsl) \iso U_{\mu^+,\mu^-}^{\RTT}(L\ffsl).
\end{equation}

\begin{remark}\label{rem:sl-independence}
If $\mu,\tmu\in \Lambda^\vee$ are two lifts of the same $\bmu\in \bLambda^\vee$, then 
$\tmu=\mu + a\cdot (\epsilon^\vee_1 + \dots + \epsilon^\vee_N)$ for some $a\in \BZ$. Moreover, given any 
$\mu^\pm\in \Lambda^\vee$ and $a^\pm\in \BZ$, we have natural superalgebra isomorphisms 
\begin{equation}\label{eq:rtt-natural-iso}
  U_{\mu^+,\mu^-}^{\RTT}(L\ffgl) \iso U_{\tmu^+,\tmu^-}^{\RTT}(L\ffgl)
  \quad \mathrm{given\ by} \quad T(z)\mapsto z^{a^+} T(z),\ S(z) \mapsto z^{-a^-} S(z)
\end{equation}
where $\tmu^\pm=\mu^\pm + a^\pm(\epsilon^\vee_1 + \dots + \epsilon^\vee_N)$, which restrict to identification 
$\Id\colon U_{\mu^+,\mu^-}^{\RTT}(L\ffsl) \iso U_{\tmu^+,\tmu^-}^{\RTT}(L\ffsl)$. Therefore, we can denote 
$U_{\mu^+,\mu^-}^{\RTT}(L\ffsl)$ simply by $U_{\bmu^+,\bmu^-}^{\RTT}(L\ffsl)$, where $\bmu^\pm$ are images 
of $\mu^\pm$ in $\bLambda^\vee$.
\end{remark}

   %%%%%%%%%%%%%%%%%%%%%%%%%%%%%%%%%%%%%%%%%%%%%%%%%%%%%%%%%%%
   %%%%%%%%%%%%%%%%%%%%%%%%%%%%%%%%%%%%%%%%%%%%%%%%%%%%%%%%%%%

\subsection{Antidominantly shifted Drinfeld--Jimbo coproduct homomorphisms}\label{ssec:antidominant-shifted-coproducts}
\

In this subsection, we show that the shifted RTT coproduct homomorphisms $\Delta^{\RTT}_{\mu^\pm_1,\mu^\pm_2}$ 
of~\eqref{eq:rtt-coproduct-shift} naturally give rise to antidominantly shifted coproduct homomorphisms on 
$U_{\bmu^+,\bmu^-}(L\ffsl)$. To this end, we start with the following simple observation:

\begin{lemma}\label{lem:shift-rtt-sl-coproduct}
 $\Delta^{\RTT}_{\mu^\pm_1,\mu^\pm_2}(U_{\mu^+_1+\mu^+_2,\mu^-_1+\mu^-_2}^{\RTT}(L\ffsl))\subset
  U_{\mu^+_1,\mu^-_1}^{\RTT}(L\ffsl) \otimes U_{\mu^+_2,\mu^-_2}^{\RTT}(L\ffsl)$ 
for any $\mu^\pm_1,\mu^\pm_2\leq 0$. 
\end{lemma}

\begin{proof}
By definition~\eqref{eq:RTT sl-vs-gl shifted}, $U^{\RTT}_{\mu^+,\mu^-}(L\ffsl)$ consists of all elements in 
$U^{\RTT}_{\mu^+,\mu^-}(L\ffgl)$ that are stable under all automorphisms $\mu_\sg$ of $U^{\RTT}_{\mu^+,\mu^-}(L\ffgl)$ 
which map $T(z)\mapsto \sg^+(z)T(z)$ and $S(z) \mapsto \sg^-(z) S(z)$. We note the following compatibility for any 
$\sg_1=(\sg^+_1,\sg^-_1)$ and $\sg_2=(\sg^+_2,\sg^-_2)$ as in~\eqref{eq:g-data-extended}:
\begin{equation*}%\label{eq:delta-sg-compatibility}
  \Delta^{\RTT}_{\mu^\pm_1,\mu^\pm_2} \circ \mu_{\sg_1\sg_2} 
  = (\mu_{\sg_1} \otimes \mu_{\sg_2}) \circ \Delta^{\RTT}_{\mu^\pm_1,\mu^\pm_2}
\end{equation*}
with $(\sg_1\sg_2)^\pm=\sg^\pm_1\sg^\pm_2$, which follows from the obvious equalities 
\begin{equation*}
\begin{split}
  \Delta^{\RTT}_{\mu^\pm_1,\mu^\pm_2}\colon \ 
  & \sg^+_1(z)\sg^+_2(z) T(z) \mapsto  \sg^+_1(z) T(z) \otimes \sg^+_2(z)T(z), \\ 
  & \sg^-_1(z)\sg^-_2(z) S(z) \mapsto \sg^-_1(z) S(z) \otimes \sg^-_2(z)S(z).
\end{split}
\end{equation*}
Hence, for $x\in U^{\RTT}_{\mu^+,\mu^-}(L\ffsl)$, we have 
 $(\mu_{\sg_1} \otimes \mu_{\sg_2}) \circ \Delta^{\RTT}_{\mu^\pm_1,\mu^\pm_2}(x)
  =\Delta^{\RTT}_{\mu^\pm_1,\mu^\pm_2} \circ \mu_{\sg_1\sg_2} (x)
  =\Delta^{\RTT}_{\mu^\pm_1,\mu^\pm_2}(x)$, 
establishing the result.
\end{proof}

Combining Lemma~\ref{lem:shift-rtt-sl-coproduct} with the isomorphism~\eqref{eq:shifted-sl-DF}, we immediately derive:

\begin{proposition}\label{prop:antidominant shift}
For any antidominant $\mu^\pm_1,\mu^\pm_2 \leq 0$, there is a superalgebra homomorphism   
\begin{equation}\label{eq:antidominant coproduct}
  \Delta_{\bmu^\pm_1,\bmu^\pm_2}\colon \ 
  U_{\bmu^+_1 + \bmu^+_2, \bmu^-_1 + \bmu^-_2}(L\ffsl)\to U_{\bmu^+_1, \bmu^-_1}(L\ffsl) \otimes U_{\bmu^+_2,\bmu^-_2}(L\ffsl)
\end{equation}
making the following diagram commutative 
\begin{equation*}
\begin{tikzcd}
			{U_{\bmu^+_1 + \bmu^+_2, \bmu^-_1 + \bmu^-_2}(L\ffsl)} &&&& 
              {U_{\bmu^+_1, \bmu^-_1}(L\ffsl) \otimes U_{\bmu^+_2, \bmu^-_2}(L\ffsl)} \\ \\
			{U^{\RTT}_{\mu^+_1 + \mu^+_2, \mu^-_1 + \mu^-_2}(L\ffgl)} &&&& 
              U^{\RTT}_{\mu^+_1,\mu^-_1}(L\ffgl) \otimes U^{\RTT}_{\mu^+_2,\mu^-_2}(L\ffgl)
			\arrow["{\Delta_{\bmu^\pm_1,\bmu^\pm_2}}", from=1-1, to=1-5]
			\arrow["{\Upsilon_{\mu^+_1,\mu^-_1}\otimes \Upsilon_{\mu^+_2,\mu^-_2}}", from=1-5, to=3-5]
			\arrow["{\Upsilon_{\mu^+_1 + \mu^+_2,\mu^-_1 + \mu^-_2}}", from=1-1, to=3-1]
			\arrow["{\Delta^{\RTT}_{\mu^\pm_1,\mu^\pm_2}}", from=3-1, to=3-5]
\end{tikzcd}
\end{equation*}
\end{proposition}

\begin{remark}
According to Remark~\ref{rem:sl-independence}, we note that the above notation $\Delta_{\bmu^\pm_1,\bmu^\pm_2}$ 
is indeed well-defined, i.e.\ it depends only on $\bmu^\pm_1,\bmu^\pm_2\in \bLambda^\vee$ and not their specific lifts 
$\mu^\pm_1,\mu^\pm_2\in \Lambda^\vee$.
\end{remark}

We have the following natural counterpart of Proposition~\ref{cor:explicit coproduct}:

\begin{proposition}\label{lem:explicit coproduct shifted}
For any $\bmu^\pm_1, \bmu^\pm_2 \leq 0$ and $i\in I$, we have
\begin{equation}\label{eq:h1-image-shifted}
\begin{split}
  \Delta_{\bmu^\pm_1,\bmu^\pm_2}&(h_{i,1}) = h_{i,1} \otimes 1 + 1\otimes h_{i,1} \\
  &+ (q-q^{-1})^2 \sum_{k\leq i+1\leq l} \epsilon_{i+1,l,k} q_{i+1}^{\delta_{i+1,l}-\delta_{i+1,k}} 
     (\tau_i^{-1}\tau_k) \, \bar{E}^{(0)}_{i+1,l}\bar{B}^+_{k,i+1} \otimes \bar{F}^{(1)}_{lk} \\
  &- (q-q^{-1})^2\sum_{k\leq i\leq l }\epsilon_{ilk}q_{i}^{\delta_{i,l}-\delta_{i,k}} (\tau_i^{-1}\tau_k) \, 
     \bar{E}^{(0)}_{il}\bar{B}^+_{ki} \otimes \bar{F}^{(1)}_{lk} ,
\end{split}
\end{equation}
\begin{equation}\label{eq:h-1-image-shifted}
\begin{split}
  \Delta_{\bmu^\pm_1,\bmu^\pm_2}&(h_{i,-1}) = h_{i,-1} \otimes 1 + 1\otimes h_{i,-1} \\
  & + (q-q^{-1})^{2}\sum_{k\leq i+1\leq l}\epsilon_{i+1,l,k}(-1)^{p_{k,i+1}}q_{i+1}^{-\delta_{i+1,l}+\delta_{i+1,k}} 
    (\tau_i\tau_k^{-1})\, \bar{E}^{(-1)}_{kl} \otimes \bar{B}^-_{i+1,k}\bar{F}^{(0)}_{l,i+1} \\
  & - (q-q^{-1})^{2}\sum_{k\leq i\leq l }\epsilon_{ilk}(-1)^{p_{k,i}}q_{i}^{-\delta_{i,l}+\delta_{i,k}} 
    (\tau_i\tau_k^{-1}) \, \bar{E}^{(-1)}_{kl} \otimes \bar{B}^-_{ik}\bar{F}^{(0)}_{li},
\end{split}
\end{equation}
\begin{equation}\label{eq:e-dummy}
  \Delta_{\bmu^\pm_1,\bmu^\pm_2}(e_{i,r}) =  1\otimes e_{i,r} \qquad \text{for all} \ \ b_{2,i}^- \leq  r < -b_{2,i}^+,
\end{equation}
\begin{equation}\label{eq:f-dummy}
  \Delta_{\bmu^\pm_1,\bmu^\pm_2}(f_{i,r}) = f_{i,r} \otimes 1 \qquad \text{for all} \ \ b_{1,i}^- < r \leq -b_{1,i}^+,
\end{equation}
\begin{equation}
  \Delta_{\bmu^\pm_1,\bmu^\pm_2} (e_{i,-b_{2,i}^+}) =  
  1\otimes e_{i,-b_{2,i}^+} +  e_{i,0} \otimes \phi^+_{i,0},
\end{equation}
\begin{equation}
  \Delta_{\bmu^\pm_1,\bmu^\pm_2}(f_{i,b_{1,i}^-}) = 
  f_{i,b_{1,i}^-} \otimes 1 + \phi^-_{i,0} \otimes f_{i,0}, 
\end{equation}
\begin{equation}
\begin{split}
  \Delta_{\bmu^\pm_1,\bmu^\pm_2}&(e_{i,b_{2,i}^- - 1}) =  1\otimes e_{i,b_{2,i}^- - 1} \\
  &\quad + (q-q^{-1})^2\sum_{k\leq i< l} \epsilon_{ilk} (-1)^{p_{k,i+1}} q_i^{-1+\delta_{i,k}}(\tau_i\tau_k^{-1}) \,
         \bar{E}^{(-1)}_{kl} \otimes B^{-}_{ik} \bar{F}^{(0)}_{l,i+1} \phi^{-}_{i,0}, 
\end{split}
\end{equation}
\begin{equation}\label{eq:f1-boundary}
\begin{split}
  \Delta_{\bmu^\pm_1,\bmu^\pm_2}&(f_{i,-b_{1,i}^+ + 1}) = f_{i,-b_{1,i}^+ + 1} \otimes 1 \\
  &+ (q-q^{-1})^2 \sum_{k\leq i < l} \epsilon_{ilk} (-1)^{p_{k,i}} 
     q_{i+1}^{-1+\delta_{i+1,l}} (\tau_i^{-1} \tau_k) \,
     \bar{E}^{(0)}_{i+1,l} \bar{B}^+_{ki} \phi^+_{i,0} \otimes \bar{F}^{(1)}_{lk},
\end{split}
\end{equation}
with the elements 
  $\{ \bar{E}^{(0)}_{ba}, \bar{E}^{(-1)}_{ba}, \bar{F}^{(0)}_{ab}, \bar{F}^{(1)}_{ab}, 
   \bar{B}^{+}_{ba}, \bar{B}^{-}_{ab} \}_{1\leq b\leq a \leq N}$ 
defined exactly as in Proposition~\ref{cor:explicit coproduct}. 
\end{proposition}

\begin{proof}
The proof is completely analogous to that of Proposition~\ref{cor:explicit coproduct}, whereas in the shifted setup 
we use Lemma~\ref{lem:sl vs gl shifted}(a) and Theorem~\ref{thm:super-FPT} instead. As the inverse of the 
isomorphism~\eqref{eq:shifted-sl-DF} maps
\begin{equation*}
\begin{split}
  & \te_{i,i+1}^{(r)} \mapsto (q-q^{-1})\tau_i^{r}e_{i,r} \ \ (r\geq 0), \quad 
    \te_{i,i+1}^{(r)} \mapsto -(q-q^{-1})\tau_i^{r}e_{i,r} \ \ (r< 0), \\
  & \tf_{i+1,i}^{(r)} \mapsto (-1)^{|i|}(q-q^{-1})\tau_i^{r}f_{i,r} \ \ (r > 0), \quad 
    \tf_{i+1,i}^{(r)} \mapsto (-1)^{|i|+1}(q-q^{-1})\tau_i^{r}f_{i,r} \ \ (r \leq 0), \\
  & \tg^{\pm}_{i+1}(\tg^\pm_i)^{-1} \mapsto \tau_i^{\mp b^\pm_i}\phi^\pm_{i,0}, \quad 
    \tg^{(\pm1)}_{i+1} (\tg^{\pm}_{i+1})^{-1} - \tg^{(\pm1)}_{i} (\tg^{\pm}_{i})^{-1}  \mapsto \pm \tau_i^{\pm1}(q-q^{-1})h_{i,\pm 1}, 
\end{split}
\end{equation*}
the result follows directly from Theorem~\ref{thm:shifted-explicit-rtt}. 
\end{proof}

Let $U^\geq_{\bmu^+,\bmu^-}(L\ffsl)$ and $U^\leq_{\bmu^+,\bmu^-}(L\ffsl)$ be the subalgebras generated by 
$U^>_{\bmu^+,\bmu^-}(L\ffsl), U^0_{\bmu^+,\bmu^-}(L\ffsl)$ and $U^<_{\bmu^+,\bmu^-}(L\ffsl), U^0_{\bmu^+,\bmu^-}(L\ffsl)$, 
respectively. We note the following natural inclusions due to~\eqref{eq:shifted-ef-rel}:
\begin{equation}\label{eq:natural inclusion}
  [e_{i,r},U^{<}_{\bmu^+,\bmu^-}(L\ffsl)]\subset U^{\leq}_{\bmu^+,\bmu^-}(L\ffsl), \qquad  
  [f_{i,r}, U^{>}_{\bmu^+,\bmu^-}(L\ffsl)]\subset U^{\geq}_{\bmu^+,\bmu^-}(L\ffsl) 
\end{equation}
for all $i\in I, r\in \BZ$. We also have 
  $\Delta_{\bmu^\pm_1,\bmu^\pm_2}(h_{i,\pm 1})\in 
   h_{i,\pm 1}\otimes 1 + 1\otimes h_{i,\pm 1} + U^>_{\bmu^+_1,\bmu^-_1}(L\ffsl) \otimes U^<_{\bmu^+_2,\bmu^-_2}(L\ffsl)$
for any $\bmu^\pm_1,\bmu^\pm_2\leq 0$, due to~\eqref{eq:h1-image-shifted}--\eqref{eq:h-1-image-shifted}.

\begin{lemma}\label{cor:coproduct asymptotic}
For any $\bmu^\pm_1,\bmu^\pm_2\leq 0$ and any $i\in I$, we have
\begin{align}
  & \Delta_{\bmu^\pm_1,\bmu^\pm_2}(e_{i}(z)) =  
    1\otimes e_{i}(z) + X^+_{e,i}(z) (1\otimes \phi^+_i(z)) - X^-_{e,i}(z) (1\otimes \phi^-_i(z)), 
    \label{eq:e-asymptotic}\\
  & \Delta_{\bmu^\pm_1,\bmu^\pm_2}(f_{i}(z)) = 
    f_{i}(z)\otimes 1 + (\phi^+_i(z) \otimes 1) X^+_{f,i}(z) - (\phi^-_i(z) \otimes 1) X^-_{f,i}(z),
    \label{eq:f-asymptotic}\\
  & \Delta_{\bmu^\pm_1,\bmu^\pm_2}(\phi^\pm_{i}(z)) =  
    X^\pm_{\phi,i+1}(z) (\phi^\pm_i (z) \otimes \phi^\pm_{i}(z)) X^\pm_{\phi,i}(z)^{-1}, 
    \label{eq:g-asymptotic}
\end{align}
for some series $X^\pm_{e,i}(z), X^\pm_{f,i}(z), X^\pm_{\phi,i}(z) \in \bU_{\bmu^\pm_1,\bmu^{\pm}_2}[[z^{\mp 1}]]$  
with $\bU_{\bmu^\pm_1,\bmu^{\pm}_2}=U^>_{\bmu^+_1,\bmu^-_1}(L\ffsl) \otimes U^<_{\bmu^+_2,\bmu^-_2}(L\ffsl)$. 
\end{lemma}

\begin{proof}
Pick any lifts $\mu^\pm_1,\mu^\pm_2\in \Lambda^\vee$ of $\bmu^\pm_1,\bmu^\pm_2$, respectively. 
On the RTT side, the antidominantly shifted version of Lemma \ref{lem:RTT_EFG} gives
\begin{equation*}
\begin{split}
  & \DRTT_{\mu^\pm_1,\mu^\pm_2}(\tE^\pm_{i,i+1}) = (\tE_2^\pm)_{i,i+1} + (\tG_2^\pm)^{-1}_{i} \tU^\pm_{i,i+1} (\tG_2^\pm)_{i+1}, \\ 
  & \DRTT_{\mu^\pm_1,\mu^\pm_2}(\tF^\pm_{i+1,i}) = (\tF_1^\pm)_{i+1,i} + (\tG_1^\pm)_{i+1} \tV^\pm_{i+1,i} (\tG_1^\pm)_i^{-1}, \\
  & \DRTT_{\mu^\pm_1,\mu^\pm_2}(\tG^\pm_{i+1}(\tG^\pm)_i^{-1}) 
    = (\tG^\pm_1)_{i+1}\tW^\pm_{i+1}(\tG^\pm_2)_{i+1} (\tG^\pm_2)_{i}^{-1}(\tW^\pm)^{-1}_{i} (\tG^\pm_1)_{i}^{-1},
\end{split}
\end{equation*}
with the Gauss decomposition $\tE_1^\pm\tF_2^\pm = \tV^\pm\tW^\pm\tU^\pm$, whereas we keep $z$-dependence implicit and use only 
one index for entries of diagonal matrices. Let us rewrite these formulas as follows:
\begin{equation}\label{eq:EFG-coproduct-basic}
\begin{split}
  & \DRTT_{\mu^\pm_1,\mu^\pm_2}(\tE^\pm_{i,i+1}) = (\tE_2^\pm)_{i,i+1} 
    + \big[(\tG_2^\pm)^{-1}_{i} \tU^\pm_{i,i+1} (\tG_2^\pm)_{i}\big] \cdot \big[(\tG_2^\pm)^{-1}_{i}(\tG_2^\pm)_{i+1}\big], \\ 
  & \DRTT_{\mu^\pm_1,\mu^\pm_2}(\tF^\pm_{i+1,i}) = (\tF_1^\pm)_{i+1,i} 
    + \big[(\tG_1^\pm)_{i+1} (\tG_1^\pm)^{-1}_i\big] \cdot  \big[(\tG_1^\pm)_i\tV^\pm_{i+1,i} (\tG_1^\pm)_i^{-1}\big], \\
  & \DRTT_{\mu^\pm_1,\mu^\pm_2}(\tG^\pm_{i+1}(\tG^\pm)_i)^{-1}) \\
  & = [(\tG^\pm_1)_{i+1}\tW^\pm_{i+1} (\tG^\pm_1)_{i+1}^{-1}] \cdot [(\tG^\pm_1)_{i+1}(\tG^\pm_1)_{i}^{-1}] 
    \cdot [(\tG^\pm_2)_{i+1} (\tG^\pm_2)_{i}^{-1}] \cdot [(\tG^\pm_1)_{i} (\tW^\pm)^{-1}_{i} (\tG^\pm_1)_{i}^{-1}].
\end{split}
\end{equation}

Let $U_{\mu^+,\mu^-}^{\RTT,>}(L\ffgl)$ and $U_{\mu^+,\mu^-}^{\RTT,<}(L\ffgl)$ 
(resp.\ $U_{\mu^+,\mu^-}^{\RTT,\geq}(L\ffgl)$ and $U_{\mu^+,\mu^-}^{\RTT,\leq}(L\ffgl)$) be the $\bK$ subalgebras of 
$U_{\mu^+,\mu^-}^{\RTT}(L\ffgl)$ generated by entries of the Gaussian matrices $\tE^\pm$ and $\tF^\pm$ 
(resp.\  $\tE^\pm$ and $\tG^\pm$ or $\tF^\pm$ and $\tG^\pm$). 
As $z$-coefficients in all matrix entries $(\tE_1^\pm\tF_2^\pm)_{kl}$ are in 
  $\bU^{\RTT}_{\mu^\pm_1,\mu^{\pm}_2}
   =U_{\mu^+_1,\mu^-_1}^{\mathrm{rtt}, >}(L\ffgl) \otimes U_{\mu^+_2,\mu^-_2}^{\mathrm{rtt},<}(L\ffgl)$, 
we see that so are $z$-coefficients in all matrix entries of $\tV^\pm_{kl}, \tW^{\pm}_{k}, (\tW^{\pm})^{-1}_{k}, \tU^\pm_{kl}$.

\begin{claim}\label{claim} 
All $z$-coefficients in all matrix entries of 
$(\tG_2^\pm)^{-1}_i \tU^\pm_{i,i+1} (\tG_2^\pm)_{i}$, $(\tG_1^\pm)_i\tV^\pm_{i+1,i} (\tG_1^\pm)_i^{-1}$, 
and $(\tG^\pm_1)_{i+1}\tW^\pm_{i+1} (\tG^\pm_1)^{-1}_{i+1}$ are elements of $\bU^{\RTT}_{\mu^\pm_1,\mu^{\pm}_2}$.
\end{claim}

\begin{proof}[Proof of Claim~\ref{claim}]
We only consider $(\tG_2^\pm)^{-1}_i \tU^\pm_{i,i+1} (\tG_2^\pm)_{i}$, as the other cases are similar.

Recall the relation~\eqref{eq:loop-rel2.2-gl} on the Drinfeld side (with $p=(\epsilon_j,\alpha_i)$):
\begin{equation*}
  (z-w)K_{j}^{\pm}(z) F_{i}(w)= F_{i}(w)K_{j}^{\pm}(z)\cdot (q^{p}z-q^{-p}w).
\end{equation*}
Extracting $z^{-a}w^{-b}$-coefficients, we get 
$K^+_{j,a+1}F_{i,b}-K^+_{j,a}F_{i,b+1}=q^pF_{i,b}K^+_{j,a+1}-q^{-p}F_{i,b+1}K^+_{j,a}$ for all $a,b\in \BZ$, 
where we set $K^+_{j,<0}=0$. Multiplying this equality by $z^{-a}w^{-b}$ and summing now only over $a\geq -1, b\geq 0$, we obtain 
$$
  zK^+_j(z) (F^+_i(w)-f_{i,0}) - K^+_j(z) w F^+_i(w) = q^p (F^+_i(w)-f_{i,0}) zK^+_j(z) - q^{-p}w F^+_i(w)K^+_j(z),
$$
where $F^+_i(w)=\sum_{r>0} f_{i,r}z^{-r}$. Therefore, we obtain
\begin{equation}\label{eq:half-current-extras}
  (z-w)K^+_j(z)F^+_i(w) - zK^+_j(z)f_{i,0} + q^p z f_{i,0} K^+_j(z) = (q^p z - q^{-p}w) F^+_i(w)K^+_j(z).
\end{equation}  
Plugging $w=q^{2p}z$ in~\eqref{eq:half-current-extras}, we obtain 
$- zK^+_j(z)f_{i,0} + q^p z f_{i,0} K^+_j(z) = (q^{2p}-1)zK^+_j(z)F^+_i(q^{2p}z)$. 
Plugging the latter into~\eqref{eq:half-current-extras} and multiplying by $K^+_j(z)^{-1}$ on the left gives us
\begin{equation}\label{eq:half-current-1}
  K^+_j(z)^{-1} F^+_i(w)K^+_j(z) = \frac{z-w}{q^p z - q^{-p}w} F^+_i(w) - \frac{(q^{2p}-1)z}{q^p z - q^{-p}w} F^+_i(q^{2p}z).
\end{equation}  
Likewise, for $F^-_i(w)=-\sum_{r\leq 0} f_{i,r}w^{-r}$, we also derive a similar relation 
\begin{equation}\label{eq:half-current-2}
  K^-_j(z)^{-1} F^-_i(w)K^-_j(z) = \frac{z-w}{q^p z - q^{-p}w} F^-_i(w) - \frac{(q^{2p}-1)z}{q^p z - q^{-p}w} F^-_i(q^{2p}z).
\end{equation}

As $\tU^\pm_{i,i+1}\in \bU^{\RTT}_{\mu^\pm_1,\mu^\pm_2}[[z^{\mp 1}]]$, the relations~\eqref{eq:half-current-1}--\eqref{eq:half-current-2} 
imply $(\tG_2^\pm)^{-1}_i \tU^\pm_{i,i+1} (\tG_2^\pm)_{i} \in \bU^{\RTT}_{\mu^\pm_1,\mu^\pm_2}[[z^{\mp 1}]]$. 
The proof for the other terms is analogous.
\end{proof}

Combining Claim~\ref{claim} with~\eqref{eq:EFG-coproduct-basic} and pulling back through \eqref{eq:shifted-sl-DF} completes the proof.
\end{proof}

\begin{remark}\label{rem:X-indep}
We need to emphasize that expressions for $X^\pm_{e,i}(z), X^\pm_{f,i}(z), X^\pm_{\phi,i}(z)$ in terms of $e_{i,r} \otimes 1$ and 
$1 \otimes f_{i,r}$ are independent of the shifts. As an example, consider $(\tG_2^\pm)^{-1}_{i} \tU^\pm_{i,i+1} (\tG_2^\pm)_{i+1}$ 
on the RTT side. Writing $\tG^\pm=z^{\mp \mu^{\pm}}\bar{G}^\pm$, we note that both $\tU^\pm_{i,i+1}, \bar{G}^\pm$ are shift independent, 
and 
\begin{equation*}
  (\tG_2^\pm)^{-1}_{i} \tU^\pm_{i,i+1} (\tG_2^\pm)_{i+1}
  =\big[(\bar{G}_2^\pm)^{-1}_{i} \tU^\pm_{i,i+1} (\bar{G}_2^\pm)_{i}\big] \cdot 
   \big[(\bar{G}_2^\pm)^{-1}_{i}(\bar{G}_2^\pm)_{i+1} \cdot z^{\pm \mu^\pm(\alpha_i)}\big], 
\end{equation*}
cf.\ the first equation of~\eqref{eq:EFG-coproduct-basic}. Invoking the definition of Cartan currents $\phi^\pm_i(z)$ 
in~\eqref{eq:phi-shifted}, we see that $z^{\pm \mu^\pm(\alpha_i)}$ is absorbed in $1\otimes \phi^\pm_i(z)$, while $X^\pm_{e,i}(z)$ 
are indeed independent of the shifts $\mu^{\pm}$. 
\end{remark}

The following compatibility will play crucial role in the next subsection:

\begin{proposition}\label{lem:antidominant compatibility}
For any $\bmu^\pm_1,\bmu^\pm_2,\bnu^\pm_1,\bnu^\pm_2 \leq 0$, the following diagram is commutative: 
\begin{equation*}
\begin{tikzcd}
			{U_{\bmu^+,\bmu^-}(L\ffsl)} &&&& 
              {U_{\bmu^+_1,\bmu^-_1}(L\ffsl)\otimes U_{\bmu^+_2,\bmu^-_2}(L\ffsl)} \\ \\
			{U_{\bmu^+ +\bnu^+,\bmu^- + \bnu^-}(L\ffsl)}&&&& 
              U_{\bmu^+_1 +\bnu^+_1,\bmu^-_1 + \bnu^-_1}(L\ffsl)\otimes U_{\bmu^+_2 +\bnu^+_2,\bmu^-_2 + \bnu^-_2}(L\ffsl)
			\arrow["{\Delta_{\bmu^\pm_1,\bmu^\pm_2}}", from=1-1, to=1-5]
			\arrow["{\shift_{\bmu^\pm_1,0,\bnu^\pm_1}\otimes \shift_{\bmu^\pm_2,\bnu^\pm_2,0}}", from=1-5, to=3-5]
			\arrow["{\shift_{\bmu^\pm,\bnu^\pm_2,\bnu^\pm_1}}", from=1-1, to=3-1]
			\arrow["{\Delta_{\bmu^\pm_1+\bnu^\pm_1,\bmu^\pm_2+\bnu^\pm_2}}", from=3-1, to=3-5]
\end{tikzcd}
\end{equation*}
\end{proposition}

\begin{proof}
The result follows from Lemma \ref{cor:coproduct asymptotic}. For $i\in I$, set  
$p_{1,i}(z) = (1-z^{-1})^{-(\bnu^+_1 + \bnu^-_1)(\alpha_i)}z^{-\bnu^+_1(\alpha_i)}$ 
and $p_{2,i}(z) = (1-z^{-1})^{-(\bnu^+_2 + \bnu^-_2)(\alpha_i)}z^{-\bnu^+_2(\alpha_i)}$. 
For the first composition 
  $(\shift_{\bmu^\pm_1,0,\bnu^\pm_1}\otimes \shift_{\bmu^\pm_2,\bnu^\pm_2,0}) \circ \Delta_{\bmu^\pm_1,\bmu^\pm_2}$, 
its action is computed in two steps as follows:
\begin{align*}
  e_{i}(z) 
  & \mapsto 1\otimes e_{i}(z) + X^+_{e,i}(z) (1\otimes \phi^+_i(z)) - X^-_{e,i}(z) (1\otimes \phi^-_i(z)) \\
  & \mapsto 1\otimes \big(e_{i}(z) p_{2,i}(z)\big) + X^+_{e,i}(z) \big(1\otimes \phi^+_i(z)p_{2,i}(z)\big) 
    - X^-_{e,i}(z) \big(1\otimes \phi^-_i(z)p_{2,i}(z)\big), \\
  f_{i}(z) 
  & \mapsto f_i(z) \otimes 1 + (\phi_i^+(z) \otimes 1)X^+_{f,i}(z) - (\phi_i^-(z) \otimes 1)X^-_{f,i}(z) \\
  & \mapsto (f_i(z)p_{1,i}(z)) \otimes 1 + (\phi_i^+(z)p_{1,i}(z) \otimes 1)X^+_{f,i}(z) 
    - (\phi_i^-(z)p_{1,i}(z) \otimes 1)X^-_{f,i}(z), \\
  \phi^\pm_i(z) 
  & \mapsto X^\pm_{\phi,i+1}(z) (\phi^\pm_i (z) \otimes \phi^\pm_{i}(z)) X^\pm_{\phi,i}(z)^{-1} \\
  & \mapsto X^\pm_{\phi,i+1}(z) (\phi^\pm_i(z) p_{1,i}(z) \otimes \phi^\pm_{i}(z) p_{2,i}(z)) X^\pm_{\phi,i}(z)^{-1},
\end{align*}
where we used $\shift_{\bmu^\pm_1,0,\bnu^\pm_1}\otimes \shift_{\bmu^\pm_2,\bnu^\pm_2,0}(X) = X$ for 
$X=X^\pm_{e,i}, X^\pm_{f,i}, X^\pm_{\phi,i}$, due to Remark~\ref{rem:X-indep} and 
\begin{equation}\label{eq:trivial action}
  \shift_{\bmu^\pm_1,0,\bnu^\pm_1}\otimes \shift_{\bmu^\pm_2,\bnu^\pm_2,0}(e_{i,r} \otimes 1) = e_{i,r}\otimes 1, \quad 
  \shift_{\bmu^\pm_1,0,\bnu^\pm_1}\otimes \shift_{\bmu^\pm_2,\bnu^\pm_2,0}(1 \otimes f_{i,r}) = 1 \otimes f_{i,r} \quad
  \forall\, i\in I, r\in \BZ.
\end{equation}
For the second composition $\Delta_{\bmu^\pm_1+\bnu^\pm_1,\bmu^\pm_2+\bnu^\pm_2} \circ \shift_{\bmu^\pm,\bnu^\pm_2,\bnu^\pm_1}$, 
its action is computed in two steps:
\begin{align*}
  e_i(z) & \mapsto e_i(z) p_{2,i}(z) \\
    & \mapsto \big(1\otimes e_{i}(z) + X^+_{e,i}(z) (1\otimes \phi^+_i(z)) - X^-_{e,i}(z) (1\otimes \phi^-_i(z)) \big)p_{2,i}(z), \\
  f_i(z) & \mapsto f_i(z) p_{1,i}(z) \\
    & \mapsto \big(f_i(z) \otimes 1 + (\phi_i^+(z) \otimes 1)X^+_{f,i}(z) - (\phi_i^-(z) \otimes 1)X^-_{f,i}(z) \big) p_{1,i}(z), \\
  \phi^\pm_i(z) & \mapsto \phi^\pm_i(z) p_{1,i}(z) p_{2,i}(z) \\
    & \mapsto \big(X^\pm_{\phi,i+1}(z) (\phi^\pm_i (z) \otimes \phi^\pm_{i}(z)) X^\pm_{\phi,i}(z)^{-1}\big) p_{1,i}(z) p_{2,i}(z).
\end{align*}
Thus, the two compositions agree on the generators. This completes the proof. 
\end{proof}

\begin{remark}
Unless $m=n=1$, Proposition~\ref{lem:antidominant compatibility} can be checked directly by verifying the commutativity on the 
finite set of generators $\{(\phi^\pm_{i,0})^{\pm 1}, h_{i,\pm 1}, e_{i,-\bmu^+_2(\alpha_i)}, f_{i,1-\bmu^+_1(\alpha_i)}\}_{i\in I}$. 
The compatibility for $(\phi^\pm_{i,0})^{\pm 1}$ is clear, the check for $h_{i,\pm 1}$ is the same as in the proof of 
Proposition~\ref{prop:h-uniform-images}, and compatibility for $f_{i,1-\bmu^+_1(\alpha_i)}$ and $e_{i,-\bmu^+_2(\alpha_i)}$ 
is straightforward due to~\eqref{eq:e-dummy}--\eqref{eq:f-dummy} and~\eqref{eq:trivial action}.
\end{remark}

\begin{remark}\label{rem:Borel compatibility}
Given any $\bmu^+_1,\bmu^+_2,\bmu^-\leq 0$, set $b^+_{1,i}=\bmu^+_1(\alpha_i),b^+_{2,i}=\bmu^+_2(\alpha_i)$ for $i\in I$, 
and consider the $\bK$ subalgebra $U^{\uparrow}_{\bmu^+_1, \bmu^+_2;\bmu^-}$ of $U_{\bmu^+_1+\bmu^+_2,\bmu^-}(L\ffsl)$ generated 
by $\{e_{i,-b^+_{2,i}}, (k^+_{i})^{\pm 1}, \hat{F}^{(1)}_{n1}\}_{i\in I}$ with  
  $\hat{F}^{(1)}_{n1}= \prod_{c=2}^{n-1} \epsilon_{1,c+1,c} \cdot 
   [\dots [f_{1,1-b^+_{1,1}}, f_{2,-b^+_{1,2}}]_{q^{s_{2}}}, \dots, f_{n-1,-b^+_{1,n-1}}]_{q^{s_{n-1}}}$.
We also define $U^{\uparrow}_q(L\ffsl)$ as a $\bK$ subalgebra of $\UDr$ generated by 
$\{e_{i,0}, (k_{i})^{\pm 1}, \bar{F}^{(1)}_{n1}\}_{i\in I}$, with $\bar{F}^{(1)}_{n1}$ from  
Proposition~\ref{cor:explicit coproduct}. According to Corollary~\ref{cor:Psi-explicit}, the isomorphism~\eqref{eq:DR=DJ} restricts 
to $\Phi_q\colon U^{\DrJ,\geq}_q(L\ffsl) \iso U^{\uparrow}_q(L\ffsl)$, hence, the coproduct~\eqref{eq:Delta-nonshifted} restricts to 
$\Delta\colon U^{\uparrow}_q(L\ffsl)\to U^{\uparrow}_q(L\ffsl)\otimes U^{\uparrow}_q(L\ffsl)$, cf.\ Remark~\ref{rem:DJ-Borel}. 
Then the assignment $e_{i,0} \mapsto e_{i,-b^+_{2,i}}, k_i\mapsto k^+_{i}, \bar{F}^{(1)}_{n1} \mapsto \hat{F}^{(1)}_{n1}$ 
defines a $\bK$ superalgebra homomorphism 
  $\jmath^{\uparrow}_{\bmu^+_1,\bmu^+_2;\bmu^-}\colon U^{\uparrow}_q(L\ffsl)\to U^{\uparrow}_{\bmu^+_1, \bmu^+_2;\bmu^-}$, 
making the following diagram commutative: 
\begin{equation*}
\begin{tikzcd}
			{U^{\uparrow}_q(L\ffsl)} &&&& 
              {U^{\uparrow}_q(L\ffsl)\otimes U^{\uparrow}_q(L\ffsl)} \\ \\
			{U^{\uparrow}_{\bmu^+_1,\bmu^+_2;\bmu^-_1+\bmu^-_2}} &&&&
              U^{\uparrow}_{\bmu^+_1,0;\bmu^-_1}\otimes U^{\uparrow}_{0,\bmu^+_2;\bmu^-_2}
			\arrow["{\Delta}", from=1-1, to=1-5]
            \arrow["{\jmath^{\uparrow}_{\bmu^+_1,0;\bmu^-_1} \otimes \jmath^{\uparrow}_{0,\bmu^+_2;\bmu^-_2}}", from=1-5, to=3-5]
			\arrow["{\jmath^{\uparrow}_{\bmu^+_1,\bmu^+_2;\bmu^-_1 + \bmu^-_2}}", from=1-1, to=3-1]
			\arrow["{\Delta_{\bmu^\pm_1,\bmu^\pm_2}}", from=3-1, to=3-5]
\end{tikzcd}
\end{equation*}
Likewise, given any $\bmu^-_1,\bmu^-_2,\bmu^+\leq 0$, set $b^-_{1,i}=\bmu^-_1(\alpha_i), b^-_{2,i}=\bmu^-_2(\alpha_i)$ for $i\in I$, 
and consider the $\bK$ subalgebra $U^{\downarrow}_{\bmu^+;\bmu^-_1,\bmu^-_2}$ of $U_{\bmu^+,\bmu^-_1+\bmu^-_2}(L\ffsl)$ generated 
by $\{f_{i,b^-_{1,i}}, (k^-_{i})^{\pm 1}, \hat{E}^{(-1)}_{1n}\}_{i\in I}$ with  
  $\hat{E}^{(-1)}_{1n} = \prod_{c=2}^{n-1} \big(\epsilon_{1,c+1,c} (-1)^{s_c}\big)  \cdot 
     [e_{n-1,b^-_{2,n-1}}\, \dots, [e_{2,b^-_{2,2}}, e_{1,b^-_{2,1}-1}]_{q^{-s_{2}}} \dots]_{q^{-s_{n-1}}}$.
We also define $U^{\downarrow}_q(L\ffsl)$ as a $\bK$ subalgebra of $\UDr$ generated by 
$\{f_{i,0}, (k_{i})^{\pm 1}, \bar{E}^{(-1)}_{1n}\}_{i\in I}$, with $\bar{E}^{(-1)}_{1n}$ from  
Proposition~\ref{cor:explicit coproduct}. According to Corollary~\ref{cor:Psi-explicit}, the isomorphism~\eqref{eq:DR=DJ} restricts 
to $\Phi_q\colon U^{\DrJ,\leq}_q(L\ffsl) \iso U^{\downarrow}_q(L\ffsl)$, hence, the coproduct~\eqref{eq:Delta-nonshifted} restricts to 
$\Delta\colon U^{\downarrow}_q(L\ffsl)\to U^{\downarrow}_q(L\ffsl)\otimes U^{\downarrow}_q(L\ffsl)$, cf.\ Remark~\ref{rem:DJ-Borel}. 
Then the assignment 
$f_{i,0} \mapsto f_{i,b^-_{1,i}}, k_i\mapsto (k^-_{i})^{-1}, \bar{E}^{(-1)}_{1n} \mapsto \hat{E}^{(-1)}_{1n}$ 
defines a $\bK$ superalgebra homomorphism 
  $\jmath^{\downarrow}_{\bmu^+;\bmu^-_1,\bmu^-_2}\colon U^{\downarrow}_q(L\ffsl)\to U^{\downarrow}_{\bmu^+;\bmu^-_1, \bmu^-_2}$, 
making the following diagram commutative: 
\begin{equation*}
\begin{tikzcd}
			{U^{\downarrow}_q(L\ffsl)} &&&& 
              {U^{\downarrow}_q(L\ffsl)\otimes U^{\downarrow}_q(L\ffsl)} \\ \\
			{U^{\downarrow}_{\bmu^+_1+\bmu^+_2;\bmu^-_1,\bmu^-_2}} &&&&
              U^{\downarrow}_{\bmu^+_1;\bmu^-_1,0}\otimes U^{\downarrow}_{\bmu^+_2;0,\bmu^-_2}
			\arrow["{\Delta}", from=1-1, to=1-5]
            \arrow["{\jmath^{\downarrow}_{\bmu^+_1;\bmu^-_1,0} \otimes \jmath^{\downarrow}_{\bmu^+_2;0,\bmu^-_2}}", from=1-5, to=3-5]
			\arrow["{\jmath^{\downarrow}_{\bmu^+_1+\bmu^+_2;\bmu^-_1,\bmu^-_2}}", from=1-1, to=3-1]
			\arrow["{\Delta_{\bmu^\pm_1,\bmu^\pm_2}}", from=3-1, to=3-5]
\end{tikzcd}
\end{equation*}
These results are super analogues of~\cite[Propositions H.1 and H.22]{FT2019} and are proved analogously.
\end{remark}

   %%%%%%%%%%%%%%%%%%%%%%%%%%%%%%%%%%%%%%%%%%%%%%%%%%%%%%%%%%%
   %%%%%%%%%%%%%%%%%%%%%%%%%%%%%%%%%%%%%%%%%%%%%%%%%%%%%%%%%%%

\subsection{Shifted Drinfeld--Jimbo coproduct homomorphisms}\label{ssec:shifted-coproducts}
\

While in the previous subsection, we constructed coproduct homomorphisms 
\[
  \Delta_{\bmu^\pm_1,\bmu^\pm_2}\colon U_{\bmu^+_1 + \bmu^+_2,\bmu^-_1 + \bmu^-_2}(L\ffsl)\to 
  U_{\bmu^+_1,\bmu^-_1}(L\ffsl) \otimes U_{\bmu^+_2,\bmu^-_2}(L\ffsl)
\]
for any antidominant shifts $\bmu^\pm_1, \bmu^\pm_2$ naturally by pulling back the RTT coproduct~\eqref{eq:rtt-coproduct-shift}
through the isomorphism of Theorem~\ref{thm:super-FPT}, we shall now utilize the shift homomorphisms of Lemma~\ref{lem:shift homo} 
to generalize the above coproduct homomorphisms to arbitrary four shifts $\bmu^\pm_1, \bmu^\pm_2\in \bLambda^\vee$. 
To simplify our notations, we shall use $U_{\bmu^+,\bmu^-}=U_{\bmu^+,\bmu^-}(L\ffsl)$ and likewise 
$U^>_{\bmu^+,\bmu^-},  U^{\geq}_{\bmu^+,\bmu^-}, U^<_{\bmu^+,\bmu^-}, U^{\leq}_{\bmu^+,\bmu^-}$.

\begin{theorem}\label{thm: general coproduct maps}
For any $\bmu^\pm_1, \bmu^\pm_2\in \bLambda^\vee$, there is a unique $\bK$ superalgebra homomorphism
\begin{equation*}
  \Delta_{\bmu^\pm_1,\bmu^\pm_2}\colon U_{\bmu^+_1 +\bmu^+_2, \bmu^-_1+\bmu^-_2} \to 
  U_{\bmu^+_1,\bmu^-_1} \otimes U_{\bmu^+_2,\bmu^-_2}
\end{equation*}
such that for any $\bnu^\pm_1,\bnu^\pm_2\leq 0$ the following diagram is commutative:
\begin{equation}\tag{$\star$}
\begin{tikzcd}
			{U_{\bmu^+,\bmu^-}} &&&& 
              {U_{\bmu^+_1,\bmu^-_1} \otimes U_{\bmu^+_2,\bmu^-_2}} \\ \\
			{U_{\bmu^++\bnu^+,\bmu^-+\bnu^-}} &&&& 
              U_{\bmu^+_1+\bnu^+_1,\bmu^-_1+\bnu^-_1} \otimes U_{\bmu^+_2+\bnu^+_2,\bmu^-_2+\bnu^-_2}
			\arrow["{\Delta_{\bmu^\pm_1,\bmu^\pm_2}}", from=1-1, to=1-5]
			\arrow["{\shift_{\bmu^\pm_1,0,\bnu^\pm_1}\otimes \shift_{\bmu^\pm_2,\bnu^\pm_2,0}}", from=1-5, to=3-5]
			\arrow["{\shift_{\bmu^\pm,\bnu^\pm_2,\bnu^\pm_1}}", from=1-1, to=3-1]
			\arrow["{\Delta_{\bmu^\pm_1+\bnu^\pm_1,\bmu^\pm_2+\bnu^\pm_2}}", from=3-1, to=3-5]
\end{tikzcd}
\end{equation}
where we set $\bmu^\pm:=\bmu^\pm_1+\bmu^\pm_2$ and $\bnu^\pm=\bnu^\pm_1+\bnu^\pm_2$, and $\Delta_{\bmu^\pm_1,\bmu^\pm_2}$ 
coincide with those constructed in Proposition~\ref{prop:antidominant shift} when all four shifts $\bmu^\pm_1, \bmu^\pm_2$ 
are antidominant. 
\end{theorem}

\begin{proof}
In analogy with~\cite[Theorems 10.11, 10.26]{FT2019}, the proof proceeds in three steps (we prefer to work in the full generality 
of eight possible shifts involved instead of four as in~\emph{loc.\ cit.}). First, we construct 
$\Delta_{\bmu^\pm_1,\bmu^\pm_2}$ (this construction depends on a choice of sufficiently antidominant $\bnu^\pm_1,\bnu^\pm_2 \leq 0$, 
so that $\bmu^\pm_1+\bnu^\pm_1, \bmu^\pm_2+\bnu^\pm_2 \leq 0$). We next verify that this construction is independent of this choice 
of $\bnu^\pm_1,\bnu^\pm_2$. Finally, we prove the commutativity of the above diagram~($\star$) for any $\bnu^\pm_1,\bnu^\pm_2\leq 0$.

   %%%%%%%%%%%%%% Construction %%%%%%%%%%%%%%

\medskip
\noindent
\textbf{Step 1: Construction.}
\

Fix sufficiently antidominant $\bnu^\pm_1,\bnu^\pm_2 \leq 0$ such that $\bmu^\pm_1+\bnu^\pm_1, \bmu^\pm_2+\bnu^\pm_2 \leq 0$. 
Consider the diagram
\begin{equation*}
\begin{tikzcd}
			{U_{\bmu^+, \bmu^-}} &&&& 
              {U_{\bmu^+_1,\bmu^-_1}\otimes U_{\bmu^+_2, \bmu^-_2}} \\ \\
			{U_{\bmu^+ + \bnu^+, \bmu^- + \bnu^-}} &&&&
              U_{\bmu^+_1+\bnu^+_1,\bmu^-_1+\bnu^-_1}\otimes U_{\bmu^+_2+\bnu^+_2,\bmu^-_2+\bnu^-_2}
			\arrow["{\shift_{\bmu^\pm_1,0,\bnu^\pm_1}\otimes \shift_{\bmu^\pm_2,\bnu^\pm_2,0}}", from=1-5, to=3-5]
			\arrow["{\shift_{\bmu^\pm,\bnu^\pm_2,\bnu^\pm_1}}", from=1-1, to=3-1]
			\arrow["{\Delta=\Delta_{\bmu^{\pm}_1 + \bnu^{\pm}_1, \bmu^{\pm}_2 + \bnu^{\pm}_2}}", from=3-1, to=3-5]
\end{tikzcd}
\end{equation*}
where the bottom horizontal arrow $\Delta=\Delta_{\bmu^{\pm}_1 + \bnu^{\pm}_1, \bmu^{\pm}_2 + \bnu^{\pm}_2}$ was constructed 
in Proposition~\ref{prop:antidominant shift}. Since the vertical maps $\shift_{\bmu^\pm,\bnu^\pm_2,\bnu^\pm_1}$ and 
$\shift_{\bmu^\pm_1,0,\bnu^\pm_1}\otimes \shift_{\bmu^\pm_2,\bnu^\pm_2,0}$ are injective by Proposition~\ref{prop:shift injectivity}, 
the homomorphism $\Delta_{\bmu^{\pm}_1 + \bnu^{\pm}_1, \bmu^{\pm}_2 + \bnu^{\pm}_2}$ restricts to a homomorphism 
$\Delta_{\bmu^\pm_1,\bmu^\pm_2}\colon U_{\bmu^+,\bmu^-} \to U_{\bmu^+_1,\bmu^-_1} \otimes U_{\bmu^+_2, \bmu^-_2}$ 
making the above diagram commutative as far as we can prove
\begin{equation}\tag{$\diamondsuit$}\label{diamonsuit}
  \Delta(\shift_{\bmu^\pm,\bnu^\pm_2,\bnu^\pm_1}(U_{\mu^+,\mu^-}))\subset
  \shift_{\bmu^\pm_1,0,\bnu^\pm_1}\otimes \shift_{\bmu^\pm_2,\bnu^\pm_2,0}\, (U_{\bmu^+_1,\bmu^-_1} \otimes U_{\bmu^+_2, \bmu^-_2}).
\end{equation}

According to Lemma~\ref{cor:coproduct asymptotic}, for any $i\in I, r\in \BZ$ we have 
\begin{equation}\tag{$\diamond_1$}\label{diamond1}
\begin{split}
  & \Delta(e_{i,r})\in 1\otimes e_{i,r} 
    + U^>_{\bmu^+_1+\bnu^+_1,\bmu^-_1+\bnu^-_1}\otimes U^\leq_{\bmu^+_2+\bnu^+_2, \bmu^-_2+\bnu^-_2}, \\
  & \Delta(f_{i,r})\in f_{i,r}\otimes 1 + U^\geq_{\bmu^+_1+\bnu^+_1,\bmu^-_1+\bnu^-_1}\otimes U^<_{\bmu^+_2+\bnu^+_2, \bmu^-_2+\bnu^-_2}.
\end{split}
\end{equation}
We also note that the restriction 
\begin{equation}\tag{$\diamond_2$}\label{diamond2}
  \shift_{\bmu^\pm_1,0,\bnu^\pm_1}\otimes \shift_{\bmu^\pm_2,\bnu^\pm_2,0}\colon 
  U^{\geq}_{\bmu^+_1,\bmu^-_1}\otimes U^{\leq}_{\bmu^+_2, \bmu^-_2} \iso 
  U^{\geq}_{\bmu^+_1+\bnu^+_1,\bmu^-_1+\bnu^-_1}\otimes U^{\leq}_{\bmu^+_2+\bnu^+_2, \bmu^-_2+\bnu^-_2}
\end{equation}
is a superalgebra isomorphism. 
Consider the tuples $\{b^\pm_{1,i}\}_{i\in I}, \{b^\pm_{2,i}\}_{i\in I} \in \BZ_{\leq 0}^{N-1}$ corresponding to  
$\bnu^\pm_1,\bnu^\pm_2$ via $b^\pm_{1,i}=\bnu^\pm_1(\alpha_i), b^\pm_{2,i}=\bnu^\pm_2(\alpha_i)$ and set 
$b_{1,i}=b^+_{1,i}+b^-_{1,i}, b_{2,i}=b^+_{2,i}+b^-_{2,i}$. According to~(\ref{diamond1}) and definition of 
shift homomorphisms~\eqref{eq:shift}, we have 
\begin{equation*}
  \Delta(\shift_{\bmu^\pm,\bnu^\pm_2,\bnu^\pm_1}(e_{i,r}))\in  
  1\otimes \sum_{t=0}^{-b_{2,i}} (-1)^t \binom{-b_{2,i}}{t} e_{i,r-t-b^+_{2,i}} + 
  U^{>}_{\bmu^+_1+\bnu^+_1,\bmu^-_1+\bnu^-_1}\otimes U^{\leq}_{\bmu^+_2+\bnu^+_2, \bmu^-_2+\bnu^-_2}.
\end{equation*}
The right-hand side is an element of
 $\shift_{\bmu^\pm_1,0,\bnu^\pm_1}\otimes \shift_{\bmu^\pm_2,\bnu^\pm_2,0}\, (U_{\bmu^+_1,\bmu^-_1}\otimes U_{\bmu^+_2,\bmu^-_2})$,
due to~(\ref{diamond2}) and the equality
 $ 1\otimes \sum_{t=0}^{-b_{2,i}} (-1)^t \binom{-b_{2,i}}{t} e_{i,r-t-b^+_{2,i}} =
   \shift_{\bmu^\pm_1,0,\bnu^\pm_1}\otimes \shift_{\bmu^\pm_2,\bnu^\pm_2,0}\, (1\otimes e_{i,r})$.
Likewise, we have 
\begin{equation*}
  \Delta(\shift_{\bmu^\pm,\bnu^\pm_2,\nu^\pm_1}(f_{i,r}))\in
  \sum_{t=0}^{-b_{1,i}} (-1)^t \binom{-b_{1,i}}{t} f_{i,r-t-b^+_{1,i}}\otimes 1 +
  U^{\geq}_{\bmu^+_1+\bnu^+_1,\bmu^-_1+\bnu^-_1}\otimes U^{<}_{\bmu^+_2+\bnu^+_2,\bmu^-_2+\bnu^-_2}.
\end{equation*}
The right-hand side is an element of
  $\shift_{\bmu^\pm_1,0,\bnu^\pm_1}\otimes \shift_{\bmu^\pm_2,\bnu^\pm_2,0}\, (U_{\bmu^+_1,\bmu^-_1}\otimes U_{\bmu^+_2,\bmu^-_2})$,
due to~(\ref{diamond2}) and the equality
 $\sum_{t=0}^{-b_{1,i}} (-1)^t \binom{-b_{1,i}}{t} f_{i,r-t-b^+_{1,i}}\otimes 1 =
  \shift_{\bmu^\pm_1,0,\bnu^\pm_1}\otimes \shift_{\bmu^\pm_2,\bnu^\pm_2,0}\, (f_{i,r}\otimes 1)$.
We also have
\begin{equation*}
\begin{split}
  & \Delta\circ \shift_{\bmu^\pm,\bnu^\pm_2,\bnu^\pm_1} (\phi^+_{i,0})^{\pm 1} 
    = (\phi^+_{i,0})^{\pm 1}\otimes (\phi^+_{i,0})^{\pm 1} 
    = \shift_{\bmu^\pm_1,0,\bnu^\pm_1}\otimes \shift_{\bmu^\pm_2,\bnu^\pm_2,0}\, ((\phi^+_{i,0})^{\pm 1}\otimes (\phi^+_{i,0})^{\pm 1}),\\
  & \Delta\circ \shift_{\bmu^\pm,\bnu^\pm_2,\bnu^\pm_1} (\phi^-_{i,0})^{\pm 1}
    = (-1)^{b_{1,i}+b_{2,i}} (\phi^-_{i,0})^{\pm 1}\otimes (\phi^-_{i,0})^{\pm 1}
    = \shift_{\bmu^\pm_1,0,\bnu^\pm_1}\otimes \shift_{\bmu^\pm_2,\bnu^\pm_2,0}\, ((\phi^-_{i,0})^{\pm 1}\otimes (\phi^-_{i,0})^{\pm 1}).
\end{split}
\end{equation*}
Finally, combining the following equalities in $U_{\bmu^+ + \bnu^+, \bmu^- + \bnu^-}$: 
\begin{equation*}
  \phi^+_{i,r}=(q-q^{-1})[e_{i,r-(\bmu^+ + \bnu^+)(\alpha_i)},f_{i,0}], \quad  
  \phi^-_{i,-r}=(q^{-1}-q)[e_{i,-r+(\bmu^- + \bnu^-)(\alpha_i)},f_{i,0}] \quad \forall\, r>0
\end{equation*}
with~(\ref{diamond1},~\ref{diamond2}) and~\eqref{eq:natural inclusion}, we get
\begin{equation*}
  \Delta(\phi^+_{i,r}), \Delta(\phi^-_{i,-r})\in 
  U^{\geq}_{\bmu^+_1+\bnu^+_1,\bmu^-_1+\bnu^-_1}\otimes U^{\leq}_{\bmu^+_2+\bnu^+_2,\bmu^-_2+\bnu^-_2}
  \subset \shift_{\bmu^\pm_1,0,\bnu^\pm_1}\otimes \shift_{\bmu^\pm_2,\bnu^\pm_2,0}\, 
    (U^{\geq}_{\bmu^+_1,\bmu^-_1}\otimes U^{\leq}_{\bmu^+_2,\bmu^-_2}).
\end{equation*}
This establishes~(\ref{diamonsuit}). 
We thus obtain a homomorphism $\Delta_{\bmu^\pm_1,\bmu^\pm_2}$ for a particular choice of $\bnu^\pm_1,\bnu^\pm_2$.

  %%%%%%%%%%%%%% Independence %%%%%%%%%%%%%%

\medskip
\noindent
\textbf{Step 2: Uniqueness.}
\

Let us now show that the homomorphism $\Delta_{\bmu^\pm_1,\bmu^\pm_2}$ constructed above does not actually depend 
on the choice of $\bnu^\pm_1,\bnu^\pm_2$ made. To this end, fix another four antidominant shifts 
$\brho^\pm_1,\brho^\pm_2\leq 0$ such that $\bmu^\pm_1+\brho^\pm_1,\bmu^\pm_2+\brho^\pm_2\leq 0$, and set 
$\bnu^\pm=\bnu^\pm_1+\bnu^\pm_2, \brho^\pm=\brho^\pm_1+\brho^\pm_2$. 
Consider the following diagram:
\begin{equation*}
\begin{tikzcd}
			{U_{\bmu^+,\bmu^-}} &&&& 
              {U_{\bmu^+_1,\bmu^-_1}\otimes U_{\bmu^+_2,\bmu^-_2}} \\ \\
			{U_{\bmu^+ + \bnu^+, \bmu^- + \bnu^-}} &&&&
              {U_{\bmu^+_1+\bnu^+_1, \bmu^-_1+\bnu^-_1}\otimes U_{\bmu^+_2+\bnu^+_2, \bmu^-_2+\bnu^-_2}} \\ \\ 
   			{U_{\bmu^+ + \bnu^+ + \brho^+, \bmu^- + \bnu^- + \brho^-}} &&&&
              {U_{\bmu^+_1+\bnu^+_1+\brho^+_1, \bmu^-_1+\bnu^-_1+\brho^-_1}\otimes 
                U_{\bmu^+_2 + \bnu^+_2 + \brho^+_2, \bmu^-_2 + \bnu^-_2 + \brho^-_2}}
			\arrow["{\shift_{\bmu^\pm_1,0,\bnu^\pm_1}\otimes \shift_{\bmu^\pm_2,\bnu^\pm_2,0}}", from=1-5, to=3-5]
			\arrow["{\shift_{\bmu^\pm,\bnu^\pm_2,\bnu^\pm_1}}", from=1-1, to=3-1]
			\arrow["{\Delta_{\bmu^\pm_1+\bnu^\pm_1,\bmu^\pm_2+\bnu^\pm_2}}", from=3-1, to=3-5]
			\arrow["{\Delta_{\bmu^\pm_1+\bnu^\pm_1+\brho^\pm_1,\bmu^\pm_2+\bnu^\pm_2+\brho^\pm_2}}", from=5-1, to=5-5]
			\arrow["{\shift_{\bmu^\pm+\bnu^\pm,\brho^\pm_2,\brho^\pm_1}}", from=3-1, to=5-1]
			\arrow["{\shift_{\bmu^\pm_1+\bnu^\pm_1,0,\brho^\pm_1}\otimes \shift_{\bmu^\pm_2+\bnu^\pm_2,\brho^\pm_2,0}}", from=3-5, to=5-5]
\end{tikzcd}
\end{equation*}
By~\eqref{eq:shift composition}, we have
  $(\shift_{\bmu^\pm_1+\bnu^\pm_1,0,\brho^\pm_1}\otimes \shift_{\bmu^\pm_2+\bnu^\pm_2,\brho^\pm_2,0})\circ
   (\shift_{\bmu^\pm_1,0,\bnu^\pm_1}\otimes \shift_{\bmu^\pm_2,\bnu^\pm_2,0})=
   \shift_{\bmu^\pm_1,0,\bnu^\pm_1+\brho^\pm_1}\otimes \shift_{\bmu^\pm_2,\bnu^\pm_2+\brho^\pm_2,0}$
and
  $\shift_{\bmu^\pm+\bnu^\pm,\brho^\pm_2,\brho^\pm_1}\circ \shift_{\bmu^\pm,\bnu^\pm_2,\bnu^\pm_1}
   =\shift_{\bmu^\pm,\bnu^\pm_2+\brho^\pm_2,\bnu^\pm_1+\brho^\pm_1}$.
As the bottom square is commutative by Proposition~\ref{lem:antidominant compatibility}, we obtain that 
the maps $\Delta_{\bmu^\pm_1,\bmu^\pm_2}$ are the same when constructed from $(\bnu^\pm_1,\bnu^\pm_2)$ or 
$(\bnu^\pm_1+\brho^\pm_1,\bnu^\pm_2+\brho^\pm_2)$. Reversing the roles of quadruples 
$(\bnu^\pm_1,\bnu^\pm_2)$ and $(\brho^\pm_1,\brho^\pm_2)$, we also see that the maps $\Delta_{\bmu_1,\bmu_2}$ 
are the same when constructed from  $(\brho^\pm_1,\brho^\pm_2)$ or $(\bnu^\pm_1+\brho^\pm_1,\bnu^\pm_2+\brho^\pm_2)$. 
Thus, the maps $\Delta_{\bmu^\pm_1,\bmu^\pm_2}$ are indeed the same when constructed either from 
$(\bnu^\pm_1,\bnu^\pm_2)$ or~$(\brho^\pm_1,\brho^\pm_2)$.

   %%%%%%%%%%%%%% Commutativity %%%%%%%%%%%%%

\medskip 
\noindent
\textbf{Step 3: Compatibility.}
\

It remains to prove the commutativity of~($\star$) for any $\bnu^\pm_1,\bnu^\pm_2\leq 0$. Choose sufficiently antidominant 
$\brho^\pm_1,\brho^\pm_2\leq 0$ such that $\bmu^\pm_1+\bnu^\pm_1+\brho^\pm_1, \bmu^\pm_2+\bnu^\pm_2+\brho^\pm_2\leq 0$, and  
consider a diagram as in Step~2:
\begin{equation*}
\begin{tikzcd}
			{U_{\bmu^+,\bmu^-}} &&&& 
              {U_{\bmu^+_1,\bmu^-_1}\otimes U_{\bmu^+_2,\bmu^-_2}} \\ \\
			{U_{\bmu^+ + \bnu^+, \bmu^- + \bnu^-}} &&&&
              {U_{\bmu^+_1+\bnu^+_1, \bmu^-_1+\bnu^-_1}\otimes U_{\bmu^+_2+\bnu^+_2, \bmu^-_2+\bnu^-_2}} \\ \\ 
   			{U_{\bmu^+ + \bnu^+ + \brho^+, \bmu^- + \bnu^- + \brho^-}} &&&&
              {U_{\bmu^+_1+\bnu^+_1+\brho^+_1, \bmu^-_1+\bnu^-_1+\brho^-_1}\otimes 
                U_{\bmu^+_2 + \bnu^+_2 + \brho^+_2, \bmu^-_2 + \bnu^-_2 + \brho^-_2}}
			\arrow["{\Delta_{\bmu^\pm_1,\bmu^\pm_2}}", from=1-1, to=1-5]
			\arrow["{\shift_{\bmu^\pm_1,0,\bnu^\pm_1}\otimes \shift_{\bmu^\pm_2,\bnu^\pm_2,0}}", from=1-5, to=3-5]
			\arrow["{\shift_{\bmu^\pm,\bnu^\pm_2,\bnu^\pm_1}}", from=1-1, to=3-1]
			\arrow["{\Delta_{\bmu^\pm_1+\bnu^\pm_1,\bmu^\pm_2+\bnu^\pm_2}}", from=3-1, to=3-5]
			\arrow["{\Delta_{\bmu^\pm_1+\bnu^\pm_1+\brho^\pm_1,\bmu^\pm_2+\bnu^\pm_2+\brho^\pm_2}}", from=5-1, to=5-5]
			\arrow["{\shift_{\bmu^\pm+\bnu^\pm,\brho^\pm_2,\brho^\pm_1}}", from=3-1, to=5-1]
			\arrow["{\shift_{\bmu^\pm_1+\bnu^\pm_1,0,\brho^\pm_1}\otimes \shift_{\bmu^\pm_2+\bnu^\pm_2,\brho^\pm_2,0}}", from=3-5, to=5-5]
\end{tikzcd}
\end{equation*}
By our construction and~\eqref{eq:shift composition}, both the bottom square and the outer square are commutative, hence 
so is the top square (by the injectivity of all vertical maps, due to Proposition~\ref{prop:shift injectivity}).
\end{proof}

We note the following super analogue of~\cite[Corollary 10.12, Proposition 10.27]{FT2019}:

\begin{proposition}\label{prop:h-uniform-images}
For any $\bmu^\pm_1,\bmu^\pm_2\in \bLambda^\vee$, the images $\Delta_{\bmu^\pm_1,\bmu^\pm_2}(h_{i,\pm 1})$ are given 
by~\eqref{eq:h1-image-shifted}--\eqref{eq:h-1-image-shifted}.
\end{proposition}

\begin{proof}
Pick sufficiently antidominant $\bnu^\pm_1,\bnu^\pm_2\ll 0$ so that $\bmu^\pm_1+\bnu^\pm_1,\bmu^\pm_2+\bnu^\pm_2\leq 0$, and set 
$b^\pm_{1,i}=\bnu^\pm_1(\alpha_i), b^\pm_{2,i}=\bnu^\pm_2(\alpha_i)$. Note that (cf.~\cite[proof of Corollary 10.12]{FT2019}) 
\[
  \shift_{\bmu^\pm,\bnu^\pm_2,\bnu^\pm_1}(h_{i,\pm 1}) = h_{i,\pm 1} \pm (b^+_{1,i}+b^-_{1,i}+b^+_{2,i}+b^-_{2,i})/(q-q^{-1}).
\]
Likewise, $\shift_{\bmu^\pm_1,0,\bnu^\pm_1}\otimes \shift_{\bmu^\pm_2,\bnu^\pm_2,0}$ 
restricts to the identity map on the generators of $U^>_{\bmu^+_1,\bmu^-_1}\otimes U^<_{\bmu^+_2,\bmu^-_2}$,  
see~\eqref{eq:trivial action}, and maps 
  $h_{i,\pm 1}\otimes 1 + 1\otimes h_{i,\pm 1}\mapsto h_{i,\pm 1}\otimes 1 + 1\otimes h_{i,\pm 1} 
   \pm (b^+_{1,i}+b^-_{1,i}+b^+_{2,i}+b^-_{2,i})/(q-q^{-1})$. 
The result follows from \eqref{eq:h1-image-shifted}--\eqref{eq:h-1-image-shifted} for 
$\Delta_{\bmu^\pm_1+\bnu^\pm_1,\bmu^\pm_2+\bnu^\pm_2}(h_{i,\pm 1})$, due to the commutativity of~($\star$).
\end{proof}

The following is completely analogous to~\cite[Lemma 10.13]{FT2019}, mimicking~\cite[Proposition 4.14]{FKPRW2018}:

\begin{proposition}
For any $\bmu^\pm_1,\bmu^\pm_2,\bmu^\pm_3\in \bLambda^\vee$ with $\bmu^\pm_2\leq 0$, the following diagram is commutative: 
\begin{equation*}
\begin{tikzcd}
			{U_{\bmu^+_1+\bmu^+_2+\bmu^+_3,\bmu^-_1+\bmu^-_2+\bmu^-_3}} &&&& 
              {U_{\bmu^+_1,\bmu^-_1} \otimes U_{\bmu^+_2+\bmu^+_3, \bmu^-_2+\bmu^-_3}} \\ \\
			{U_{\bmu^+_1+\bmu^+_2,\bmu^-_1+\bmu^-_2} \otimes U_{\bmu^+_3,\bmu^-_3}} &&&&
              U_{\bmu^+_1,\bmu^-_1}\otimes U_{\bmu^+_2,\bmu^-_2} \otimes U_{\bmu^+_3, \bmu^-_3}
			\arrow["{\Delta_{\bmu^\pm_1,\bmu^\pm_2+\bmu^\pm_3}}", from=1-1, to=1-5]
			\arrow["{\Id \otimes \Delta_{\bmu^\pm_2,\bmu^\pm_3}}", from=1-5, to=3-5]
			\arrow["{\Delta_{\bmu^\pm_1+\bmu^\pm_2,\bmu^\pm_3}}", from=1-1, to=3-1]
			\arrow["{\Delta_{\bmu^\pm_1,\bmu^\pm_2} \otimes \Id}", from=3-1, to=3-5]
\end{tikzcd}
\end{equation*}
\end{proposition}

\begin{remark}
As in the non-super case, the commutativity of above diagram fails for general~$\bmu^\pm_2$.    
\end{remark}

   %%%%%%%%%%%%%%%%%%%%%%%%%%%%%%%%%%%%%%%%%%%%%%%%%%%%%%%%%%%
   %%%%%%%%%%%%%%%%%%%%%%%% Section 4 %%%%%%%%%%%%%%%%%%%%%%%%
   %%%%%%%%%%%%%%%%%%%%%%%%%%%%%%%%%%%%%%%%%%%%%%%%%%%%%%%%%%%

\section{Key isomorphism}\label{sec:super-FPT isomorphism}

In this section, we prove Theorem~\ref{thm:super-FPT}, which in the $n=0$ case establishes~\cite[Theorem~3.75]{FPT2022} 
without referring to~\cite[Conjecture 3.75]{FPT2022}. This utilizes the RTT coproduct homomorphisms 
\eqref{eq:rtt-coproduct-shift} combined with Theorem~\ref{thm:RTT vs Drinfeld gl} and the $q=1$ specialization of the 
RTT integral form from~\cite{Tsy2021,FT2019b}.

   %%%%%%%%%%%%%%%%%%%%%%%%%%%%%%%%%%%%%%%%%%%%%%%%%%%%%%%%%%%
   %%%%%%%%%%%%%%%%%%%%%%%%%%%%%%%%%%%%%%%%%%%%%%%%%%%%%%%%%%%

\subsection{RTT integral form and its PBWD basis}\label{ssec:RTT-form}
\

Let us recall the RTT integral form of (shifted) quantum affine superalgebras $U_{\mu^+,\mu^-}(L\ffgl)$ 
following the non-super version from~\cite{FT2019b} while also utilizing structural results of~\cite{Tsy2020,Tsy2021}. 
Let $\bA=\BC[q,q^{-1}]$. Define the RTT integral form $\fUDrgl$ to be the $\bA$-subalgebra of $\UDrgl$ generated by 
$\{K^\pm_{i,\pm d}\}_{1\leq i\leq N}^{d\geq 0}$ together with the following root vectors 
(for all $1\leq j<i\leq N$ and $r\in \BZ$)
\begin{equation}\label{eq:RTT-root-vectors}
\begin{split}
  & e^{(r)}_{ji}=(q-q^{-1}) [e_{j,r},[e_{j+1,0},\cdots,[e_{i-2,0},e_{i-1,0}]_{q_{i-1}}\cdots]_{q_{j+2}}]_{q_{j+1}}, \\  
  & f^{(r)}_{ij}=(q-q^{-1}) 
    [[\cdots[f_{i-1,0},f_{i-2,0}]_{q_{i-1}^{-1}},\cdots, f_{j+1,0}]_{q_{j+2}^{-1}},f_{j,r}]_{q_{j+1}^{-1}}. 
\end{split}
\end{equation}
Let $\fUpDrgl$ and $\fUmDrgl$ be the $\bA$-subalgebras of $\UDrgl$ generated by 
$\{e^{(r)}_{ji}\}_{j<i}^{r\in \BZ}$ and $\{f^{(r)}_{ij}\}_{j<i}^{r\in \BZ}$, which are free $\bA$-modules 
by~\cite[Theorem 5.11]{Tsy2021}. Consider $\Delta^+=\{(1\leq j<i\leq N)\}$ ordered lexicographically. 
Let $H$ denote the set of all functions $h\colon \Delta^+\times \BZ\to \BZ_{\geq 0}$ with finite support and such that 
$h(j,i,r)\in \{0,1\}$ if $|i|+|j|=\bbar{1}$. We define the following ordered monomials:  
\begin{equation}\label{eq:PBWD-bases}
  e_h=\overset{\to}{\prod_{(j,i)\in \Delta^+}} \prod_{r\in \BZ} \, \big(e^{(r)}_{ji}\big)^{h(j,i,r)}, \qquad
  f_h=\overset{\to}{\prod_{(j,i)\in \Delta^+}} \prod_{r\in \BZ} \, \big(f^{(r)}_{ij}\big)^{h(j,i,r)} \qquad 
  \forall\, h\in H.
\end{equation}
The first part of the next result is~\cite[Theorem 5.11]{Tsy2021} (generalized to arbitrary parity sequences using~\cite{Tsy2020}), 
while the second part is a super analogue of~\cite[Theorem 3.55]{FT2019}:

\begin{proposition}\label{prop:pbwd bases}
(a) $\{e_h\}_{h\in H}$ and $\{f_h\}_{h\in H}$ are $\bA$-bases of $\fUpDrgl$ and $\fUmDrgl$.

\noindent
(b) The products $\{f_{h'} K_{\bullet} e_{h}\}_{h,h'\in H}$ form $\bA$-basis of $\fUDrgl$, with $K_\bullet$ staying for 
any monomial in the generators $\{K^\pm_{i,\pm d}\}_{1\leq i\leq N}^{d\geq 0}$ where we don't allow appearance of both 
$K^+_{i,0}$ and $K^-_{i,0}$ simultaneously.
\end{proposition}

Following~\cite[\S 4]{FT2019b}, we likewise define the RTT integral form $\fU_{\mu^+,\mu^-}(L\ffgl)$ of the shifted quantum 
loop algebra $U_{\mu^+,\mu^-}(L\ffgl)$ as the $\bA$-subalgebra generated by $\{K^\pm_{i,\pm d}\}_{1\leq i\leq N}^{d\geq 0}$, 
$\{(K^\pm_{i,0})^{-1}\}_{i=1}^N$, and $\{e^{(r)}_{ji}, f^{(r)}_{ij}\}_{j<i}^{r\in \BZ}$ of~\eqref{eq:RTT-root-vectors}. 
We likewise define $\bA$-subalgebras $\fU^>_{\mu^+,\mu^-}(L\ffgl)$ and $\fU^<_{\mu^+,\mu^-}(L\ffgl)$. The following 
shifted analogue of Proposition~\ref{prop:pbwd bases} is proved exactly as~\cite[Proposition 4.8]{FT2019b}:

\begin{proposition}\label{prop:pbwd bases shifted}
(a) $\{e_h\}_{h\in H}$ and $\{f_h\}_{h\in H}$ are $\bA$-bases of $\fU^>_{\mu^+,\mu^-}(L\ffgl)$ and $\fU^<_{\mu^+,\mu^-}(L\ffgl)$.

\noindent
(b) The products $\{f_{h'} K_{\bullet} e_{h}\}_{h,h'\in H}$ form $\bA$-basis of $\fU_{\mu^+,\mu^-}(L\ffgl)$, with $K_\bullet$ 
staying for any monomial in the generators $\{K^\pm_{i,\pm d}\}_{1\leq i\leq N}^{d\geq 0}\cup \{(K^\pm_{i,0})^{-1}\}_{1\leq i\leq N}$.
\end{proposition}

   %%%%%%%%%%%%%%%%%%%%%%%%%%%%%%%%%%%%%%%%%%%%%%%%%%%%%%%%%%%
   %%%%%%%%%%%%%%%%%%%%%%%%%%%%%%%%%%%%%%%%%%%%%%%%%%%%%%%%%%%

\subsection{Interplay with RTT coproduct}\label{ssec:separation variables}
\

Let $\fURTT$ be the $\bA$-subalgebra of $\URTT$ generated by the same generators $t^{(r)}_{ij}, s^{(-r)}_{ij}$. The restriction 
of $\Upsilon_q$ from Theorem~\ref{thm:RTT vs Drinfeld gl} gives rise to the same-named $\bA$ superalgebra isomorphism 
\begin{equation}
  \Upsilon_q\colon \fUDrgl \iso \fURTT
\end{equation}
(explaining the terminology ``RTT integral form'' for $\fUDrgl$) due to Corollary~\ref{cor:all-nested} as 
\begin{equation}\label{eq:root matching}
  \Upsilon_q(e^{(r)}_{ji})= c^+(j,i,r) \te^{(r)}_{ji}, \qquad  
  \Upsilon_q(f^{(r)}_{ij})= c^-(j,i,r) \tf^{(r)}_{ij} \qquad \forall\, j<i,\ r\in \BZ,
\end{equation}
with invertible constants $c^\pm(j,i,r)\in \bA^\times$ explicitly given by 
$c^+(j,i,r)=(-1)^{\delta_{r<0}} \prod_{k=j+1}^{i-1} (-s_kq^{s_k})$ and 
$c^-(j,i,r)=(-1)^{\delta_{r\leq 0}+|j|} \prod_{k=j+1}^{i-1} (-q^{-s_k})$.
We can likewise define the integral form $\fU_{\mu^+,\mu^-}^{\RTT}(L\ffgl)$ of $U_{\mu^+,\mu^-}^{\RTT}(L\ffgl)$ for any 
$\mu^\pm \leq 0$. According to~\eqref{eq:root matching}, we note that the epimorphism $\Upsilon_{\mu^+,\mu^-}$ of 
Proposition~\ref{prop:RTT vs Drinfeld gl shifted} restricts to an epimorphism 
\begin{equation}\label{eq:shifted-integral-epi}
  \Upsilon_{\mu^+,\mu^-}\colon \fU_{\mu^+,\mu^-}(L\ffgl) \twoheadrightarrow \fU_{\mu^+,\mu^-}^{\RTT}(L\ffgl).
\end{equation}

To prove the injectivity of~\eqref{eq:shifted-integral-epi}, consider the iterated RTT coproduct map 
\begin{equation}\label{eq:triple-product}
  \varpi_{\mu^+,\mu^-}=(\Id\otimes \DRTT_{\mu^\pm,0})\circ\DRTT_{0,\mu^\pm}\colon 
  U_{\mu^+,\mu^-}^{\RTT}(L\ffgl) \to 
  U_{0,0}^{\RTT}(L\ffgl) \otimes U_{\mu^+,\mu^-}^{\RTT}(L\ffgl) \otimes U_{0,0}^{\RTT}(L\ffgl).
\end{equation}
It is clearly compatible with integral forms:
\begin{equation*}
  \varpi_{\mu^+,\mu^-}(\fU_{\mu^+,\mu^-}^{\RTT}(L\ffgl)) \subset 
  \fU_{0,0}^{\RTT}(L\ffgl) \otimes \fU_{\mu^+,\mu^-}^{\RTT}(L\ffgl) \otimes \fU_{0,0}^{\RTT}(L\ffgl),
\end{equation*}
thus giving rise to the composition 
\begin{equation}\label{eq:triple-product-integral}
  \tUpsilon_{\mu^+,\mu^-}=\varpi_{\mu^+,\mu^-}\circ \Upsilon_{\mu^+,\mu^-} \colon \fU_{\mu^+,\mu^-}(L\ffgl) \to 
  \fU_{0,0}^{\RTT}(L\ffgl) \otimes \fU_{\mu^+,\mu^-}^{\RTT}(L\ffgl) \otimes \fU_{0,0}^{\RTT}(L\ffgl).
\end{equation}
To prove Theorem~\ref{thm:super-FPT} it therefore suffices to prove the injectivity of $\tUpsilon_{\mu^+,\mu^-}$. 
Invoking the PBWD-basis of Proposition~\ref{prop:pbwd bases shifted}, this amounts to proving that 
$\tUpsilon_{\mu^+,\mu^-}$-images of the basis  $\{f_{h'} K_{\bullet} e_{h}\}$ are linearly independent over $\bA$. 
Furthermore, it suffices to check the latter in the $q=1$ specialization.

   %%%%%%%%%%%%%%%%%%%%%%%%%%%%%%%%%%%%%%%%%%%%%%%%%%%%%%%%%%%
   %%%%%%%%%%%%%%%%%%%%%%%%%%%%%%%%%%%%%%%%%%%%%%%%%%%%%%%%%%%

\subsection{Projections and semiclassical limit}
\

Let $\fUpRTT, \fUmRTT, \fUzRTT$ (resp.\ $\UpRTT, \UmRTT, \UzRTT$) be the $\bA$-subalgebras (resp.\ $\bK$-subalgebras) 
of $\URTT$ generated by $\{\te^{(r)}_{ji}\}_{j<i}^{r\in \BZ}$, $\{\tf^{(r)}_{ij}\}_{j<i}^{r\in \BZ}$,  
$\{\tg^{(d)}_i,\tg^\pm_i\}_{1\leq i\leq N}^{d\ne 0}$. 
We note that $\Upsilon_q(\fUpDrgl)=\fUpRTT$ and $\Upsilon_q(\fUmDrgl)=\fUmRTT$. 
Consider projections 
\begin{equation}\label{eq:proj}
\begin{split}
  & \pi^>\colon \URTT \twoheadrightarrow \UpRTT \quad \mathrm{with} \quad 
    \Ker(\pi^>)=(\tf^{(r)}_{ij}, \tg^{(d)}_i, \tg^\pm_i-1)_{j<i}^{r\in \BZ,d\ne 0}, \\
  & \pi^<\colon \URTT \twoheadrightarrow \UmRTT \quad \mathrm{with} \quad  
    \Ker(\pi^<)=(\te^{(r)}_{ji}, \tg^{(d)}_i, \tg^\pm_i-1)_{j<i}^{r\in \BZ,d\ne 0}, \\
  & \pi^0\colon \URTT \twoheadrightarrow \UzRTT  \quad \mathrm{with} \quad  
    \Ker(\pi^0)=(\tf^{(r)}_{ij}, \te^{(r)}_{ji})_{j<i}^{r\in \BZ}.
\end{split}
\end{equation}
We note that the maps~\eqref{eq:proj} are linear maps and are not compatible with products.

As $R(z,w)|_{q=1}=(z-w)\Id$, the $q=1$ specialization $\fURTT|_{q=1}$ is a superpolynomial algebra in 
$\{t^{(r)}_{ij}, s^{(-r)}_{ij}\}_{i,j}^{r\geq 0}$ with $t^{(0)}_{ii}s^{(0)}_{ii}=1$, or equivalently  
in $\{\te^{(r)}_{ji}, \tf^{(r)}_{ij}, \tg^{(d)}_{i}, \tg^\pm_i\}_{j<i}^{r\in \BZ,d\ne 0}$ with $\tg^+_i\tg^-_i=1$. 
Hence~\eqref{eq:proj} gives rise to superalgebra homomorphisms 
\begin{equation}\label{eq:projection}
\begin{split}
  & \pi^>\colon \fURTT|_{q=1} \twoheadrightarrow \fUpRTT|_{q=1} \quad \mathrm{with} \quad 
    \Ker(\pi^>)=(\tf^{(r)}_{ij}, \tg^{(d)}_i, \tg^\pm_i-1)_{j<i}^{r\in \BZ,d\ne 0}, \\
  & \pi^<\colon \fURTT|_{q=1} \twoheadrightarrow \fUmRTT|_{q=1} \quad \mathrm{with} \quad  
    \Ker(\pi^<)=(\te^{(r)}_{ji}, \tg^{(d)}_i, \tg^\pm_i-1)_{j<i}^{r\in \BZ,d\ne 0}, \\
  & \pi^0\colon \fURTT|_{q=1} \twoheadrightarrow \fUzRTT|_{q=1}  \quad \mathrm{with} \quad  
    \Ker(\pi^0)=(\tf^{(r)}_{ij}, \te^{(r)}_{ji})_{j<i}^{r\in \BZ}.
\end{split}
\end{equation}

We also consider a subalgebra $U_{\mu^+,\mu^-}^{\RTT,0}(L\ffgl)\simeq U_{0,0}^{\RTT,0}(L\ffgl)$ of 
$U^{\RTT}_{\mu^+,\mu^-}(L\ffgl)$ and a similar projection 
  $\pi^0\colon U^{\RTT}_{\mu^+,\mu^-}(L\ffgl) \twoheadrightarrow  U_{\mu^+,\mu^-}^{\RTT,0}(L\ffgl)$, 
whose $q=1$ limit is a superalgebra homomorphism.

   %%%%%%%%%%%%%%%%%%%%%%%%%%%%%%%%%%%%%%%%%%%%%%%%%%%%%%%%%%%
   %%%%%%%%%%%%%%%%%%%%%%%%%%%%%%%%%%%%%%%%%%%%%%%%%%%%%%%%%%%

\subsection{Linear independence}
\

Consider the projection 
 $\pi=\pi^< \otimes \pi^0 \otimes \pi^> \colon   
  \fU_{0,0}^{\RTT}(L\ffgl) \otimes \fU_{\mu^+,\mu^-}^{\RTT}(L\ffgl) \otimes \fU_{0,0}^{\RTT}(L\ffgl) \to  
  \fU_{0,0}^{\RTT,<}(L\ffgl) \otimes \fU_{\mu^+,\mu^-}^{\RTT,0}(L\ffgl) \otimes \fU_{0,0}^{\RTT,>}(L\ffgl)$, 
and set $\hvarpi_{\mu^+,\mu^-}=\pi\circ \varpi_{\mu^+,\mu^-}$ with $\varpi_{\mu^+,\mu^-}$ of~\eqref{eq:triple-product}. 
Since the specialization $\pi|_{q=1}$ is a superalgebra homomorphism, so is ${\hvarpi_{\mu^+,\mu^-}}|_{q=1}$.

\begin{proposition}\label{prop:proj triple}
Under ${\hvarpi_{\mu^+,\mu^-}}|_{q=1}$, the generators are mapped as follows:
\begin{equation*}%\label{eq:separation}
  \tf^{(r)}_{ij} \mapsto \tf^{(r)}_{ij} \otimes 1 \otimes 1, \ \ 
  \te^{(r)}_{ji} \mapsto 1 \otimes 1 \otimes \te^{(r)}_{ji}, \ \ 
  \tg^{(d)}_{i} \mapsto 1\otimes \tg^{(d)}_{i}\otimes 1, \ \
  (\tg^{\epsilon}_{i})^{\pm 1} \mapsto 1\otimes (\tg^{\epsilon}_{i})^{\pm 1} \otimes 1,
\end{equation*}
for all $j<i$, $r\in \BZ$, $d\ne 0$, and $\epsilon\in \{\pm\}$.
\end{proposition}

\begin{proof}
We start with the iterated shifted RTT coproduct~\eqref{eq:triple-product}. We have $\varpi_{\mu^+,\mu^-}(T) = T_1T_2T_3$, 
where $T_1, T_3$ are defined with zero shift and $T_2$ is defined with the shift $\mu^+$. We can write it as
\begin{equation*}
     \varpi_{\mu^+,\mu^-}(\tF^+\tG^+\tE^+)= \tF^+_1\tG^+_1\tE^+_1 \tF^+_2\tG^+_2\tE^+_2 \tF^+_3\tG^+_3\tE^+_3.
\end{equation*}
Similarly, we have $\varpi_{\mu^+,\mu^-}(S) = S_1S_2S_3$, where $S_1, S_3$ are defined with zero shift and $S_2$ is defined 
with the shift $\mu^-$. According to~\eqref{eq:proj}, the action of $\pi$ on the Gaussian matrices is given by
\begin{equation*}
\begin{split}
  \tG^\pm_1,\tE^\pm_1,\tF^\pm_2,\tE^\pm_2,\tF^\pm_3,\tG^\pm_3 \mapsto \Id, \quad
  \tF^\pm_1 \mapsto \tF^\pm_1, \quad \tG^\pm_2 \mapsto \tG^\pm_2, \quad \tE^\pm_3 \mapsto \tE^\pm_3.
\end{split}
\end{equation*}
Hence, we obtain 
\begin{equation*}
  {\hvarpi_{\mu^+,\mu^-}}|_{q=1}(\tF^\pm) \cdot {\hvarpi_{\mu^+,\mu^-}}|_{q=1}(\tG^\pm) \cdot {\hvarpi_{\mu^+,\mu^-}}|_{q=1}(\tE^\pm)
  = \tF^\pm_1\tG^\pm_2\tE^\pm_3.
\end{equation*}
The uniqueness of the Gauss decomposition implies that 
\begin{equation*}
  {\hvarpi_{\mu^+,\mu^-}}|_{q=1}(\tF^\pm) = \tF^\pm_1, \qquad 
  {\hvarpi_{\mu^+,\mu^-}}|_{q=1}(\tG^\pm) = \tG^\pm_2, \qquad 
  {\hvarpi_{\mu^+,\mu^-}}|_{q=1}(\tE^\pm) = \tE^\pm_3.
\end{equation*}
This completes the proof.
\end{proof}

Let $\hUpsilon_{\mu^+,\mu^-}=\pi\circ \tUpsilon_{\mu^+,\mu^-}=\hvarpi_{\mu^+,\mu^-}\circ \tUpsilon_{\mu^+,\mu^-}$, and consider 
its $q=1$ specialization
\[
  \hUpsilon_{\mu^+,\mu^-}|_{q=1} \colon\  \fU_{\mu^+,\mu^-}(L\ffgl)|_{q=1} \to 
  \fU_{0,0}^{\RTT,<}(L\ffgl)|_{q=1} \otimes \fU_{\mu^+,\mu^-}^{\RTT,0}(L\ffgl)|_{q=1} \otimes \fU_{0,0}^{\RTT,>}(L\ffgl)|_{q=1}.
\]
It is a superalgebra homomorphism, which maps the generators as follows:
\[
  f^{(r)}_{ij} \mapsto (-1)^{\sharp} \tf^{(r)}_{ij} \otimes 1 \otimes 1, \ \ 
  e^{(r)}_{ji} \mapsto (-1)^{\sharp} 1 \otimes 1 \otimes \te^{(r)}_{ji}, \ \ 
  K^{\pm}_{i,\pm d} \mapsto 1\otimes \tg^{(\pm d)}_i\otimes 1, \ \ 
  (K^{\epsilon}_{i,0})^{\pm 1} \mapsto 1\otimes (\tg^{\epsilon}_i)^{\pm 1} \otimes 1,
\]
for all $j<i$, $r\in \BZ$, $d>0$, $\epsilon\in \{\pm\}$, and some irrelevant $\sharp\in \BZ$, 
due to~\eqref{eq:root matching} and Proposition~\ref{prop:proj triple}.

Thus $\hUpsilon_{\mu^+,\mu^-}|_{q=1}$ is an isomorphism, implying the $\BC$ linear independence of 
$\tUpsilon_{\mu^+,\mu^-}|_{q=1}(f_{h'} K_{\bullet} e_{h})$. The latter completes the proof 
of Theorem~\ref{thm:super-FPT} as mentioned in the very end of Subsection~\ref{ssec:separation variables}.

   %%%%%%%%%%%%%%%%%%%%%%%%%%%%%%%%%%%%%%%%%%%%%%%%%%%%%%%%%%%%%%%%%%%%%%%%%%%%%%%%%%%%%%%%%%%%%
   %%%%%%%%%%%%%%%%%%%%%%%%%%%%%%%%%%%%%% Appendix %%%%%%%%%%%%%%%%%%%%%%%%%%%%%%%%%%%%%%%%%%%%%
   %%%%%%%%%%%%%%%%%%%%%%%%%%%%%%%%%%%%%%%%%%%%%%%%%%%%%%%%%%%%%%%%%%%%%%%%%%%%%%%%%%%%%%%%%%%%%

\appendix

\section{Explicit formulas for coproduct}\label{app:coproduct-explicit}

This Appendix is devoted to technical calculations in the algebra $\URTT$, cf.~\cite[Appendix~G]{FT2019}, 
and concludes with the derivation of explicit formulas for coproduct on the shifted RTT algebras.

   %%%%%%%%%%%%%%%%%%%%%%%%%%%%%%%%%%%%%%%%%%%%%%%%%%%%%%%%%%%%%%%%%%%%%%%%%%%%%%%%%%%%%%%%
   %%%%%%%%%%%%%%%%%%%%%%%%%% Relations between Gauss generators %%%%%%%%%%%%%%%%%%%%%%%%%%
   %%%%%%%%%%%%%%%%%%%%%%%%%%%%%%%%%%%%%%%%%%%%%%%%%%%%%%%%%%%%%%%%%%%%%%%%%%%%%%%%%%%%%%%%

\subsection{Identities on Gauss generators}\label{ssec:gauss-series}
\

We recall the parity sequence $\us$, the notations~\eqref{eq:sign-notations}, and the Gauss 
decomposition~\eqref{eq:Gauss decomposition}. For any Laurent series $p(z)$, we shall use $[z^{r}]p(z)$ 
to denote its $z^r$-coefficient. We also consider
\begin{equation}\label{eq:inverse matrices}
\begin{split}
  & B^+ := [z^0](\tE^+(z))^{-1} = ([z^0]\tE^+(z))^{-1} = \sum_{i\leq j} \epsilon_{ij}B^{+}_{ij} \otimes E_{ij}, \\ 
  & B^- := [z^0](\tF^-(z))^{-1} = ([z^0]\tF^-(z))^{-1} = \sum_{i\geq j} \epsilon_{ij}B^{-}_{ij} \otimes E_{ij}, 
\end{split}
\end{equation}
with $B^\pm_{ii} = 1$, while we also set $B^+_{ij} =B^-_{ji} = 0$ for $i > j$. These matrix inverses shall play 
a crucial role in simplifying the derivation of the RTT coproduct of some Gauss generators below.  
For clearer exposition we shall often omit the $z$-dependence when it is clear from the context.

In the calculations below, we shall often use the matrix component equalities for the defining relations 
$(TT), (TS), (ST), (SS)$ of $\URTT$. As an example, comparing the $E_{\alpha \gamma}\otimes E_{\beta \delta}$ 
components in both sides of $(TT)$ shows that the matrix relation $(TT)$ is equivalent to 
\begin{equation}\label{eq:RTT-explicit} 
\begin{split}
  & \sum_{1\leq \mu,\nu\leq N} \epsilon_{\mu \gamma} \epsilon_{\nu \delta} \epsilon_{\alpha \gamma \mu} \epsilon_{\beta \delta \nu}
    (-1)^{p_{\alpha \gamma} p_{\nu \delta}} \, R_{\alpha \mu, \beta \nu}(z,w) t_{\mu \gamma}(z) t_{\nu \delta}(w) \\ 
  & = \sum_{1\leq \mu, \nu\leq N} \epsilon_{\alpha \mu} \epsilon_{\beta \nu} (-1)^{p_{\beta \nu}p_{\mu \gamma}} \, 
    t_{\beta \nu}(w) t_{\alpha \mu}(z) R_{\mu \gamma, \nu \delta}(z,w)  
    \qquad \text{for all} \ \ 1\leq \alpha,\beta,\gamma,\delta \leq N.
\end{split}
\end{equation}

We start with the following result:

\begin{lemma}\label{lem:cartan-ef}
For any $1\leq j<i\leq N$ and $1\leq a,b \leq N$, the following identities hold: 

(1) $\tg_{a}^{\epsilon}\tg_{b}^{\epsilon'} =\tg_{b}^{\epsilon'}\tg_{a}^{\epsilon}$ for any $\epsilon,\epsilon'\in\{+,-\}$;

(2) $\tg_{a}^{\pm}\te_{ji}^{(0)} = q_{a}^{\pm\delta_{ai}\mp\delta_{aj}} \te_{ji}^{(0)}\tg_{a}^{\pm}$;

(3) $\tg_{a}^{\pm}\tf_{ij}^{(0)} = q_{a}^{\mp\delta_{ai}\pm\delta_{aj}} \tf_{ij}^{(0)}\tg_{a}^{\pm}$; 

(4) $\tg_{a}^{\pm}\te_{ji}^{(-1)} =q_{a}^{\pm\delta_{ai}\mp\delta_{aj}} \te_{ji}^{(-1)}\tg_{a}^{\pm}$;

(5) $\tg_{a}^{\pm}\tf_{ij}^{(1)} =q_{a}^{\mp\delta_{ai}\pm\delta_{aj}} \tf_{ij}^{(1)}\tg_{a}^{\pm}$;

(6) $\tg_{a}^{\epsilon}\tg_{b}^{(\pm1)} =\tg_{b}^{(\pm1)}\tg_{a}^{\epsilon}$ for $\epsilon\in\{+,-\}$.
\end{lemma}

It will be convenient to define $\eta_a(j,i)=\delta_{ai}-\delta_{aj}$.

\begin{proof}
The general strategy is to compare the $z^1w^\#$-coefficients in the matrix components $E_{aa}\otimes E_{\beta\delta}$ 
on both sides of the defining relations $(TT)$ or $(TS)$ for specific $\#$. By considering $(TT)$ or $(TS)$ relation, 
the only contribution of $z^1$ comes from the $R$-matrix because $T(z)$ contains only non-positive power of $z$. 
In order to pick $z^1$ in the LHS of $(TT)$ and $(TS)$, we must consider $[z^1]R_{a \mu, \beta \nu} \cdot [z^0]t_{\mu a}$. 
Note that $R_{a \mu, \beta \nu}(z,w)$ contains $z^1$ only if either 1) $\mu=a$ and $\nu=\beta$, or 2) $\nu = a < \beta = \mu$. 
However, the latter case will not contribute as then $[z^0]t_{\mu a} = 0$, while in the former case we have 
$[z^1]R_{a a, \beta \beta} = q_a^{\delta_{a\beta}}$. Likewise, to pick $z^1$ in the RHS, we must consider 
$[z^0]t_{a \mu} \cdot [z^1]R_{\mu a, \nu \delta}$.  
Note that $R_{\mu a, \nu \delta}$ contains $z^1$ only if either 1) $\mu=a$ and $\nu=\delta$, or 2) $\mu =\delta < a = \nu$. 
However, the latter case will not contribute as then $[z^0]t_{a \mu} = 0$, while in the former case we have 
$[z^1]R_{a a, \delta \delta}=q_a^{\delta_{a\delta}}$. 
Similarly, we shall also compare the $z^0w^\#$-coefficients in the matrix components $E_{aa}\otimes E_{\beta\delta}$ on both 
sides of $(ST)$ or $(SS)$ defining relations, for specific $\#$. As $S(z)$ contains only non-negative power of $z$, in order 
to pick $z^0w^\#$ in the LHS of $(ST)$ and $(SS)$, we must consider $[w^1]R_{a \mu, \beta \nu} \cdot [z^0]s_{\mu a}$. 
Note that $R_{a \mu, \beta \nu}(z,w)$ contains $w^1$ only if either 1) $\mu=a$ and $\nu=\beta$, or 2) $\nu = a > \beta = \mu$. 
However, the latter case will not contribute as then $[z^0]s_{\mu a} = 0$, while in the former case we have 
$[w^1]R_{a a, \beta \beta} = -q_a^{-\delta_{a\beta}}$. Likewise, to pick $z^0w^\#$ in the RHS, we must consider 
$[z^0]s_{a \mu} \cdot [w^1]R_{\mu a, \nu \delta}$.  
Note that $R_{\mu a, \nu \delta}$ contains $w^1$ only if either 1) $\mu=a$ and $\nu=\delta$, or 2) $\mu =\delta > a = \nu$. 
However, the latter case will not contribute as then $[z^0]s_{a \mu} = 0$, while in the former case we have 
$[z^1]R_{a a, \delta \delta}=-q_a^{-\delta_{a\delta}}$.

For part (1), comparing $z^1w^0$-coefficients in matrix components $E_{aa}\otimes E_{bb}$ on both sides of $(TT)$ gives us 
$q_a^{\delta_{ab}} \tg^+_a \tg^+_b = \tg^+_b \tg^+_a q_a^{\delta_{ab}}$. Similarly, comparing $z^0w^1$-coefficients in 
matrix components $E_{aa}\otimes E_{bb}$ on both sides of $(SS)$ gives us 
$-q_a^{-\delta_{ab}} \tg^-_a \tg^-_b = -\tg^-_b \tg^-_a q_a^{-\delta_{ab}}$. 
Finally, comparing $z^1w^0$-coefficients in matrix components $E_{aa}\otimes E_{bb}$ on both sides of $(TS)$ 
gives us $q_a^{\delta_{ab}} \tg^+_a \tg^-_b = \tg^-_b \tg^+_a q_a^{\delta_{ab}}$.

For part (2), we start with the comparison of $z^1w^0$-coefficients in matrix components $E_{aa}\otimes E_{ji}$ on both sides 
of $(TT)$. This implies 
  $\epsilon_{ji}q_a^{\delta_{aj}}\tg_a^+ \tg_j^+ \te_{ji}^{(0)} 
   = \epsilon_{ji}\tg_j^+ \te_{ji}^{(0)} \tg_a^+ q_a^{\delta_{ai}}$,
and the ``$+$''-case of (2) follows from~(1). 
Likewise, comparing $z^0w^1$-coefficients in matrix components $E_{aa}\otimes E_{ji}$ on both sides of $(ST)$, we get 
  $-\epsilon_{ji}q_a^{-\delta_{aj}}\tg_a^- \tg_j^+ \te_{ji}^{(0)} 
   = -\epsilon_{ji}\tg_j^+ \te_{ji}^{(0)} \tg_a^- q_a^{-\delta_{ai}}$, 
establishing the ``$-$''-case of (2).

For part (3), we start with the comparison of $z^1w^0$-coefficients in matrix components $E_{aa}\otimes E_{ij}$ on both sides 
of $(TS)$. This implies 
  $\epsilon_{ij} q_a^{\delta_{ai}} \tg^+_a \tf^{(0)}_{ij} \tg^-_j 
   = \epsilon_{ij} \tf^{(0)}_{ij} \tg^-_j \tg^+_a q_a^{\delta_{aj}}$,
and the ``$+$''-case of (3) follows from~(1). 
Similarly, comparing $z^0w^1$-coefficients in matrix components $E_{aa}\otimes E_{ij}$ on both sides of $(SS)$, we get 
  $-\epsilon_{ij} q_a^{-\delta_{ai}} \tg^-_a \tf^{(0)}_{ij} \tg^-_j 
   = -\epsilon_{ij} \tf^{(0)}_{ij} \tg^-_j \tg^-_a q_a^{-\delta_{aj}}$,
establishing the ``$-$''-case of (3).

For (4), we first note that 
\[
  [w]s_{ji}(w) = \tg_j^- \te_{ji}^{(-1)} + \sum_{j'<j} \tf_{jj'}^{(0)} \tg_{j'}^- \te_{j'i}^{(-1)}.
\]
Comparing $z^1w^1$-coefficients in matrix components $E_{aa}\otimes E_{ji}$ on both sides of $(TS)$, we obtain
\begin{equation*}
  \epsilon_{ji} q_a^{\delta_{aj}}\;\tg_a^{+} \left(\tg_j^{-} \te_{ji}^{(-1)} 
    + \sum_{j'<j} \tf_{jj'}^{(0)} \tg_{j'}^{-} \te_{j'i}^{(-1)}\right) = 
  \left(\tg_j^{-} \te_{ji}^{(-1)} 
    + \sum_{j'<j} \tf_{jj'}^{(0)} \tg_{j'}^{-} \te_{j'i}^{(-1)}\right) \tg_a^{+} \;\epsilon_{ji} q_a^{\delta_{ai}}.
\end{equation*}
Using (1), (3), and the equality $q_a^{\eta_a(j,i)} q_a^{\eta_a(j',j)} = q_a^{\eta_a(j',i)}$, the above reduces to 
\begin{equation*}
  \tg_j^{-} \left(\tg_a^{+} \te_{ji}^{(-1)} - q_a^{\eta_a(j,i)} \te_{ji}^{(-1)} \tg_a^{+} \right) 
  + \sum_{j'<j} q_a^{-\eta_a(j',j)} \tf_{jj'}^{(0)} \tg_{j'}^{-} 
    \left( \tg_a^{+} \te_{j'i}^{(-1)} - q_a^{\eta_a(j',i)} \te_{j'i}^{(-1)} \tg_a^{+}\right) = 0.
\end{equation*}
Hence, the ``$+$''-case of (4) follows by a simple induction on $j$. Similarly, comparing $z^0w^2$-coefficients in 
matrix components $E_{aa}\otimes E_{ji}$ on both sides of $(SS)$ gives a similar equation with $\tg_a^+$ replaced 
by $\tg_a^-$ (with an overall minus sign and $q_a$ replaced by $q_a^{-1}$), thus establishing the ``$-$''-case of~(4).

Likewise, to prove (5), we consider $z^1w^{-1}$-coefficients in matrix components $E_{aa}\otimes E_{ij}$ on both sides 
of $(TT)$ which together with 
  $[w^{-1}]t_{ij}(w) = \tf_{ij}^{(1)} \tg_j^+   + \sum_{j'<j} \tf_{ij'}^{(1)} \tg_{j'}^+ \te_{j'j}^{(0)}$ 
gives
\begin{equation*}
  \epsilon_{ij} q_a^{\delta_{ai}}\, \tg_a^{+} \left(\tf_{ij}^{(1)} \tg_j^+ 
    + \sum_{j'<j} \tf_{ij'}^{(1)} \tg_{j'}^+ \te_{j'j}^{(0)}\right) 
  = \left(\tf_{ij}^{(1)} \tg_j^+ 
    + \sum_{j'<j} \tf_{ij'}^{(1)} \tg_{j'}^+ \te_{j'j}^{(0)}\right) \tg_a^{+} \, \epsilon_{ij} q_a^{\delta_{aj}}.
\end{equation*}
Using parts (1)--(2) and the equality $q_a^{\eta_a(i,j)} q_a^{\eta_a(j,j')} = q_a^{\eta_a(i,j')}$, the above reduces to
\begin{align*}
  (\tg_a^{+}\tf_{ij}^{(1)} - q_a^{\eta_a(i,j)}\tf_{ij}^{(1)}\tg_a^{+})\tg_j^{+} + 
  \sum_{j'<j} (\tg_a^{+}\tf_{ij'}^{(1)}- q_a^{\eta_a(i,j')}\tf_{ij'}^{(1)}\tg_a^{+})\tg_{j'}^+ \te_{j'j}^{(0)} = 0.
\end{align*}
Hence, the ``$+$''-case of (5) follows by a simple induction on $j$. Similarly, comparing $z^0w^0$-coefficients in 
matrix components $E_{aa}\otimes E_{ij}$ on both sides of $(ST)$ gives a similar equation with $\tg_a^+$ replaced by 
$\tg_a^-$ (with an overall minus sign and $q_a$ replaced by $q_a^{-1}$), thus establishing the ``$-$''-case of~(5).

To prove (6) for the case of $\tg^{(1)}_b$, we consider $z^1w^{-1}$-coefficients in matrix components $E_{aa}\otimes E_{bb}$ 
on both sides of $(TT)$, which gives
\begin{align*}
  q_a^{\delta_{ab}} \tg^+_a \big(\tg^{(1)}_b+\sum_{k<b} \tf^{(1)}_{bk} \tg^+_k \te^{(0)}_{kb}\big) 
  = \big(\tg^{(1)}_b+\sum_{k<b} \tf^{(1)}_{bk} \tg^+_k \te^{(0)}_{kb}\big) \tg^+_a q_a^{\delta_{ab}}.
\end{align*}
Using parts (1), (2), and (5) to move $\tg^+_a$ to the right-most of the sum in the LHS, we obtain 
$\tg^+_a \tg^{(1)}_b = \tg^{(1)}_b \tg^+_a$. Similarly, comparing $z^0w^0$-coefficients in matrix components 
$E_{aa}\otimes E_{bb}$ on both sides of $(ST)$ gives us $\tg^-_a \tg^{(1)}_b = \tg^{(1)}_b \tg^-_a$. 
To treat the case of $\tg^{(-1)}_b$, we consider $z^1w^{1}$-coefficients in matrix components $E_{aa}\otimes E_{bb}$ 
on both sides of $(TS)$, yielding 
\begin{align*}
  q_a^{\delta_{ab}} \tg^+_a \big(\tg^{(-1)}_b+\sum_{k<b} \tf^{(0)}_{bk} \tg^-_k \te^{(-1)}_{kb}\big) 
  = \big(\tg^{(-1)}_b+\sum_{k<b} \tf^{(0)}_{bk} \tg^-_k \te^{(-1)}_{kb}\big) \tg^+_a q_a^{\delta_{ab}}.
\end{align*}
Using parts (1), (3), and (4), it gives $\tg^+_a \tg^{(-1)}_b = \tg^{(-1)}_b \tg^+_a$. Similarly, comparing 
$z^0w^2$-coefficients in matrix components $E_{aa}\otimes E_{bb}$ on both sides of $(SS)$ gives us 
$\tg^-_a \tg^{(-1)}_b = \tg^{(-1)}_b \tg^-_a$. 
\end{proof}

We also have the following important commutation relations between different Gauss generators:

\begin{lemma}\label{lem:ef commutativity}
For any $1 \leq l<k<j<i \leq N$, the following identities hold:

(1) $[\te_{lk}^{(0)}, \te_{ji}^{(0)}] = 0$ and $[\tf_{ij}^{(0)},\tf_{kl}^{(0)}] = 0$;

(2) $[\te_{ji}^{(0)},\tf_{kl}^{(0)}] = 0$ and $[\te_{lk}^{(0)},\tf_{ij}^{(0)}] = 0$;

(3) $[\te^{(0)}_{ji}, \tf^{(0)}_{ij}] = (q_i-q_i^{-1})(\tg^-_i(\tg^-_j)^{-1} - \tg^+_i(\tg^+_j)^{-1})$;

(4) $[ \tf^{(1)}_{N1}, \te^{(-1)}_{1N}] = (q_1-q_1^{-1})(\tg^+_N(\tg^+_1)^{-1} - \tg^-_N(\tg^-_1)^{-1})$.
\end{lemma}

\begin{proof}
To prove the first equality in (1), let us compare $z^1w^0$-coefficients in the matrix components $E_{lk}\otimes E_{ji}$ 
on both sides of $(TT)$. Arguing as in the beginning of the proof of Lemma~\ref{lem:cartan-ef}, while utilizing the given 
order of indices, we obtain 
  $(-1)^{p_{ij} p_{kl}}\tg^{+}_l \te_{lk}^{(0)} \tg^{+}_{j}\te_{ji}^{(0)} = \tg^{+}_{j}\te_{ji}^{(0)} \tg^{+}_{l}\te_{lk}^{(0)}$. 
This implies $[\te_{lk}^{(0)}, \te_{ji}^{(0)}] = 0$, due to Lemma~\ref{lem:cartan-ef}(1,2).

To prove the second equality in (1), we compare $z^0w^1$-coefficients in the matrix components $E_{ij}\otimes E_{kl}$ on both 
sides of $(SS)$. The contribution of $w^1$ must come from the $R$-matrix because $S(z)$ contains only non-negative power of $z$. 
In order to pick $w^1$ in the LHS of $(SS)$, we must consider $[w^1]R_{i \mu, k \nu} \cdot [z^0]s_{\mu j} \cdot [w^0]s_{\nu l}$ 
which is nonzero only if $\mu=i,\nu=k$. Likewise, on the RHS of $(SS)$ we have 
$[z^0]s_{k\nu} \cdot [w^0]s_{i\mu} \cdot [w^1]R_{\mu j,\nu l}$, which is nonzero only if $\mu=j, \nu=l$. We thus obtain 
$(-1)^{p_{lk}p_{ji}} \tf_{ij}^{(0)}\tg_j^{-} \tf_{kl}^{(0)} \tg_l^- = \tf_{kl}^{(0)} \tg_l^- \tf_{ij}^{(0)}\tg_j^{-}$, 
which implies $[\tf_{ij}^{(0)},\tf_{kl}^{(0)}] = 0$ due to Lemma~\ref{lem:cartan-ef}(1,3).

To prove the first equality of (2), let us compare $z^1w^0$-coefficients in the matrix components $E_{ji}\otimes E_{kl}$ on 
both sides of $(TS)$. The LHS contains $[z^1]R_{j \mu, k \nu} \cdot [z^0]t_{\mu i} \cdot [w^0]s_{\nu l}$, which is nonzero only 
if $\mu = j, \nu = k$ because $[z^1]R_{j k, k j} = 0$. The RHS contains 
$[w^0]s_{k \nu} \cdot [z^0]t_{j \mu} \cdot [z^1]R_{\mu i, \nu l}$, which is nonzero only if $\mu = i, \nu = l$ because 
$[w^0]s_{k i} = 0$. Thus, we obtain 
  $(-1)^{p_{j i} p_{k l}} \, \tg^+_j\te^{(0)}_{j i} \tf_{k l}^{(0)}\tg^-_l = \tf_{k l}^{(0)}\tg^-_l \tg^+_j\te^{(0)}_{j i}$. 
This implies $[\te_{ji}^{(0)},\tf_{kl}^{(0)}] = 0$ due to parts (1)--(3) of Lemma~\ref{lem:cartan-ef}.

To prove the second equality of (2), let us compare $z^1w^0$-coefficients in the matrix components $E_{lk}\otimes E_{ij}$ on 
both sides of $(TS)$. The LHS contains $[z^1]R_{l \mu, i \nu} \cdot [z^0]t_{\mu k} \cdot [w^0]s_{\nu j}$, which is nonzero 
only if $\mu = l, \nu = i$ because $[z^0]t_{i k} = 0$. The RHS contains 
$[w^0]s_{i \nu} \cdot [z^0]t_{l \mu} \cdot [z^1]R_{\mu k, \nu j}$, which is nonzero only if $\mu = k, \nu = j$ because 
$[z^1]R_{j k, k j}= 0$. Thus, we obtain 
  $(-1)^{p_{l k} p_{i j}} \, \tg^+_l\te^{(0)}_{lk} \tf_{ij}^{(0)}\tg^-_j = \tf_{ij}^{(0)}\tg^-_j \tg^+_l\te^{(0)}_{lk}$. 
This implies $[\te_{lk}^{(0)},\tf_{ij}^{(0)}] = 0$ due to to parts (1)--(3) of Lemma~\ref{lem:cartan-ef}.

To prove (3), let us compare $z^1w^0$-coefficients in the matrix components $E_{ji}\otimes E_{ij}$ on
both sides of $(TS)$. This gives us
\begin{equation*}
    \tg^{+}_j\te^{(0)}_{ji} \tf^{(0)}_{ij}\tg^{-}_{j} + (q_i-q_i^{-1})\tg^+_i\tg^-_{_j} 
    = \ep_{ji}\ep_{ij}\tf^{(0)}_{ij}\tg^{-}_{j} \tg^{+}_j\te^{(0)}_{ji} + \tg^-_i\tg^+_j(q_i-q_i^{-1}).
\end{equation*}
Pulling all $\tg^\pm_j$-terms to the right using Lemma~\ref{lem:cartan-ef} verifies (3).

To prove (4), let us compare $z^0w^1$-coefficients in the matrix components $E_{N1}\otimes E_{1N}$ on
both sides of $(TS)$. As $t^{(0)}_{N1} = s^{(0)}_{1N} = 0$, this gives us
\begin{equation*}
    t^{(1)}_{N 1} s^{(-1)}_{1 N} + (q_1-q_1^{-1}) t^{(0)}_{1 1} s^{(0)}_{N N}
    = \epsilon_{N 1} \epsilon_{1 N} \, s^{(-1)}_{1 N} t^{(1)}_{N 1} + s^{(0)}_{1 1} t^{(0)}_{N N} (q_1-q_1^{-1}),
\end{equation*}
or equivalently 
\begin{equation*}
    \tf^{(1)}_{N 1}\tg^{+}_{1} \tg^{-}_1 \te^{(-1)}_{1 N} + (q_1-q_1^{-1}) \tg^{+}_{1} \tg^{-}_{N}
    = \epsilon_{NN1} \, \tg^{-}_1 \te^{(-1)}_{1 N} \tf^{(1)}_{N 1}\tg^{+}_{1} + \tg^{-}_{1} \tg^{+}_{N} (q_1-q_1^{-1}).
\end{equation*}
Pulling all $\tg^\pm_1$-terms to the right using Lemma~\ref{lem:cartan-ef} verifies (4).
\end{proof}

We next record recursive formulas for the Gauss modes $e_{ji}^{(0)},e_{ji}^{(-1)},f_{ij}^{(0)},f_{ij}^{(1)}$ with 
$1\leq j<i\leq N$:

\begin{lemma}\label{lem:iterative ef}
For any $1\leq j<k<i\leq N$, the following identities hold:

(1) 
$\te_{ji}^{(0)} = \frac{\epsilon_{jik}}{q_k-q_k^{-1}} [\te_{ki}^{(0)},\te_{jk}^{(0)}]_{q_k^{-1}} 
 = (1-q_k^2)^{-1} [\te_{jk}^{(0)},\te_{ki}^{(0)}]_{q_k}$;

(2) 
$\tf_{ij}^{(0)} = \frac{-\epsilon_{ijk}}{q_k-q_k^{-1}} [\tf_{kj}^{(0)},\tf_{ik}^{(0)}]_{q_k} 
 = (1-q_k^{-2})^{-1} [\tf_{ik}^{(0)},\tf_{kj}^{(0)}]_{q_k^{-1}}$;

(3) 
$\te_{ji}^{(-1)} = \frac{\epsilon_{jik}}{q_k-q_k^{-1}} [\te_{ki}^{(0)},\te_{jk}^{(-1)}]_{q_k^{-1}} 
 = (1-q_k^2)^{-1} [\te_{jk}^{(-1)},\te_{ki}^{(0)}]_{q_k}$;

(4) 
$\tf_{ij}^{(1)} = \frac{-\epsilon_{ijk}}{q_k-q_k^{-1}} [\tf_{kj}^{(1)},\tf_{ik}^{(0)}]_{q_k} 
= (1-q_k^{-2})^{-1} [\tf_{ik}^{(0)},\tf_{kj}^{(1)}]_{q_k^{-1}}$.
\end{lemma}

We note that the middle equalities above are all tautological.

\begin{proof}
For (1), we compare $z^1w^0$-coefficients in matrix components $E_{jk}\otimes E_{ki}$ 
on both sides of~$(TT)$ to get 
\[
  \epsilon_{jk}\epsilon_{ki}(-1)^{p_{jk}p_{ki}}\tg_j^+ \te_{jk}^{(0)} \tg_k^+ \te_{ki}^{(0)}
  + \epsilon_{ji}\epsilon_{kij} (-1)^{p_{jk}p_{ji}}(q_k-q_k^{-1}) \tg_k^+ \tg_j^+ \te_{ji}^{(0)}
  =\ep_{jk}\ep_{ki} \tg_k^+ \te_{ki}^{(0)} \tg_j^+ \te_{jk}^{(0)}.
\]
Using Lemma~\ref{lem:cartan-ef} to move both $\tg_j^+, \tg_k^+$ to the rightmost side (canceling them at the end) 
and combining the signs yields part (1).

For (2), we likewise compare $z^0w^1$-coefficients in matrix components $E_{ik}\otimes E_{kj}$ on both sides of $(SS)$ to get  
\[
  - \ep_{ik} \ep_{kj} (-1)^{p_{ik}p_{kj}}\tf_{ik}^{(0)}\tg_k^- \tf_{kj}^{(0)}\tg_j^-
  + \ep_{ij} \ep_{kji}(-1)^{p_{ik}p_{ij}} (q_k-q_k^{-1}) \tg_k^- \tf_{ij}^{(0)}\tg_j^- 
  = -\ep_{kj}\ep_{ik} \tf_{kj}^{(0)}\tg_j^- \tf_{ik}^{(0)}\tg_k^-.
\]
Using Lemma~\ref{lem:cartan-ef} to move both $\tg_j^-, \tg_k^-$ to the rightmost side 
(canceling them at the end) and combining the signs yields part (2).

For (3), we recall 
  $[z]s_{jk}(z)=\tg_j^- \te_{jk}^{(-1)} + \sum_{j'<j} \tf_{jj'}^{(0)} \tg_{j'}^- \te_{j'k}^{(-1)}$.
Comparing $z^1w^1$-coefficients in matrix components $E_{jk}\otimes E_{ki}$ in both sides of $(ST)$, 
we obtain (after combining signs) 
\begin{multline*}
  -\Big( \tg_j^- \te_{jk}^{(-1)} + \sum_{j'<j} \tf_{jj'}^{(0)}\tg_{j'}^- \te_{j'k}^{(-1)} \Big) 
    \tg_k^+ \te_{ki}^{(0)} \\
  =  -\epsilon_{jik} \tg_k^+ \te_{ki}^{(0)} 
    \Big(\tg_j^- \te_{jk}^{(-1)} + \sum_{j'<j} \tf_{jj'}^{(0)}\tg_{j'}^- \te_{j'k}^{(-1)}\Big) 
    + (q_k-q_k^{-1}) \tg_k^+ 
      \Big(\tg_j^- \te_{ji}^{(-1)} + \sum_{j'<j} \tf_{jj'}^{(0)}\tg_{j'}^- \te_{j'i}^{(-1)}\Big).
\end{multline*}
Using Lemma \ref{lem:cartan-ef}, the identity $(-1)^{p_{jj'}p_{ki}} \epsilon_{jik} = \epsilon_{j'ik}$, 
and the equality 
\[
  [\te_{ki}^{(0)},\tf_{jj'}^{(0)}]=0 \qquad \forall\, j'<j<k<i
\]
from Lemma~\ref{lem:ef commutativity}(2), the above identity can be reduced to
\begin{equation*}
  \tg_k^+  
  \Bigg( \tg_j^-\Big(\te_{ji}^{(-1)} - \frac{\epsilon_{jik}}{q_k-q_k^{-1}} [\te_{ki}^{(0)},\te_{jk}^{(-1)}]_{q_k^{-1}} \Big) 
  + \sum_{j'<j} \tf_{jj'}^{(0)} \tg_{j'}^-\Big(\te_{j'i}^{(-1)} 
  - \frac{\epsilon_{j'ik}}{q_k-q_k^{-1}} [\te_{ki}^{(0)},\te_{j'k}^{(-1)}]_{q_k^{-1}} \Big)\Bigg) = 0.
\end{equation*} 
Hence, (3) follows by a simple induction on $j$.

Part (4) is derived similarly by comparing $z^0w^0$-coefficients in matrix components $E_{ik}\otimes E_{kj}$ in both sides 
of $(ST)$. As $[w^{-1}]t_{kj}(w) = \tf_{kj}^{(1)} \tg_j^+ + \sum_{j'<j} \tf_{kj'}^{(1)} \tg_{j'}^+ \te_{j'j}^{(0)}$, we 
obtain (after combining signs)
\begin{multline*}
  -\tf_{ik}^{(0)}\tg_{k}^- \Big( \tf_{kj}^{(1)}\tg_j^+ + \sum_{j'<j} \tf_{kj'}^{(1)}\tg_{j'}^+ \te_{j'j}^{(0)} \Big) 
  + (q_k-q_k^{-1}) \tg_{k}^- \Big( \tf_{ij}^{(1)}\tg_j^+ + \sum_{j'<j} \tf_{ij'}^{(1)}\tg_{j'}^+ \te_{j'j}^{(0)} \Big)\\
  =  -\epsilon_{ijk} \Big( \tf_{kj}^{(1)}\tg_j^+ + \sum_{j'<j} \tf_{kj'}^{(1)}\tg_{j'}^+ \te_{j'j}^{(0)} \Big) 
    \tf_{ik}^{(0)}\tg_{k}^-.
\end{multline*}
Using Lemma \ref{lem:cartan-ef}, the identity $(-1)^{p_{j'j}p_{ik}} \epsilon_{ijk} = \epsilon_{ij'k}$, and the equality 
\[
  [\te_{j'j}^{(0)},\tf_{ik}^{(0)}]=0 \qquad \forall\, j'<j<k<i
\]
from Lemma~\ref{lem:ef commutativity}(2), the above identity can be reduced to
\begin{equation*}  
  \Bigg(\Big(\tf_{ij}^{(1)} + \frac{\epsilon_{ijk}}{q_k-q_k^{-1}} [\tf_{kj}^{(1)},\tf_{ik}^{(0)}]_{q_k} \Big)  \tg_j^+ 
  + \sum_{j'<j} \Big(\tf_{ij'}^{(1)} + \frac{\epsilon_{ij'k}}{q_k-q_k^{-1}} [\tf_{kj'}^{(1)},\tf_{ik}^{(0)}]_{q_k} \Big)
    \tg_{j'}^+\te_{j'j}^{(0)}  \Bigg)\tg_k^- = 0.
\end{equation*} 
Hence, (4) follows by a simple induction on $j$.
\end{proof}

The following ``nested $q$-supercommutator'' formulas follow immediately from Lemma~\ref{lem:iterative ef}:

\begin{corollary}\label{cor:ef-nested}
For any $1\leq j<i\leq N$, we have:
\begin{equation}\label{eq:e0-nested}
\begin{split}
  \te_{ji}^{(0)} =& {\prod}_{k=j+1}^{i-1} (1-q_k^2)^{-1} \cdot 
    [\te_{j,j+1}^{(0)},[\te_{j+1,j+2}^{(0)},\cdots,[\te_{i-2,i-1}^{(0)},\te_{i-1,i}^{(0)}]_{q_{i-1}}\cdots]_{q_{j+2}}]_{q_{j+1}} \\ 
  =& {\prod}_{k=j+1}^{i-1} (1-q_k^2)^{-1} \cdot 
    [[\cdots[\te_{j,j+1}^{(0)},\te_{j+1,j+2}^{(0)}]_{q_{j+1}},\cdots,\te_{i-2,i-1}^{(0)}]_{q_{i-2}},\te_{i-1,i}^{(0)}]_{q_{i-1}},
\end{split}
\end{equation}
\begin{equation}\label{eq:f0-nested}
\begin{split}
  \tf_{ij}^{(0)} =& {\prod}_{k=j+1}^{i-1} (1-q_k^{-2})^{-1} \cdot
     [\tf_{i,i-1}^{(0)},[\tf_{i-1,i-2}^{(0)},\cdots,[\tf_{j+2,j+1}^{(0)},
      \tf_{j+1,j}^{(0)}]_{q_{j+1}^{-1}}\cdots]_{q_{i-2}^{-1}}]_{q_{i-1}^{-1}} \\
  =& {\prod}_{k=j+1}^{i-1} (1-q_k^{-2})^{-1} \cdot 
    [[\cdots[\tf_{i,i-1}^{(0)},\tf_{i-1,i-2}^{(0)}]_{q_{i-1}^{-1}},\cdots,
      \tf_{j+2,j+1}^{(0)}]_{q_{j+2}^{-1}},\tf_{j+1,j}^{(0)}]_{q_{j+1}^{-1}},
\end{split}
\end{equation}
\begin{equation}\label{eq:e-1-nested}
\begin{split}
  \te_{ji}^{(-1)} =& {\prod}_{k=j+1}^{i-1} (1-q_k^2)^{-1} \cdot  
    [\te_{j,j+1}^{(-1)},[\te_{j+1,j+2}^{(0)},\cdots,[\te_{i-2,i-1}^{(0)},\te_{i-1,i}^{(0)}]_{q_{i-1}}\cdots]_{q_{j+2}}]_{q_{j+1}} \\ 
  =& {\prod}_{k=j+1}^{i-1} (1-q_k^2)^{-1} \cdot 
    [[\cdots[\te_{j,j+1}^{(-1)},\te_{j+1,j+2}^{(0)}]_{q_{j+1}},\cdots,\te_{i-2,i-1}^{(0)}]_{q_{i-2}},\te_{i-1,i}^{(0)}]_{q_{i-1}},
\end{split}
\end{equation}
\begin{equation}\label{eq:f1-nested}
\begin{split}
  \tf_{ij}^{(1)} =& {\prod}_{k=j+1}^{i-1} (1-q_k^{-2})^{-1} \cdot 
    [\tf_{i,i-1}^{(0)},[\tf_{i-1,i-2}^{(0)},\cdots,[\tf_{j+2,j+1}^{(0)},
     \tf_{j+1,j}^{(1)}]_{q_{j+1}^{-1}}\cdots]_{q_{i-2}^{-1}}]_{q_{i-1}^{-1}} \\
  =& {\prod}_{k=j+1}^{i-1} (1-q_k^{-2})^{-1} \cdot 
    [[\cdots[\tf_{i,i-1}^{(0)},\tf_{i-1,i-2}^{(0)}]_{q_{i-1}^{-1}},\cdots,
      \tf_{j+2,j+1}^{(0)}]_{q_{j+2}^{-1}},\tf_{j+1,j}^{(1)}]_{q_{j+1}^{-1}}.
\end{split}
\end{equation}
\end{corollary}

In fact, the same arguments allow to express all Gaussian generators as ``nested $q$-supercommutators'' 
(see~\cite[Corollary 3.22]{FT2019b} for the non-super case):

\begin{corollary}\label{cor:all-nested}
For any $1\leq j<i\leq N$ and $r\in \BZ$, we have:
\begin{equation}\label{eq:e-higher-nested}
\begin{split}
  \te_{ji}^{(r)} =& {\prod}_{k=j+1}^{i-1} (1-q_k^2)^{-1} \cdot  
    [\te_{j,j+1}^{(r)},[\te_{j+1,j+2}^{(0)},\cdots,[\te_{i-2,i-1}^{(0)},\te_{i-1,i}^{(0)}]_{q_{i-1}}\cdots]_{q_{j+2}}]_{q_{j+1}} \\ 
  =& {\prod}_{k=j+1}^{i-1} (1-q_k^2)^{-1} \cdot 
    [[\cdots[\te_{j,j+1}^{(r)},\te_{j+1,j+2}^{(0)}]_{q_{j+1}},\cdots,\te_{i-2,i-1}^{(0)}]_{q_{i-2}},\te_{i-1,i}^{(0)}]_{q_{i-1}},
\end{split}
\end{equation}
\begin{equation}\label{eq:f-higher-nested}
\begin{split}
  \tf_{ij}^{(r)} =& {\prod}_{k=j+1}^{i-1} (1-q_k^{-2})^{-1} \cdot 
    [\tf_{i,i-1}^{(0)},[\tf_{i-1,i-2}^{(0)},\cdots,[\tf_{j+2,j+1}^{(0)},
     \tf_{j+1,j}^{(r)}]_{q_{j+1}^{-1}}\cdots]_{q_{i-2}^{-1}}]_{q_{i-1}^{-1}} \\
  =& {\prod}_{k=j+1}^{i-1} (1-q_k^{-2})^{-1} \cdot 
    [[\cdots[\tf_{i,i-1}^{(0)},\tf_{i-1,i-2}^{(0)}]_{q_{i-1}^{-1}},\cdots,
      \tf_{j+2,j+1}^{(0)}]_{q_{j+2}^{-1}},\tf_{j+1,j}^{(r)}]_{q_{j+1}^{-1}}.
\end{split}
\end{equation}    
\end{corollary}

Recall $B^+,B^-$ from~\eqref{eq:inverse matrices} that are inverses of $[z^0]\tE^+, [z^0]\tF^-$. 
We have similar results for $B^{\pm}$:

\begin{lemma}\label{lem:B iterated}
For any $1\leq j<i-1<i\leq N$, the following identities hold:
\begin{equation}\label{eq:B+ iterated}
  B^+_{ji} = -(1-q_{i-1}^{-2})^{-1}\cdot [B^+_{j,i-1}, \te^{(0)}_{i-1,i}]_{q_{i-1}^{-1}} 
  = -(1-q_{j+1}^{-2})^{-1}\cdot [\te^{(0)}_{j,j+1}, B^+_{j+1,i}]_{q_{j+1}^{-1}},
\end{equation}
\begin{equation}\label{eq:B- iterated}
  B^-_{ij} = - (1-q_{j+1}^{2})^{-1} \cdot [B^-_{i,j+1}, \tf^{(0)}_{j+1,j}]_{q_{j+1}} 
  = -(1-q_{i-1}^{2})^{-1}\cdot [\tf^{(0)}_{i,i-1}, B^-_{i-1,j}]_{q_{i-1}}.
\end{equation}
\end{lemma}

\begin{proof}
As $[z^0]\tE^+, [z^0]\tF^-$ are triangular matrix with $1$ on the diagonal, their inverses satisfy 
\begin{align*} 
  B_{ji}^{+} &= \sum_{s\geq 1} \sum_{j=j_{1}<\cdots<j_{s+1}=i} (-1)^{s} 
    \te_{j_{1}j_{2}}^{(0)}\cdots \te_{j_{s}j_{s+1}}^{(0)}, \\
  B_{ij}^{-} &= \sum_{s\geq 1}\sum_{j=j_{1}<\cdots<j_{s+1}=i} (-1)^{s} 
    \tf_{j_{s+1}j_{s}}^{(0)}\cdots \tf_{j_{2}j_{1}}^{(0)}. 
\end{align*}
These expressions imply the following identities:  
\begin{align*}
  & B^+_{ji} = -\te^{(0)}_{ji} - \sum_{j<k<i} \te^{(0)}_{jk} B^+_{ki} 
    = -\te^{(0)}_{ji} - \sum_{j<k<i} B^+_{jk}\te^{(0)}_{ki}, \\
  & B^-_{ij} = -\tf^{(0)}_{ij} - \sum_{j<k<i} \tf^{(0)}_{ik} B^-_{kj} 
    = -\tf^{(0)}_{ij} - \sum_{j<k<i} B^-_{ik}\tf^{(0)}_{kj}.
\end{align*}
We prove both formulas in~\eqref{eq:B+ iterated} by induction on $i-j$. The base case $i-j=2$ follows from 
\begin{align*}
   [\te^{(0)}_{j,j+1,}, \te^{(0)}_{j+1,j+2}]_{q_{j+1}^{-1}} 
   &= (1-q_{j+1}^{-2}) \te^{(0)}_{j,j+1} \te^{(0)}_{j+1,j+2}  
      + q_{j+1}^{-2}[\te^{(0)}_{j,j+1}, \te^{(0)}_{j+1,j+2}]_{q_{j+1}} \\
   &= (1-q_{j+1}^{-2}) \left( \te^{(0)}_{j,j+1} \te^{(0)}_{j+1,j+2} - \te^{(0)}_{j,j+2}\right)
    = (1-q_{j+1}^{-2}) B^+_{j,j+2},
\end{align*}
with the second equality due to Lemma~\ref{lem:iterative ef}(2). This establishes the base of the induction:
\begin{equation*}
  B^+_{j,j+2} = - (1-q_{j+1}^{-2})^{-1}\cdot [B^+_{j,j+1}, \te^{(0)}_{j+1,j+2}]_{q_{j+1}^{-1}} 
  = - (1-q_{j+1}^{-2})^{-1}\cdot [\te^{(0)}_{j,j+1}, B^+_{j+1,j+2}]_{q_{j+1}^{-1}}.
\end{equation*}
For the inductive step, assume the first equality of~\eqref{eq:B+ iterated} holds for $j'<i'$ with $i'-j'\leq i-j$.  
Then 
\begin{align*}
  [B^+_{ji}, \te^{(0)}_{i,i+1}]_{q_{i}^{-1}} 
  &= -[\te^{(0)}_{ji}, \te^{(0)}_{i,i+1}]_{q_{i}^{-1}} 
     - \sum_{j<k<i} [\te^{(0)}_{jk} B^+_{ki}, \te^{(0)}_{i,i+1}]_{q_{i}^{-1}} \\
  &= -(1-q_i^{-2})\te^{(0)}_{ji} \te^{(0)}_{i,i+1} 
     - q_i^{-2}[\te^{(0)}_{ji}, \te^{(0)}_{i,i+1}]_{q_{i}} 
     - \sum_{j<k<i} \te^{(0)}_{jk} [B^+_{ki}, \te^{(0)}_{i,i+1}]_{q_{i}^{-1}} \\
  &=  (1-q_i^{-2}) 
      \Big(\te^{(0)}_{ji} B^+_{i,i+1} + \te^{(0)}_{j,i+1} + \sum_{j<k<i} \te^{(0)}_{jk} B^+_{k,i+1} \Big) 
      = - (1-q_i^{-2})  B^+_{j,i+1}.
\end{align*}
Likewise, assuming the second equality of~\eqref{eq:B+ iterated} holds for all $j'<i'$ with $i'-j'\leq i-j$, we get:
\begin{align*}
  [\te^{(0)}_{j-1,j}, B^+_{ji}]_{q_{j}^{-1}} 
  &= - [\te^{(0)}_{j-1,j}, \te^{(0)}_{ji}]_{q_{j}^{-1}} 
     - \sum_{j<k<i} [\te^{(0)}_{j-1,j}, B^+_{jk}\te^{(0)}_{ki}]_{q_{j}^{-1}} \\
  &= - (1-q_j^{-2}) \te^{(0)}_{j-1,j} \te^{(0)}_{ji} 
     - q_j^{-2} [\te^{(0)}_{j-1,j}, \te^{(0)}_{ji}]_{q_{j}} 
     - \sum_{j<k<i} [\te^{(0)}_{j-1,j},B^+_{jk}]_{q_{j}^{-1}} \te^{(0)}_{ki} \\
  &=  (1-q_j^{-2}) 
      \Big( B^+_{j-1,j}\te^{(0)}_{ji} + \te^{(0)}_{j-1,i} + \sum_{j<k<i} B^+_{j-1,k} \te^{(0)}_{ki} \Big) 
      = - (1-q_j^{-2})  B^+_{j-1,i}.
\end{align*}
In both derivations above, we used Lemma \ref{lem:iterative ef}(1) and 
\begin{equation*}
  [\te^{(0)}_{jk},\te^{(0)}_{i,i+1}] = 0 =  [\te^{(0)}_{j-1,j},\te^{(0)}_{ki}] \qquad \forall\, j<k<i
\end{equation*}
of Lemma~\ref{lem:ef commutativity}(1). This completes the inductive step, establishing both equalities of~\eqref{eq:B+ iterated}. 

The proof of~\eqref{eq:B- iterated} is analogous.
\end{proof}

This result allows to express entries of $B^{\pm}$ as ``nested $q$-supercommutators'' in a similar way to 
Corollary~\ref{cor:ef-nested}, whereas all $q^\ell$ are replaced with $q^{-\ell}$ (we note that the extra 
minus sign is due to $B^+_{i,i+1} = -\te^{(0)}_{i,i+1}$ and $B^-_{i+1,i} = -\tf^{(0)}_{i+1,i}$).

\begin{corollary}\label{cor:B-nested}
For any $1\leq j<i\leq N$, we have: 
\begin{equation}\label{eq:Bplus-nested}
\begin{split}
  B^+_{ji} 
  =& - {\prod}_{k=j+1}^{i-1} (q_{k}^{-2}-1)^{-1}\cdot  
    [\te_{j,j+1}^{(0)},[\te_{j+1,j+2}^{(0)},\cdots,[\te_{i-2,i-1}^{(0)},
     \te_{i-1,i}^{(0)}]_{q_{i-1}^{-1}}\cdots]_{q_{j+2}^{-1}}]_{q_{j+1}^{-1}} \\ 
  =& - {\prod}_{k=j+1}^{i-1} (q_{k}^{-2}-1)^{-1}\cdot 
    [[\cdots[\te_{j,j+1}^{(0)},\te_{j+1,j+2}^{(0)}]_{q_{j+1}^{-1}},\cdots,
      \te_{i-2,i-1}^{(0)}]_{q_{i-2}^{-1}},\te_{i-1,i}^{(0)}]_{q_{i-1}^{-1}}, 
\end{split}
\end{equation}
\begin{equation}\label{eq:eBminus-nested}
\begin{split}
  B^-_{ij} 
  =& - {\prod}_{k=j+1}^{i-1} (q_{k}^{2}-1)^{-1}\cdot 
    [\tf_{i,i-1}^{(0)},[\tf_{i-1,i-2}^{(0)},\cdots,[\tf_{j+2,j+1}^{(0)},\tf_{j+1,j}^{(0)}]_{q_{j+1}}\cdots]_{q_{i-2}}]_{q_{i-1}} \\
  =& - {\prod}_{k=j+1}^{i-1} (q_{k}^{2}-1)^{-1}\cdot 
    [[\cdots[\tf_{i,i-1}^{(0)},\tf_{i-1,i-2}^{(0)}]_{q_{i-1}},\cdots,\tf_{j+2,j+1}^{(0)}]_{q_{j+2}},\tf_{j+1,j}^{(0)}]_{q_{j+1}}.
\end{split}
\end{equation}
\end{corollary}

   %%%%%%%%%%%%%%%%%%%%%%%%%%%%%%%%%%%%%%%%%%%%%%%%%%%%%%%%%%%
   %%%%%%%%% Coproduct Formulas via Matrix Product %%%%%%%%%%%
   %%%%%%%%%%%%%%%%%%%%%%%%%%%%%%%%%%%%%%%%%%%%%%%%%%%%%%%%%%%

\subsection{Explicit formulas for coproduct in the non-shifted setup}\label{ssec:coproduct-nonshifted}
\

We shall now evaluate $\DRTT$ on the generators. To keep our exposition clearer, we omit the $z$-dependence. 
We recall the RTT coproduct of $T=T(z)$, $S=S(z)$ 
\begin{equation}\label{eq:TS-coproduct-legs}
\begin{split}
  & \DRTT(T) = T\otimes T = (\tF^+ \tG^+ \tE^+) \otimes (\tF^+ \tG^+ \tE^+)=
    \tF^+_1 \tG^+_1 \tE^+_1 \tF^+_2 \tG^+_2 \tE^+_2,\\
  & \DRTT(S) = S\otimes S = (\tF^- \tG^- \tE^-) \otimes (\tF^- \tG^- \tE^-)=
    \tF^-_1 \tG^-_1 \tE^-_1 \tF^-_2 \tG^-_2 \tE^-_2,
\end{split}
\end{equation}
where we used the standard notations $X_1 = X\otimes 1$ and $X_2 = 1\otimes X$. Consider the Gauss decomposition 
for the product of the middle two factors above:
\begin{equation}\label{eq:Gauss-middle}
  \tE_1^\pm\tF_2^\pm = \tV^\pm \tW^\pm \tU^\pm, 
\end{equation}  
where $\tV$ is unit lower triangular, $\tW$ is diagonal, and $\tU$ is unit upper triangular. We then have:

\begin{lemma}\label{lem:RTT_EFG}
The RTT coproducts of the matrices $\tE^\pm$, $\tF^\pm$, $\tG^\pm$ are given by 
\begin{equation}\label{eq:EFG-coproduct}
\begin{split}
  & \DRTT(\tE^\pm) = (\tG_2^\pm)^{-1} \tU^\pm \tG_2^\pm\tE_2^\pm, \\
  & \DRTT(\tF^\pm) = \tF_1^\pm\tG_1^\pm \tV^\pm (\tG_1^\pm)^{-1}, \\
  & \DRTT(\tG^\pm) = \tG_1^\pm \tW^\pm \tG_2^\pm.
\end{split}
\end{equation}
\end{lemma}

\begin{proof}
Combining~\eqref{eq:TS-coproduct-legs} and~\eqref{eq:Gauss-middle}, we obtain  
\begin{equation*}
  \DRTT(T)=\tF^+_1 \tG^+_1 \tV^+ \tW^+ \tU^+ \tG^+_2 \tE^+_2 =
  \big(\tF_1^+\tG_1^+ \tV^+ (\tG_1^+)^{-1}\big) \big( \tG_1^+ \tW^+ \tG_2^+ \big) \big( (\tG_2^+)^{-1} \tU^+ \tG_2^+\tE_2^+ \big).
\end{equation*}
Both $\tF_1^+$ and $\tV^+$ are unit lower triangular matrices with all entries below the main diagonal 
being series in $z^{<0}$, so that the same holds for $\tF_1^+ \tG_1^+ \tV^+ (\tG_1^+)^{-1}$. Likewise, both 
$\tE_2^+$ and $\tU^+$ are unit upper triangular matrices with all entries above the main diagonal 
being series in $z^{\leq 0}$, so that the same holds for $(\tG_2^+)^{-1} \tU^+ \tG_2^+\tE_2^+$. Finally, the product 
$\tG_1^+ \tW^+ \tG_2^+$ is clearly diagonal with all entries being series in $z^{\leq 0}$. 
Combining this with $\DRTT(T) = \DRTT(\tF^+) \DRTT(\tG^+) \DRTT(\tE^+)$ and the uniqueness of Gauss decomposition, we 
immediately obtain the ``$+$''-version of~\eqref{eq:EFG-coproduct}. 

Replacing $T$ with $S$ in the above argument implies also the  ``$-$''-version of~\eqref{eq:EFG-coproduct}.
\end{proof}

Evaluating $z^\#$-coefficients of matrix coefficients in $\tU^\pm,\tV^\pm,\tW^\pm$ allows to derive explicit formulas.
We start with the following simple result:

\begin{lemma}\label{lem:zero-coproducts-rtt}
For any $1\leq j< i\leq N$, we have
\begin{equation}\label{eq:zero cartan}
  \DRTT(\tg_{i}^{\pm}) = \tg_{i}^{\pm}\otimes \tg_{i}^{\pm},
\end{equation}
\begin{equation}\label{eq:e-zero}
  \DRTT(\te_{ji}^{(0)}) = \sum_{a} \te^{(0)}_{ja}\otimes (\tg^+_{j})^{-1} \tg^+_a\te^{(0)}_{ai}  
  = 1\otimes \te_{ji}^{(0)} + \te_{ji}^{(0)}\otimes (\tg_{j}^{+})^{-1}\tg_{i}^{+} 
    + \sum_{j<a<i} \te_{ja}^{(0)}\otimes (\tg_{j}^{+})^{-1}\tg_{a}^{+}\te_{ai}^{(0)},
\end{equation}
\begin{equation}\label{eq:f-zero}
  \DRTT(\tf_{ij}^{(0)}) = \sum_{a} \tf^{(0)}_{ia}\tg^-_{a}(\tg^-_j)^{-1} \otimes \tf^{(0)}_{aj} 
  = \tf_{ij}^{(0)}\otimes 1 + \tg_{i}^{-}(\tg_{j}^{-})^{-1}\otimes \tf_{ij}^{(0)} 
    + \sum_{j<a<i} \tf_{ia}^{(0)}\tg_{a}^{-}(\tg_{j}^{-})^{-1}\otimes \tf_{aj}^{(0)}.
\end{equation}
\end{lemma}

\begin{proof}
Comparing $z^0$-coefficients in both sides of~\eqref{eq:Gauss-middle} while invoking $[z^0]\tF^+_2 = \Id$ gives us 
$[z^0]\tV^+ = \Id$, $[z^0]\tW^+ = \Id$, and $[z^0]\tU^+ = [z^0]\tE^+_1$. Thus, we immediately obtain 
$[z^0](\tG_1^+ \tW^+ \tG_2^+)=[z^0]\tG^+_1 \cdot [z^0]\tG^+_2$, implying $\DRTT(\tg_{i}^{+}) = \tg_{i}^{+}\otimes \tg_{i}^{+}$, 
which is the ``$+$''-case of~\eqref{eq:zero cartan}. 
As $\tG^+_2$ is diagonal with all entries being power series in $z^{\leq 0}$, we obtain 
$[z^0]((\tG_2^+)^{-1} \tU^+ \tG_2^+)_{ja}=\te^{(0)}_{ja}\otimes (\tg^+_j)^{-1}(\tg^+_a)$. 
This implies the first equality in~\eqref{eq:e-zero}, while the second equality is obvious.

Likewise, comparing $z^0$-coefficients in both sides of~\eqref{eq:Gauss-middle} while invoking $[z^0]\tE^-_1 = \Id$ 
gives us $[z^0]\tU^- = \Id$, $[z^0]\tW^- = \Id$, and $[z^0]\tV^- = [z^0]\tF^-_2$. Thus, we immediately obtain 
$[z^0](\tG_1^- \tW^- \tG_2^-)=[z^0]\tG^-_1 \cdot [z^0]\tG^-_2$, implying $\DRTT(\tg_{i}^{-}) = \tg_{i}^{-}\otimes \tg_{i}^{-}$, 
which is the ``$-$''-case of~\eqref{eq:zero cartan}. 
As $\tG^-_2$ is diagonal with all entries being power series in $z^{\geq 0}$, we obtain 
$[z^0](\tG_1^- \tV^- (\tG_1^-)^{-1})_{aj}=\tg^-_a(\tg^-_j)^{-1}\otimes \tf^{(0)}_{aj}$. 
This implies the first equality in~\eqref{eq:f-zero}, while the second equality is obvious. 
\end{proof}

We can similarly derive super-analogues of the key coproduct formulas from~\cite[Appendix G]{FT2019}:

\begin{proposition}\label{prop:one-mode-coproduct} 
For any $1\leq j < i\leq N$, we have 
\begin{equation}\label{eq:g1-coproduct}
  \DRTT(\tg_{i}^{(1)}) 
  = \tg_{i}^{(1)} \otimes \tg_{i}^{+} + \tg_{i}^{+} \otimes \tg_{i}^{(1)} 
    + \sum_{k \leq i\leq l } \epsilon_{ilk} \tg_{i}^{+} \te_{il}^{(0)} B^+_{ki} \otimes \tf^{(1)}_{lk} \tg^{+}_i,
\end{equation}
\begin{equation}\label{eq:g-1-coproduct}
  \DRTT(\tg_{i}^{(-1)}) 
  = \tg_{i}^{(-1)} \otimes \tg_{i}^{-} + \tg_{i}^{-} \otimes \tg_{i}^{(-1)} 
    + \sum_{k \leq i\leq l} \epsilon_{ilk} \tg_{i}^{-} \te_{kl}^{(-1)} \otimes B^-_{ik} \tf^{(0)}_{li} \tg^{-}_i,
\end{equation}
\begin{equation}\label{eq:coproduct e-1}
  \DRTT(\te_{ji}^{(-1)}) = 1 \otimes \te^{(-1)}_{ji} + \sum_{k\leq j<i\leq l} \epsilon_{jlk} 
    \te^{(-1)}_{kl} \otimes (\tg^{-}_j)^{-1} B^{-}_{jk} \tf^{(0)}_{li}\tg^{-}_i, 
\end{equation}
\begin{equation}\label{eq:coproduct f1}
  \DRTT(\tf_{ij}^{(1)}) = \tf_{ij}^{(1)} \otimes 1 + \sum_{k\leq j<i\leq l} \epsilon_{jlk} 
    \tg^+_i \te^{(0)}_{il} B^+_{kj} (\tg^+_j)^{-1}\otimes \tf^{(1)}_{lk}.
\end{equation}
\end{proposition}

\begin{proof}
We shall first evaluate $[z^{-1}]\tV^+$ and $[z^{-1}]\tW^{+}$. To this end, comparing $z^{-1}$-coefficients in both sides
of~\eqref{eq:Gauss-middle} while invoking $[z^0]\tF^+_2=[z^0]\tV^+ = [z^0]\tW^+ = \Id$, we obtain 
\begin{equation*}
  [z^{-1}](\tE^+_1\tF^+_2) 
  = [z^0]\tE^+_1 \cdot [z^{-1}]\tF^+_2 + [z^{-1}]\tE^+_1 
  = [z^{-1}]\tV^+ \cdot [z^0]\tU^+ + [z^{-1}]\tW^+ \cdot [z^0]\tU^+ + [z^{-1}]\tU^+.
\end{equation*}
As $[z^0]\tU^+ = [z^0]\tE^+_1$, multiplying the above equality by $B^+_1=([z^0]\tE^+_1)^{-1}$ on the right, we get 
\begin{equation}\label{eq:key for first}
  [z^{-1}]\tV^+ + [z^{-1}]\tW^+ + [z^{-1}]\tU^+\cdot B^+_1 = 
  \big([z^0]\tE^+_1 \cdot [z^{-1}]\tF^+_2 + [z^{-1}]\tE^+_1 \big)B^+_1.
\end{equation}
We note that both $[z^{-1}]\tE^+_1, [z^{-1}]\tU^+ \cdot B^+_1$ are strictly upper triangular, $[z^{-1}]\tV^+$ is strictly 
lower triangular, and $[z^{-1}]\tW^+$ is diagonal. Thus, comparing $(i,i)$ and $(i,j)$ entries in~\eqref{eq:key for first}, 
we~obtain
\begin{equation}\label{eq:W1-term}
  ([z^{-1}]\tW^+)_{ii} 
  = \sum_{k\leq i \leq l} \big(\te^{(0)}_{il} \otimes \tf^{(1)}_{lk} \big)(B^+_{ki}\otimes 1) 
  = \sum_{k\leq i \leq l} \epsilon_{ilk} \te^{(0)}_{il}B^+_{ki} \otimes \tf^{(1)}_{lk},
\end{equation}
\begin{equation}\label{eq:V1-term}
  ([z^{-1}]\tV^+)_{ij} 
  = \sum_{k\leq j<i \leq l} \big(\te^{(0)}_{il} \otimes \tf^{(1)}_{lk} \big)(B^+_{kj}\otimes 1) 
  = \sum_{k\leq j<i \leq l} \epsilon_{jlk} \te^{(0)}_{il}B^+_{kj} \otimes \tf^{(1)}_{lk},
\end{equation}
whereas the restrictions on $k,l$ are due to both matrices $B^+, [z^0]\tE^+_1$ being upper triangular. Thus 
  $\DRTT(\tg^{(1)}_i) = [z^{1}](\tG^+_1 \tW^+ \tG^+_2)_{ii} = 
   \tg_{i}^{(1)} \otimes \tg_{i}^{+} + \tg_{i}^{+} \otimes \tg_{i}^{(1)} 
   + (\tg_{i}^{+}\otimes 1) ([z^{-1}]\tW^+)_{ii} (1\otimes \tg_{i}^{+})$
combined with~\eqref{eq:W1-term} implies~\eqref{eq:g1-coproduct}. Likewise, the equality~\eqref{eq:coproduct f1} 
follows from~\eqref{eq:V1-term} combined with   
\begin{equation*}
  [z^{-1}]\big(\tF_1^+\tG_1^+ \tV^+ (\tG_1^+)^{-1}\big) 
  = [z^{-1}]\tF_1^+ + [z^0]\tG_1^+ \cdot [z^{-1}]\tV^+ \cdot ([z^0]\tG_1^+)^{-1}.
\end{equation*}

We shall now evaluate $[z^1]\tU^-$ and $[z^{1}]\tW^{-}$ in a similar way. To this end, comparing $z^{1}$-coefficients 
in both sides of~\eqref{eq:Gauss-middle} while invoking $[z^0]\tE^-_1=[z^0]\tU^- = [z^0]\tW^- = \Id$, we obtain 
\begin{equation*}
  [z^{1}](\tE^-_1 \tF^-_2) 
  = [z^1]\tE^-_1 \cdot [z^{0}]\tF^-_2 + [z^{1}]\tF^-_2 
  = [z^{0}]\tV^- \cdot [z^1]\tU^- + [z^{0}]\tV^- \cdot [z^{1}]\tW^- + [z^{1}]\tV^-.
\end{equation*}
As $[z^0]\tV^- = [z^0]\tF^-_2$, multiplying the above equality by $B^-_2=([z^0]\tF^-_2)^{-1}$ on the left, we get 
\begin{equation}\label{eq:key for minus-first}
   B^-_2\cdot [z^{1}]\tV^- + [z^{1}]\tW^- + [z^{1}]\tU^- = B^-_2\big([z^1]\tE^-_1 \cdot [z^{0}]\tF^-_2 + [z^{1}]\tF^-_2 \big).
\end{equation}
We note that $[z^{1}]\tF^-_2$ and $B^-_2\cdot [z^{1}]\tV^-$ is strictly lower triangular, $[z^{1}]\tW^-$ is diagonal, and 
$[z^{1}]\tU^-$ is strictly upper triangular. Thus, comparing $(i,i)$ and $(j,i)$ entries in~\eqref{eq:key for minus-first}, 
we~obtain
\begin{equation}\label{eq:W-1-term} 
  ([z^1]\tW^-)_{ii} 
  = \sum_{k\leq i \leq l}(1\otimes B^-_{ik})\big(\te^{(-1)}_{kl} \otimes \tf^{(0)}_{li} \big) 
  = \sum_{k\leq i \leq l} \epsilon_{ilk} \te^{(-1)}_{kl} \otimes B^-_{ik}\tf^{(0)}_{li},
\end{equation}
\begin{equation}\label{eq:U-1-term} 
  ([z^1]\tU^-)_{ji} 
  = \sum_{k\leq j<i \leq l}(1\otimes B^-_{jk})\big(\te^{(-1)}_{kl} \otimes \tf^{(0)}_{li} \big) 
  = \sum_{k\leq j<i \leq l} \epsilon_{jlk} \te^{(-1)}_{kl} \otimes B^-_{jk}\tf^{(0)}_{li},
\end{equation}
whereas the restrictions on $k,l$ are due to both matrices $B^-, [z^0]\tF^-_2$ being lower triangular. Thus 
  $\DRTT(\tg^{(-1)}_i) = [z^{1}](\tG^-_1 \tW^- \tG^-_2)_{ii} = 
   \tg_{i}^{(-1)} \otimes \tg_{i}^{-} + \tg_{i}^{-} \otimes \tg_{i}^{(-1)} 
   + (\tg_{i}^{-}\otimes 1) ([z^{1}]\tW^-)_{ii} (1\otimes \tg_{i}^{-})$
combined with~\eqref{eq:W-1-term} implies~\eqref{eq:g-1-coproduct}. Likewise, the equality~\eqref{eq:coproduct e-1} 
follows from~\eqref{eq:U-1-term} combined with   
\begin{equation*}
  [z^{1}]\big((\tG_2^-)^{-1} \tU^- \tG_2^-\tE_2^-\big) 
  = [z^{0}](\tG_2^-)^{-1} \cdot [z^{1}]\tU^- \cdot [z^{0}]\tG_2^- + [z^{1}]\tE_2^-.
  \qedhere
\end{equation*}
\end{proof}

\begin{remark}\label{rem:double validity}
We note that all formulas of this section hold true for the ``double Cartan'' version $\UdRTT$ of 
Definition~\ref{def:RLL-double} (the proofs are identical as we never used $(\tg^\pm_j)^{\pm 1}=\tg^{\mp}_j$). 
\end{remark}

   %%%%%%%%%%%%%%%%%%%%%%%%%%%%%%%%%%%%%%%%%%%%%%%%%%%%%%%%%%%
   %%%%%%%%%%%%%%%%%%%%% Shifted version %%%%%%%%%%%%%%%%%%%%%
   %%%%%%%%%%%%%%%%%%%%%%%%%%%%%%%%%%%%%%%%%%%%%%%%%%%%%%%%%%%

\subsection{Explicit formulas for coproduct in the shifted setup}\label{ssec:shifted-coproduct}
\

The above computation of the RTT product can be naturally generalized to the (antidominantly) shifted case. 
In the shifted algebra $U_{\mu^+,\mu^-}^{\mathrm{rtt}}(L\ffgl)$, the diagonal factors $\tG^\pm(z)$ can be written as
\begin{equation*}
  \tG^+(z) = z^{-\mu^+} \bar{G}^+(z) = \bar{G}^+(z) z^{-\mu^+}, \qquad 
  \tG^-(z) = z^{\mu^-} \bar{G}^-(z) = \bar{G}^-(z) z^{\mu^-}
\end{equation*}
with diagonal matrices $z^{\mu^\pm}=\diag(z^{d^\pm_1},\dots,z^{d^\pm_N})$, whereas $\bar{G}^\pm(z)$ are diagonal matrices 
whose entries are expanded in $z^{\mp 1}$ and have invertible constant terms. We note that given any unit lower triangular matrix 
$F(z)$ and unit upper triangular matrix $E(z)$, we have $(z^{-\mu} F(z) z^{\mu})_{ij}=F(z)_{ij}\cdot z^{d_j-d_i}$ and 
$(z^{\mu} E(z) z^{-\mu})_{ji}=E(z)_{ji}\cdot z^{d_j-d_i}$ for any $j<i$. In particular, if $F(z)_{ij}$ is a power series 
in $z^{-1}$ without free coefficient, then so is $(z^{-\mu} F(z) z^{\mu})_{ij}$ for antidominant $\mu\leq 0$; similarly 
if $E(z)_{ji}$ is a power series in $z^{-1}$, then so is $(z^{\mu} E(z) z^{-\mu})_{ji}$ for antidominant $\mu\leq 0$. 
Likewise, if $F(z)_{ij}$ is a power series in $z$, then so is $(z^{\mu} F(z) z^{-\mu})_{ij}$ for antidominant $\mu\leq 0$; 
similarly if $E(z)_{ji}$ is a power series in $z$ without free coefficient, then so is $(z^{-\mu} E(z) z^{\mu})_{ji}$ for 
antidominant $\mu\leq 0$.

Given any antidominant shifts $\mu^\pm_1,\mu^\pm_2\leq 0$, let 
$\unl{d}^\pm_1=\{d^\pm_{1,j}\}_{j=1}^N, \unl{d}^\pm_2=\{d^\pm_{2,j}\}_{j=1}^N\in \BZ^N$ and 
$\unl{b}^\pm_1=\{b^\pm_{1,i}\}_{i\in I}, \unl{b}^\pm_2=\{b^\pm_{2,i}\}_{i\in I}\in \BZ_{\leq 0}^{N-1}$ be the corresponding tuples of integers. 
We also set $\mu^\pm := \mu^\pm_1 + \mu^\pm_2$, $\unl{d}^\pm :=\unl{d}^\pm_{1} + \unl{d}^\pm_{2}\in \BZ^N$,  
$\unl{b}^\pm:=\unl{b}^\pm_{1} + \unl{b}^\pm_{2}\in \BZ_{\leq 0}^{N-1}$. Recall the RTT coproduct of~\eqref{eq:rtt-coproduct-shift} 
\[
  \DRTT_{\mu^\pm_1,\mu^\pm_2}\colon U_{\mu^+,\mu^-}^{\mathrm{rtt}}(L\ffgl) \to 
  U_{\mu^+_1,\mu^-_1}^{\mathrm{rtt}}(L\ffgl) \otimes U_{\mu^+_2,\mu^-_2}^{\mathrm{rtt}}(L\ffgl)
\]
which is well-defined by the preceding paragraph. 
The following is the key result of this section:

\begin{theorem}\label{thm:shifted-explicit-rtt} 
For any $1\leq j < i\leq N$ and antidominant shifts $\mu^\pm_1,\mu^\pm_2\leq 0$, we have:  
\begin{equation*}%\label{eq:zero cartan shifted}
  \DRTT_{\mu^\pm_1,\mu^\pm_2}(\tg^\pm_{i}) = \tg^\pm_{i} \otimes \tg^\pm_{i}
\end{equation*}
\begin{equation*}%\label{eq:g1-coproduct shifted}
  \DRTT_{\mu^\pm_1,\mu^\pm_2}(\tg^{(1)}_{i}) = 
  \tg^{(1)}_{i} \otimes \tg^{+}_{i} + \tg^+_{i} \otimes \tg^{(1)}_{i}
    + \sum_{k \leq i\leq l} \epsilon_{ilk} 
      \tg^{+}_{i} \te_{il}^{(0)} B^+_{ki} \otimes \tf^{(1)}_{lk} \tg^{+}_{i},
\end{equation*}
\begin{equation*}%\label{eq:g-1-coproduct shifted}
  \DRTT_{\mu^\pm_1,\mu^\pm_2}(\tg_{i}^{(-1)}) 
  = \tg_{i}^{(-1)} \otimes \tg_{i}^{-} + \tg_{i}^{-} \otimes \tg_{i}^{(-1)} 
    + \sum_{k \leq i\leq l} \epsilon_{ilk} \tg_{i}^{-} \te_{kl}^{(-1)} \otimes B^-_{ik} \tf^{(0)}_{li} \tg^{-}_i,
\end{equation*}
\begin{equation*}%\label{eq:e-dummy}
  \DRTT_{\mu^\pm_1,\mu^\pm_2}(\te_{j,j+1}^{(r)}) =  1\otimes \te_{j,j+1}^{(r)} \qquad 
  \text{for all} \ \ b_{2,j}^- \leq  r < -b_{2,j}^+,
\end{equation*}
\begin{equation*}%\label{eq:f-dummy}
  \DRTT_{\mu^\pm_1,\mu^\pm_2}(\tf_{j+1,j}^{(r)}) = \tf_{j+1,j}^{(r)} \otimes 1 \qquad 
    \text{for all} \ \ b_{1,j}^- < r \leq -b_{1,j}^+,
\end{equation*}
\begin{equation*}
  \DRTT_{\mu^\pm_1,\mu^\pm_2}(\te_{j,j+1}^{(-b_{2,j}^+)}) =  
  1\otimes \te_{j,j+1}^{(-b_{2,j}^+)} + \te_{j,j+1}^{(0)} \otimes (\tg^+_{j})^{-1}\tg^+_{j+1},
\end{equation*}
\begin{equation*}
  \DRTT_{\mu^\pm_1,\mu^\pm_2}(\tf_{j+1,j}^{(b_{1,j}^-)}) = 
  \tf_{j+1,j}^{(b_{1,j}^-)} \otimes 1 + \tg^-_{j+1}(\tg^-_{j})^{-1} \otimes \tf_{j+1,j}^{(0)}, 
\end{equation*}
\begin{equation*}
  \DRTT_{\mu^\pm_1,\mu^\pm_2}(\te_{j,j+1}^{(b_{2,j}^- - 1)}) =  1\otimes \te_{j,j+1}^{(b_{2,j}^- - 1)} + 
  \sum_{k\leq j< l} \epsilon_{jlk}  
   \te^{(-1)}_{kl} \otimes (\tg^{-}_{j})^{-1} B^{-}_{jk} \tf^{(0)}_{l,j+1} \tg^{-}_{j+1}, 
\end{equation*}
\begin{equation*}
  \DRTT_{\mu^\pm_1,\mu^\pm_2}(\tf_{j+1,j}^{(-b_{1,j}^+ + 1)}) = \tf_{j+1,j}^{(-b_{1,j}^+ + 1)} \otimes 1 + 
  \sum_{k\leq j< l} \epsilon_{jlk} 
    \tg^+_{j+1} \te^{(0)}_{j+1,l} B^+_{kj}  (\tg^+_{j})^{-1} \otimes \tf^{(1)}_{lk}.
\end{equation*}
\end{theorem}

\begin{proof}
The proof is completely identical to the proofs of Lemma~\ref{lem:zero-coproducts-rtt} and 
Proposition~\ref{prop:one-mode-coproduct}, see also Remark~\ref{rem:double validity}, while 
using the conventions and observations from the first paragraph above. 
\end{proof}

   %%%%%%%%%%%%%%%%%%%%%%%%%%%%%%%%%%%%%%%%%%%%%%%%%%%%%%%%%%%%%%%%%%%%%%%%%%%%%%%%%%%%%%%%%%%%%
   %%%%%%%%%%%%%%%%%%%%%%%%%%%%%%%%%%%%%% Bibliography %%%%%%%%%%%%%%%%%%%%%%%%%%%%%%%%%%%%%%%%%
   %%%%%%%%%%%%%%%%%%%%%%%%%%%%%%%%%%%%%%%%%%%%%%%%%%%%%%%%%%%%%%%%%%%%%%%%%%%%%%%%%%%%%%%%%%%%%

\end{document}